\documentclass[centertags,oneside,12pt]{amsart}
\usepackage{amsmath,amstext,amsthm,amscd,typearea}
\usepackage{amssymb}
\usepackage{fancyhdr}
\usepackage[mathscr]{eucal}
\usepackage{mathrsfs}
\usepackage{charter} 
\usepackage{dsfont}  
\usepackage{pdfsync}
\usepackage{enumitem}
\setlist{labelindent=0pt,leftmargin=0pt,labelwidth=1.5em,
  labelsep=0.5em,itemindent=2em,listparindent=0pt,align=left,
  topsep=3pt,partopsep=0pt,itemsep=0pt,parsep=0pt}
\makeatletter
\newcommand{\manualitem}[1]{%
  \if@inlabel\leavevmode\par\fi
  \noindent#1\enspace\ignorespaces}
\makeatother

\newcommand{\Tr}{\tr}
\newcommand{\Vol}{\operatorname{Vol}}

\usepackage[dvipsnames]{xcolor}
\usepackage[%
colorlinks=true,linkcolor=MidnightBlue,
citecolor=MidnightBlue,
urlcolor=magenta]{hyperref}

\usepackage[a4paper,width=17.2cm,top=2cm,bottom=2cm]{geometry}
\providecommand{\repeatbibliographynames}[1]{#1}

\makeatletter
\newcommand{\setword}[2]{%
  \phantomsection
  #1\def\@currentlabel{\unexpanded{#1}}\label{#2}%
}
\makeatother

\numberwithin{equation}{section}
 
\newcommand{\field}[1]{\mathbb{#1}} 
\newcommand{\Z}{\field{Z}}

\newcommand{\R}{\field{R}}
\newcommand{\C}{\field{C}}    
\newcommand{\N}{\field{N}}

 \def\cC{\mathscr{C}}

\def\cL{\mathscr{L}} 
\def\cO{\mathscr{O}}

\def\cA{\mathscr{A}} 
\def\mC{\mathcal{C}}

\def\mF{\mathcal{F}}
\def\mE{\mathcal{E}}

\def\mL{\mathcal{L}}

\def\mR{\mathcal{R}}

\def\mU{\mathcal{U}}
\def\mV{\mathcal{V}}

\newcommand\mS{\mathcal{S}}

\def\mA{A}

\def\kt{\mathfrak{t}}

\newcommand{\boldsym}[1]{\boldsymbol{#1}}

\newcommand\bE{\boldsym{E}}

\newcommand\bF{\boldsym{F}}

\newcommand\bH{\boldsym{H}}

\newcommand\bbT{\mathbb{T}}
\def\Re{{\rm Re}}
\def\Im{{\rm Im}}

\newcommand{\til}[1]{\widetilde{#1}}

\newcommand{\cali}[1]{\mathscr{#1}}
\newcommand{\cI}{\cali{I}}
\newcommand{\cJ}{\cali{J}}

\newcommand{\cH}{\cali{H}}
\newcommand{\cE}{\cali{E}} 
\DeclareMathOperator{\End}{End}

\DeclareMathOperator{\Ker}{Ker}

\DeclareMathOperator{\Dom}{Dom}

\DeclareMathOperator{\rank}{rk}
\DeclareMathOperator{\Id}{Id}
\DeclareMathOperator{\supp}{supp} 
\DeclareMathOperator{\tr}{Tr}

\DeclareMathOperator{\vol}{vol}

\newcommand{\BC}{{\mathrm{BC}}}
\newcommand{\loc}{{\mathrm{loc}}}
\newcommand{\NS}{\mathrm{NS}}

\newcommand{\om}{\omega}

\newcommand{\ddbar}{\overline\partial}
\newtheorem{thm}{Theorem}[section]
\newtheorem{lemma}[thm]{Lemma}
\newtheorem{prop}[thm]{Proposition}
\newtheorem{cor}[thm]{Corollary}

\theoremstyle{definition}
\newtheorem{rem}[thm]{Remark}

\theoremstyle{definition}
\newtheorem{defn}[thm]{Definition}

\newcommand{\be}{\begin{eqnarray}}
\newcommand{\ee}{\end{eqnarray}}
\newcommand{\ov}{\overline}

\newcommand{\oh}{\widehat}

\newcommand{\comment}[1]{}
\begin{document}
\pagestyle{fancy}
\lhead{} 
\chead{}  
\rhead{\thepage} 
\lfoot{}  
\cfoot{}  
\rfoot{}
\renewcommand{\headrulewidth}{0pt}
\renewcommand{\footrulewidth}{0pt} 
\fancypagestyle{firstpage}{%
  \fancyhf{}
  % Preserve amsart's reset of the top spacing after the title page.
  \fancyhead[R]{\thepage\global\topskip\normaltopskip}
  \renewcommand{\headrulewidth}{0pt}
  \renewcommand{\footrulewidth}{0pt}
}
    
\title{Heat kernel asymptotics for sequences of 
holomorphic line bundles}  
\author{Bingxiao Liu}
\address{School of Sciences, Great Bay University, 
Dongguan 523000, P.\,R.\,China} 
\email {liubx@gbu.edu.cn} 

\author{Xiaonan Ma}
\address{Chern Institute of Mathematics and LPMC,
 Nankai University, Tianjin {300071}, P.\,R.\,China}
\email{xiaonan.ma@nankai.edu.cn}

\author{George Marinescu}
\address{Department Mathematik/Informatik, 
Universit{\"a}t zu K{\"o}ln, 
Weyertal 86-90, 
50931 K{\"o}ln, Germany
\newline
\mbox{\quad}\,Institute of Mathematics `Simion Stoilow',
Romanian Academy,
Bucharest, Romania}
\email{gmarines@math.uni-koeln.de}

\author{Huan Wang} 
\address{Institute of Mathematics, 
Henan Academy of Sciences, Zhengzhou 450046, Henan, P.\,R.\,China}   
\email{huanwang@hnas.ac.cn}

\date{\today}
\begin{abstract}   
We establish uniform diagonal heat-kernel asymptotics in every
$\mathscr C^k$-norm for sequences of holomorphic Hermitian line bundles
with smoothly convergent normalized curvatures. 
As applications, we prove holomorphic
analytic torsion asymptotics under a logarithmic rate hypothesis and
localized $L^2$ Morse inequalities under a fundamental estimate.
On compact complex manifolds, we apply the preceding results to 
extend Bonavero's singular holomorphic Morse inequalities, 
Boucksom's volume formula for pseudo-effective line bundles, 
and the Shiffman--Ji--Bonavero--Takayama criterion for big line bundles
 to sequences of line bundles and real N\'{e}ron--Severi classes.
\end{abstract}  
\maketitle            
\raggedbottom

\setcounter{tocdepth}{1}
\tableofcontents      

\setcounter{section}{-1}
\section{Introduction}
The classical asymptotic theory of the Kodaira Laplacian for high 
tensor powers $L^{\otimes p}$
of a Hermitian line bundle lies behind a remarkable range of results
in complex geometry: Bergman kernel expansions 
 (see \cite{MR2339952} and references therein), holomorphic Morse 
 inequalities \cite{RB:05, MR886814, Demailly1985, MR2339952}, 
and the asymptotics of Ray--Singer holomorphic torsion 
(Bismut--Vasserot \cite{MR1016875}).  
In many geometric problems, however, one is naturally
led not to a single tensor-power family but to a \emph{sequence} 
of holomorphic line bundles
$(L_p,h^{L_p})_{p\in\mS}$ (with $\mS$ as in Assumption (H) below) 
whose curvatures approximate a given real $(1,1)$-form. 
Typical sources of such sequences are discussed in 
Sections \ref{ss:2.2Diophantine} and \ref{ss:2.1NNTheorem}. 
The purpose of this paper is to develop the uniform analytic 
framework and its geometric applications, where 
the heat-kernel estimates and asymptotics are the central goal. 
The applications include the leading term of 
the holomorphic analytic torsion asymptotics, 
the abstract holomorphic Morse inequalities 
for $L^2$-cohomology, and singular Morse inequalities 
for general sequences of holomorphic line bundles with 
convergent Chern curvatures, as well as numerical 
positivity criteria for the real N\'eron--Severi classes on 
compact complex manifolds. In the subsequent paper \cite{LMMW2026b}, 
we continue to study the applications of our main results to 
more general non-compact settings, in particular, the smooth domains 
with certain convexity or concavity conditions.

Let $(X,J,\Theta)$ be a complex Hermitian manifold of dimension 
$n\geq 1$, let $g^{TX}:=\Theta(\cdot,J\cdot)$ be the associated 
Riemannian metric, and let $dv_X:=\Theta^n/n!$ denote the 
corresponding Riemannian volume form. Throughout this paper, 
we impose the main assumption:

\noindent
\setword{\textbf{Assumption (H)}}{AH}: 
Let $\mS=\{p_\nu:\nu\in\N^\ast\}\subset\R_+$,
where $0<p_1<p_2<\cdots$ and $p_\nu\to+\infty$,
and let $(\mL,h^{\mL}):=\{(L_p,h^{L_p})\}_{p\in\mS}$ be a sequence 
of holomorphic Hermitian line bundles on $X$. 
All limits and asymptotic relations
involving the sequence parameter $p$ are understood as
$p\to+\infty$ with $p\in\mS$.
Let $U\subset X$ be an open subset and 
$\omega\in\Omega^{1,1}(U,\C)\cap \Omega^2(U,\R)$.
There is a sequence $\mA:=\{\mA_p>0: p\in\mS\}$ satisfying
$\lim_{p\in\mS,\,p\to+\infty}\mA_p=+\infty$ such that, as
$p\to+\infty$ with $p\in\mS$,
\begin{equation}\label{eq-seq}
\mA_p^{-1}c_1(L_p,h^{L_p})|_U\longrightarrow\om
\quad\text{in the uniform }\mathscr{C}^\infty\text{-topology on }U.
\end{equation}
Here, uniform smooth convergence means convergence in every
$\mathscr C^k(U)$-norm induced by the Levi-Civita connection.
We call $\mA=\{\mA_p\}_{p\in\mS}$ the scaling sequence and $\omega$
the limit on $U$. No monotonicity of $\mA_p$ is required.

Let $(E,h^E)$ be a fixed holomorphic Hermitian vector bundle.
Let $\Omega^{r,q}(X,E)$ (resp. $L_{0,q}(X,E)$) be the space of
smooth $(r,q)$-forms (resp. $L^2$-integrable $(0,q)$-forms)
on $X$ with values in $E$. Let 
\begin{equation}\label{eq0.2a}
D_p=\sqrt{2}(\ddbar^{L_p\otimes E}+\ddbar^{L_p\otimes E,*})
\end{equation}
be the Dirac operator associated with $L_p\otimes E$.
Then \(D_p^2=2\square_{p}\), where $\square_{p}$ 
is the Kodaira Laplacian on $L_p\otimes E$.
Put $\bE_p=\Lambda^{0,\bullet}T^*X\otimes L_p\otimes E$.
For $u>0$, let $\exp(-uD_p^2)(x,x')$ denote the smooth kernel of the
heat operator $\exp(-uD_p^2)$ with respect to $dv_X(x')$. Thus 
$\exp(-uD_p^2)(x,x')$ maps $(\bE_p)_{x'}$ to
$(\bE_p)_x$, and for $s\in L^2(X,\bE_p)$ we have
\begin{equation} \label{eq0.3a}
  \bigl(\exp(-uD_p^2)s\bigr)(x)
  =\int_X \exp(-uD_p^2)(x,x')\,s(x')\,dv_X(x')
\end{equation}
as in \cite[(D.1.2)]{MR2339952}.
On the diagonal $x'=x$,
$(L_p)_x\otimes(L_p)_x^*$ is canonically identified with $\C$.
Since $D_p^2=2\square_p$ preserves form degree, its heat kernel
satisfies, as in \cite[(1.6.2)--(1.6.3)]{MR2339952},
\begin{equation}\label{eq0.4a}
  \exp(-uD_p^2)(x,x)
  \in\bigoplus_{q=0}^n\End\bigl(\Lambda^{0,q}T^*_xX\otimes E_x\bigr).
\end{equation}
For $\omega\in\Omega^{1,1}(X,\C)\cap\Omega^2(X,\R)$, 
let $\dot{R}_\om \in \End(T^{(1,0)}X)$ and $\om_d$ 
be defined as in Definition \ref{def:3.8R} with respect to $\Theta$.

Our first main result is the following.

\begin{thm}\label{thm:3.9heatkernel}
Let $X$ be a compact complex manifold of dimension $n$. 
Let $(\mL,h^{\mL})$ be a sequence of 
holomorphic Hermitian line bundles 
satisfying Assumption (H) on $X$ with $\mA=\{\mA_p\to+\infty\}$ 
    and the limit $\omega\in \Omega^{1,1}(X,\C)\cap\Omega^2(X,\R)$. 
    For $u>0$ and $k\in\N$, as $p\to+\infty$,
\begin{equation}\label{eq:heatkernelfunction}
\exp\left(-\frac{u}{\mA_p}D_p^2\right)(x,x)
=\frac{\mA_p^n}{(2\pi)^n}
 \frac{\det(\dot R_\omega)\exp(2u\omega_d)}
      {\det(1-\exp(-2u\dot R_\omega))}
 \otimes\Id_E+o_{\mathscr{C}^k}(\mA_p^n),
\end{equation}
where the remainder is taken in the $\mathscr{C}^k$-norm on
$\oplus_j \End(\Lambda^j(T^{*(0,1)}X)\otimes E)$, uniformly for
$u$ in compact subsets of $(0,+\infty)$.
\end{thm}
In \eqref{eq:heatkernelfunction}, an eigenvalue $\lambda=0$ 
of $\dot R_\omega$ contributes $(2u)^{-1}$ to
$\det(\dot R_\omega)/\det(1-e^{-2u\dot R_\omega})$.
The proof follows the analytic localization techniques developed 
in the tensor-power setting but
requires a uniform local analysis valid for a 
varying family of line bundles. This necessitates,
in particular, a \emph{uniform local trivialization} 
adapted to the sequence, a rescaling procedure for 
the Kodaira Laplacians, and uniform heat kernel bounds. 
For this purpose, in Section \ref{sec_abstract_hmi}, 
we adapt and combine the ideas of \cite[\S 1.6]{MR2339952} 
with the uniform local constructions in \cite{CLMM23}. 
The difference from \cite{CLMM23} is that, 
in Theorem \ref{thm:3.9heatkernel}, 
we do not assume any positivity of $\omega$ on $X$, 
and we work with an auxiliary holomorphic vector bundle $E$.

Our second main result concerns the Ray--Singer holomorphic analytic
 torsion of $L_p\otimes E$. Under an additional logarithmic 
 rate hypothesis (see Theorem \ref{thm:6.15B}), 
 we extend the Bismut--Vasserot theory \cite{MR1016875} of 
 holomorphic analytic torsion from tensor powers to sequences 
 $(L_p,h^{L_p})$ satisfying Assumption (H) with $\omega>0$ 
 on a compact Hermitian manifold.

Let $\Pi_p$ be the orthogonal projection from
$L^2_{0,\bullet}(X,L_p\otimes E)$ onto $\ker\square_p$,
and set $\Pi_p^\perp=\mathrm{Id}-\Pi_p$.
The torsion is encoded by the meromorphic continuation of
\begin{equation}\label{eq:0.6a}
\theta_p(z)
=-\Tr_s\!\bigl[N\square_p^{-z}\Pi_p^\perp\bigr],
\qquad \operatorname{Re}z>n,
\end{equation}
where $N$ is the number operator, i.e., 
$N|_{L^2_{0,j}}=j$, $\Tr_s$ denotes the
supertrace, and the complex power is taken on the
orthogonal complement of $\ker\square_p$; 
see Section \ref{ss:6.4torsion}.
This continuation is regular at $z=0$, and the holomorphic
analytic torsion is defined as $\exp(-\tfrac12\theta_p'(0))\in\R$.

\begin{thm}\label{thm:6.15B}
Let $(X,\Theta)$ be a compact Hermitian complex manifold of 
dimension $n$, and let $(E,h^E)$ be a holomorphic Hermitian vector 
bundle on $X$. Let $(\mL,h^{\mL})$ be a sequence of 
holomorphic Hermitian line bundles satisfying Assumption (H) 
on $X$ with $\mA=\{\mA_p\to+\infty\}$ and the limit 
$\omega\in \Omega^{1,1}(X,\C)\cap \Omega^2(X,\R)$. 
Assume that $\omega>0$ (hence $X$ is K\"{a}hler). 
Assume moreover that there exists a sequence
$\varepsilon_p>0$, $p\in\mS$, such that
$\varepsilon_p\log\mA_p\to0$ and, for every $k\in\N$, there is a
constant $C_k>0$, independent of $p$, satisfying
\begin{equation}\label{eq:0.7a}
 \left\|\mA_p^{-1}c_1(L_p,h^{L_p})-\omega\right\|_{\mathscr C^k(X)}
 \leq C_k\varepsilon_p,\qquad p\in\mS.
\end{equation}
Then as $p\to+\infty$, we have
\begin{equation}\label{eq:6.23torsion}
\theta'_p(0)=\frac{\rank(E)}{2}\int_X \log
\left(\det\left(\frac{\mA_p\dot{R}_\om}{2\pi}\right)\right)
e^{\mA_p\om}   + o(\mA_p^n).   
\end{equation}
\end{thm}
The condition \(\varepsilon_p\log \mA_p\to0\) holds whenever 
the normalized curvature errors are \(O(\mA_p^{-a})\) in every fixed 
\(\mathscr C^k\)-norm for some \(a>0\).
In particular, the Diophantine constructions of
Propositions \ref{prop:2.6forms} and \ref{prop:2.4torus}
satisfy this hypothesis by \eqref{eq:2.6forms} and \eqref{eq-principal}. 

Once the heat kernel asymptotics are in place, they imply the
holomorphic Morse inequalities as in \cite{MR2339952}.
When the complex manifold $X$ is compact, the sheaf cohomology groups 
$H^q(X,L_p\otimes E):=H^q(X,\mathcal{O}_X(L_p\otimes E))$ 
are isomorphic 
to the Dolbeault cohomology groups $H^{0,q}(X,L_p\otimes E)$, 
so that the heat kernel method and Theorem \ref{thm:3.9heatkernel} 
apply to deduce the holomorphic Morse inequalities, providing bounds 
on $\dim H^q(X,L_p\otimes E)$ in terms of the integrals of $\omega^n$
on index sets (see Theorem \ref{thm:HMI-compact-s}). 
On noncompact manifolds, such inequalities concern 
$L^2$ Dolbeault cohomology 
$H_{(2)}^{0,\bullet}(X,L_p\otimes E)$.
Assuming a \emph{fundamental estimate at infinity} outside 
a compact set $K\Subset X$ (Definition \ref{FdtEs}), 
we show that the spectral spaces localize near $K$ and allow 
heat-kernel estimates sufficient to pass from local expansions 
near $K$ to global asymptotic statements for $L^2$-cohomology. 
We obtain the following abstract holomorphic Morse inequalities.
%===
\begin{thm}\label{thm-l2hmi}
Let $(X,J,\Theta)$ be a complex Hermitian manifold of dimension $n$ 
which may have smooth boundary (we write $\mathring X$ for its interior), 
and let $(E,h^E)$ be a holomorphic Hermitian vector bundle on $X$. 
Assume that there exist a compact subset $K\subset X$ 
and an open subset 
$U\subset X$ (or $U\subset\mathring X$ if $X$ has boundary)
 with $K\subset U$ such that
\begin{enumerate}
\item[($\alpha$)] There exists a sequence of line bundles $(\mL,h^{\mL})$ on $X$
satisfying Assumption (H) on $U$ with $\mA=\{\mA_p\}_{p\in\mS}$ and
limit $\omega\in \Omega^{1,1}(U,\C)\cap\Omega^{2}(U,\R)$;
\item[($\beta$)]  There exists $m\in \N$ such that 
the fundamental estimate \eqref{eq-tfe} holds with 
the exceptional set $K$ for $(0,j)$-forms with values in 
$L_p\otimes E$ and all $j\leq m$, with the same scaling 
sequence $\{\mA_p\}_{p\in\mS}$ as in $(\alpha)$.
	    \end{enumerate}
Then, for any open set $U_0$ with smooth boundary such that 
$K\subset U_0\Subset U$, the following strong and weak 
Morse inequalities 
hold for every $j\leq m$ as $p\rightarrow+\infty$:
\begin{equation}
\sum_{\ell=0}^j(-1)^{j-\ell}\dim H_{(2)}^{0,\ell}(X,L_p\otimes E)\leq 
\rank(E)\frac{\mA_p^n}{n!}
\int_{U_0(\leq\,j\,,\,\omega)}(-1)^j\omega^n+o(\mA_p^n),
\label{eq:3.4Strong}
\end{equation}
and
\begin{equation}
\dim H_{(2)}^{0,j}(X,L_p\otimes E)\leq 
\rank(E)\frac{\mA_p^n}{n!}\int_{U_0(j\,,\,\omega)}(-1)^j\omega^n
+o(\mA_p^n).
\label{eq:2.20weak}
	\end{equation}
Therefore, we have
        	\begin{equation}
\frac{1}{\mA_p^n}\dim H_{(2)}^{0,j}(X,L_p\otimes E)\leq 
\frac{\rank(E)}{n!}\int_{K(j\,,\,\omega)}(-1)^j\omega^n +o(1).
\label{eq:2.20weaklim}
	\end{equation}
\end{thm}
We refer to Section \ref{ss:cohomology} for the definition of 
$L^2$ Dolbeault cohomology and to \eqref{eq:indexset} for 
the definition of the signature sets of $\om$. %

The holomorphic Morse inequalities for sequences of line bundles 
on compact $X$, Theorem \ref{thm:HMI-compact-s}, were previously 
studied by Laeng \cite{laeng:tel-00002098} and 
Demailly \cite{MR2684780}
(see also \cite{Demailly1985, MR2858170}), and for $E=\C$, 
an alternative Bergman kernel approach was
provided by Chiang \cite{Chiang:2024aa}, following the work 
of Berman \cite{RB:05} and of Hsiao--Marinescu \cite{MR3194375}.

Concretely, let $\mathrm{NS}_\R(X)\subset H^{1,1}_{\BC}(X,\R)$ be 
the N\'{e}ron--Severi subspace of $X$, consisting of real 
combinations of $c_1(L)$ with $[L]\in \mathrm{Pic}(X)$ in the 
real Bott--Chern cohomology group; 
see Definition \ref{defn:Neron-Severi}. 
If $[\omega]_{\BC}\in\NS_{\R}(X)$ and
$(\mL,h^{\mL}):=\{(L_p,h^{L_p})\}_p$ satisfy Assumption (H) with 
$\mA_p\to+\infty$ and limit $\omega$, we obtain
weak and strong Morse inequalities and, in particular, 
a lower bound for $\dim H^{0}(X,L_p\otimes E)$
in terms of $\int_{X(\le 1,\omega)}\omega^{n}$.
Motivated by this, we define the \emph{volume} of a sequence 
$(\mL,h^{\mL})$ satisfying Assumption (H) by
\begin{equation}\label{eq:intro-vol-seq}
  \vol_{H}(\mL):=\limsup_{\substack{p\to+\infty\\ p\in\mS}}
  \frac{n!}{\mA_p^{\,n}}\,\dim H^{0}(X,L_{p}).
\end{equation}
When $X$ is compact, Theorem \ref{thm:HMI-compact-s} yields
\begin{equation}\label{eq:0.13a}
\int_{X(\le 1,\omega)}\omega^{n}\ \le\ \vol_{H}(\mL)\ 
\le\ \int_{X(0,\omega)}\omega^{n}.
\end{equation}
Passing to the infimum over all sequences approximating 
a smooth form $\om$ in a given class
 $[\alpha]_{\BC}\in \NS_{\R}(X)$ defines an \textit{asymptotic volume} 
 $\vol_{H}([\alpha]_{\BC})$ (see \eqref{eq:defvolumeclass}).
 
The \textit{asymptotic volume} connects naturally with 
Demailly's asymptotic $0$-cohomology function 
$\widehat{h}^{0}(X,[\alpha]_{\BC})$ \cite{MR2684780, MR2858170}
 (see \eqref{eq:6.7demaillyh0}) and with Boucksom's volume function 
 $\Vol([\alpha]_{\BC})$, which is central to the 
 Boucksom--Demailly--P\u{a}un--Peternell framework 
 \cite{BOUCKSOM_2002, Boucksom_2012, MR2684780, Demailly_2004}; 
 see \eqref{eq:defVol}. With the convention adopted there, 
 $\Vol([\alpha]_{\BC})>0$ if and only if $[\alpha]_{\BC}$ contains 
 a K\"{a}hler current (equivalently, is a big class). 
 More discussions in this direction are collected in
Section \ref{sec_compact}; see also \cite{Xiao_2015,Popovici_2015,
Guedj_2022,Nystr_m_2019,Tosatti_2026}.

The other compact analytic result is the singular holomorphic Morse 
theorem, Theorem \ref{thm-sing-cmp}. 
For a fixed potential $\varphi$ with analytic
singularities, it estimates all groups
$H^q(X,L_p\otimes E\otimes\cJ(\mA_p\varphi))$. Its proof resolves 
the common singularity ideal and controls the
rounding errors of the resulting real divisor coefficients. 
Under the bounded mass property, in Theorem \ref{low-bd-psef-seq}, 
the singular holomorphic Morse inequalities also give a lower bound
 for the asymptotic dimension in terms of positive currents; 
 hence a volume formula of Boucksom's type in 
 Theorem \ref{cor-boucksom-type}. Finally, we write down in 
 Theorem \ref{thm:SJBT} the Shiffman--Ji--Bonavero--Takayama 
 current criteria for big
N\'{e}ron--Severi classes; see also \cite[Theorem 2.3.30]{MR2339952}. 

The paper is organized as follows.
Section \ref{sec_pre} fixes notation and presents motivating examples.
Section \ref{sec_abstract_hmi} provides a proof of 
Theorem \ref{thm:3.9heatkernel} using the techniques of analytic 
localization and a uniform local holomorphic trivialization of 
general sequences of line bundles.
Section \ref{section:torsions} studies the Bergman kernel, 
the spectral gap and the asymptotics of holomorphic analytic 
torsion for a sequence of line bundles satisfying Assumption (H) 
on a compact complex manifold.
Section \ref{section:HMInew} establishes 
the abstract Morse inequalities for sequences via heat kernel
asymptotics.
{Section \ref{sec_compact} proves Siegel's lemma and the Morse
 inequalities for sequences, and provides their algebraic 
 consequences on the volume functions and the nef and big classes
  in the real N\'{e}ron--Severi space.}
Section \ref{s6:singular} develops the singular Morse inequalities,
positive-current volume comparisons and bigness 
criteria of the Shiffman--Ji--Bonavero--Takayama type.\\

\noindent{\bf Acknowledgments}. 
{B.\ Liu is partially supported by NSFC No. 12601091 and 
by the University Start-up Fund (No. YJKY260008) of Great Bay University.}
{X.\ Ma is partially supported by the Nankai Zhide Foundation, NSFC No. 12621005,
Central Government-Guided Fund Project for Local Science 
 and Technology Development in Tianjin (No.\ 25ZYZYJC00010), 
 ANR-14-CE25-0012-01, 
and received funding through the Institutional Strategy of
the University of Cologne within the German Excellence Initiative.}
{G.\ Marinescu is partially supported 
by the DFG-funded project SFB TRR 191 `Symplectic Structures in Geometry, 
Algebra and Dynamics' (Project-ID 281071066\,--\,TRR 191),
and by the ANR-DFG project `QuasiDy\,--\,Quantization, Singularities, 
and Holomorphic Dynamics' (Project-ID 490843120).}
{H.\ Wang is supported by the CSC Visiting Scholarship 
(No. 202508410099), the Natural Science Foundation of Henan Province of China 
(Project No. 252300420324), the Science and Technology Tackling Project 
of Henan Province (Project No. 262102520039), the High-level Talent Research
Start-up Project Funding of Henan Academy of Sciences (Project No. 241819110), 
and the Scientific and Technological Research Project of 
Henan Academy of Sciences (Project No. 20262319005).}

\section{Notation and preliminaries}\label{sec_pre}
In this section we fix the geometric notation and the conventions for
$L^2$-cohomology used throughout the paper. Before turning to the
analytic estimates, we give two constructions of sequences satisfying
Assumption (H): one using Diophantine approximation and the other
using principal torus bundles.

This section is organised as follows. 
In Section \ref{ss:2.2Diophantine}, we explain the diophantine 
approximation the N\'{e}ron--Severi subspace in Bott-Chern cohomology. 
In Section \ref{ss:2.1NNTheorem} we explain it from the point of 
view of principal bundles. In Section \ref{ss:cohomology}, 
we recall the $L^2$-cohomology and Hodge theory.

Let $(X,J,\Theta)$ be a complex Hermitian manifold of 
dimension $n \geq 1$.
We do not assume that $X$ is compact unless explicitly stated.
Let $g^{TX}(\cdot,\cdot):=\Theta(\cdot, J\cdot)$ 
be the induced Riemannian metric. 
The corresponding Riemannian volume form is given by
\begin{equation}
    dv_X:=\frac{\Theta^n}{n!}\,.
\end{equation}
Let $\nabla^{TX}$ denote the Levi-Civita connection on 
$(TX, g^{TX})$, and $R^{TX}=(\nabla^{TX})^2$ the Riemannian curvature. 

Let \(H^\bullet(X,\mathbb{Z})\) 
(respectively, \(H^\bullet(X,\mathbb{R})\) 
and \(H^\bullet(X,\mathbb{C})\)) denote the sheaf cohomology groups of 
\(X\) with coefficients in \(\mathbb{Z}\) (respectively, 
\(\mathbb{R}\) and \(\mathbb{C}\)). Moreover, let 
\(H^\bullet_{\mathrm{dR}}(X)\) and \(H^{\bullet,\bullet}(X)\) 
denote the complex de Rham and Dolbeault cohomology groups of \(X\), 
respectively. Note that we always have a canonical isomorphism 
$H^\bullet_{\mathrm{dR}}(X)\simeq H^\bullet(X,\mathbb{C})$.

\subsection{Diophantine approximation on compact
 complex manifolds}\label{ss:2.2Diophantine}

When $X$ is compact, the approximation of any closed real 
$2$-form $\omega$ by a sequence of Hermitian
 (not necessarily holomorphic) line bundles has already been 
 discussed in the thesis of Laeng 
 \cite[II. Chapitre 1]{laeng:tel-00002098} and 
 in the paper by Demailly \cite{MR2684780}.

Now let $X$ be a compact complex manifold of dimension $n\geq 1$. Let 
\begin{equation}\label{eq:1.2a}
H^{1,1}_{\BC}(X):=\frac{\Ker d\cap \Omega^{1,1}(X,\C)}
{\partial\ddbar\, \cC^\infty(X,\C )}
\end{equation}
denote the space of $(1,1)$-Bott--Chern classes on $X$, and 
let $H^{1,1}_{\BC}(X,\R)$ be the real subspace of 
$H^{1,1}_{\BC}(X)$ consisting of the real $(1,1)$-Bott--Chern 
classes, that is, the classes fixed by the complex conjugation
 on $(1,1)$-forms. Let $\mathrm{Pic}(X)$ be the Picard group 
 of $X$ consisting of the isomorphism classes of holomorphic 
 line bundles on $X$. A class 
 $[\alpha]_{\BC}\in H^{1,1}_{\BC}(X,\R)$ is in the image 
 of the first Chern class 
 $c_1: \mathrm{Pic}(X)\to H^{1,1}_{\BC}(X,\R)$ 
 if and only if it is integral (see \cite[\S 5.4]{MR0111056}), 
 that is, its image under the canonical morphism 
 $H^{1,1}_{\BC}(X,\R) \to H^2(X,\R)$ lies in the image 
 of $H^2(X,\Z) \to H^2(X,\R)$.

To build a holomorphic line bundle from an integral real 
$(1,1)$ Bott--Chern class, we use the following Koszul--Malgrange 
theorem (see \cite{Koszul1958}), 
which extends a result of A. Grothendieck.
\begin{thm}\label{thm:2.1NN}
Let $X$ be a complex manifold, and let $E$ be a smooth 
complex vector bundle on $X$ of finite rank. 
Assume that $\nabla^E$ is a connection such that its curvature $R^E$ 
is of complex type $(1,1)$. Then there exists a unique complex 
structure on $E$ such that $E\to X$ is a holomorphic vector bundle, 
and $(\nabla^E)^{0,1}=\ov{\partial}^E$. Moreover, 
if $\nabla^E$ preserves a Hermitian metric $h^E$ on $E$,
then $\nabla^E$ is the Chern connection of $(E,h^E)$
for this holomorphic structure.
\end{thm}

The $\partial\ov\partial$-Lemma means that every $d$-exact
form of pure type is $\partial\ov\partial$-exact.
Equivalently, the natural map from Bott--Chern to de Rham cohomology
is injective in every bidegree; one then also 
has the natural isomorphism 
$H^{\bullet,\bullet}_{\BC}(X)\simeq H^{\bullet,\bullet}(X)$; 
see \cite{MR382702,MR3032326}.

\begin{thm}[{see \cite[Lemma 5.11, Corollary 5.23]{MR382702}, 
\cite[Corollary 2.1]{MR3137419},
\cite[Lemma 1.5.1]{MR2339952}}]\label{thm:ddbarlemma}
    The $\partial\ov{\partial}$-Lemma holds
for compact Kähler manifolds, compact Moishezon manifolds, 
and compact complex manifolds of Fujiki class $\mC$.
\end{thm}

Recall that the Bott--Chern cohomology group $H^{1,1}_{\BC}(X,\R)$ 
can also be defined by real currents instead of smooth forms and 
is canonically isomorphic to the kernel space of 
the Kodaira--Spencer Laplacian (see \cite[\S 2.2]{MR4696610}), 
whose elements are called Bott--Chern harmonic forms.

\begin{thm}[{cf. \cite[II. Th\'{e}or\`{e}me 1.3]{laeng:tel-00002098}}] 
  Assume $X$ to be a compact complex manifold with 
  $b_2(X):=\dim_\R H^2(X,\R)\geq 1$. For any closed smooth real 
  $(1,1)$-form $\alpha$ on $X$, there exists a sequence of 
  closed smooth $2$-forms $\{\alpha_p\}_{p\in\N}$ on $X$ and 
  a strictly increasing sequence $\{\mA_p\}_{p\in\N}\subset \N$ 
  such that 
\begin{equation}
    [\alpha_p]\in H^2(X,\Z),
\end{equation}
and for each $k\in\N$, there exists $C_k>0$ such that
\begin{equation}
  \|\mA_p\alpha-\alpha_p\|_{\mathscr{C}^k(X)}
  \leq C_k \mA_p^{-1/b_2(X)}.
\end{equation}  
\end{thm}

\begin{defn}\label{defn:Neron-Severi}
   Let $\mathrm{NS}_\R(X)\subset H^{1,1}_{\BC}(X,\R)$ denote the 
   subspace consisting of real combinations of $c_1(L)$ with 
   $[L]\in \mathrm{Pic}(X)$. The subspace $\mathrm{NS}_\R(X)$ 
   is called the N\'{e}ron--Severi subspace.
\end{defn}

Note that the Picard number $\rho(X):=\dim_\R \mathrm{NS}_\R(X)$ may 
be smaller than $\dim_{\R} H^{1,1}_{\BC}(X,\R)$. A well-known example 
is a generic complex torus of dimension $n\geq 2$, 
for which $\rho(X)=0$, whereas $\dim_\R H^{1,1}_{\BC}(X,\R) = n^2$; 
see \cite[Remark 3.11]{Birkenhake_1999}. 
For a simply connected compact K\"ahler Calabi--Yau threefold \(X\),
we have \(H^{0,2}(X)=0\) (see \cite[Example 5.3.2]{MR2003030}).
 By Hodge symmetry, \(H^{2,0}(X)=0\);
hence \(H^2(X,\mathbb C)\simeq H^{1,1}(X)\simeq H^{1,1}_\BC(X)\).
Then the Lefschetz \((1,1)\) Theorem and the 
\(\partial\bar\partial\)-Lemma imply 
$\mathrm{NS}_\R(X)= H^{1,1}_\BC(X,\R)$, that is, 
$\rho(X)=\dim_{\R}H^{1,1}_{\BC}(X,\R)$.

\begin{prop}\label{prop:2.6forms}
 Let $X$ be a compact complex manifold with $\rho(X)\geq 1$. 
 Let $\alpha\in \Omega^{1,1}(X,\C)\cap\Omega^{2}(X,\R)$ be 
a closed form. Then $[\alpha]_\BC\in \mathrm{NS}_\R(X)$ 
if and only if there exists a sequence of closed smooth real 
$(1,1)$-forms $\{\alpha_p\}_{p\in\N}$ on $X$ and a strictly 
increasing sequence $\{\mA_p\}_{p\in\N}\subset \N^\ast$, such that 
\begin{equation}\label{eq:1.4a}
    [\alpha_p]\in H^2(X,\Z),
\end{equation}
and for each $k\in\N$, there exists $C_k>0$ such that
\begin{equation} \label{eq:2.6forms}
  \left\|\alpha-\frac{1}{\mA_p}\alpha_p\right\|_{\mathscr{C}^k(X)}
  \leq \frac{C_k}{\mA_p^{1+\frac{1}{\rho(X)}}}. 
\end{equation}
Moreover, in this case, for each $p$, there exists a 
holomorphic Hermitian line bundle $(L_p,h^{L_p})$ on $X$ 
such that $c_1(L_p,h^{L_p})=\alpha_p$.
\end{prop}
\begin{proof}
Let us begin with the last statement: if 
$\alpha_p\in\Omega^{1,1}(X,\C)\cap\Omega^{2}(X,\R)$ 
is $d$-closed with $[\alpha_p]\in H^2(X,\Z)$, then there is 
a holomorphic Hermitian line bundle $(L_p,h^{L_p})$ on $X$ such that 
$c_1(L_p,h^{L_p})=\alpha_p$. Indeed, since $[\alpha_p]\in H^2(X,\Z)$, 
there exists a smooth complex line bundle $L_p\to X$ 
such that $c_1(L_p)=[\alpha_p]$.
Take any Hermitian metric $h^{L_p}$ on $L_p$, and 
let $\nabla^{L_p,0}$ be any Hermitian connection of 
$(L_p, h^{L_p})$ with curvature form 
$\sqrt{-1}R^{L_p,0}\in\Omega^2(X,\R)$. Then the real form 
$\frac{\sqrt{-1}}{2\pi} R^{L_p,0}$ lies in the same real 
de Rham class as $\alpha_p$. Consequently, there exists 
$\beta\in\Omega^{1}(X,\R)$ such that
\begin{equation}\label{eq:1.6a}
  \frac{\sqrt{-1}}{2\pi} R^{L_p,0}=\alpha_p+d\beta.
  \end{equation}
Set the connection
\begin{equation}\label{eq:1.7a}
  \nabla^{L_p}:=\nabla^{L_p,0}+2\pi\sqrt{-1}\beta,
\end{equation}
which still preserves $h^{L_p}$. Moreover,
\begin{equation}\label{eq:1.8a}
  \frac{\sqrt{-1}}{2\pi} R^{L_p}
:=\frac{\sqrt{-1}}{2\pi} (\nabla^{L_p})^2=\alpha_p.
\end{equation}
Then we can apply Theorem \ref{thm:2.1NN}.

 We now address the first part of this proposition. 
 The direction $\Longleftarrow\,$ is clear by 
 Theorem \ref{thm:2.1NN} and the definition of $\mathrm{NS}_\R(X)$. 
 We assume $[\alpha]_\BC\in \mathrm{NS}_\R(X)$ to be nonzero; 
 then there exist $[F_1]$, $\cdots$, $[F_d]\in\mathrm{Pic}(X)$ 
 with $1\leq d\leq\rho(X)$, and $a_1,\ldots, a_d\in\R$, such that
  \begin{equation}\label{eq:1.9a}
    [\alpha]_\BC=\sum_{j=1}^d a_j c_1(F_j)\in H^{1,1}_{\BC}(X,\R).
    \end{equation}

  By Dirichlet's approximation theorem 
  (see also \cite[II. \S 1.1]{laeng:tel-00002098}), 
  there exists a strictly increasing sequence 
  $\{\mA_p\}_{p\in\N}\subset \N$, a constant $C>0$, and 
  a sequence of integral vectors 
 $\{(b_{p,1},\ldots,b_{p,d})\}_{p\in\N}\subset\Z^d$ such that
  \begin{equation}
      \left\|\mA_p (a_1,\ldots,a_d)
    -(b_{p,1},\ldots, b_{p,d})\right\|\leq C\mA_p^{-1/d}.
    \end{equation}
Set $L_p:=\otimes_{j=1}^d F_j^{b_{p,j}}$. Then we have
\begin{equation}
\left\|\mA_p [\alpha]_\BC-c_1(L_p)\right\|\leq C\mA_p^{-1/d} 
\leq  C\mA_p^{-1/\rho(X)},
  \label{eq:2.6coh}
\end{equation}
  where the constant $C>0$ may be a different one.

Let $\mathcal{H}$ map a class in $H^{1,1}_{\BC}(X,\R)$ to 
its Bott--Chern harmonic representative \cite[\S 2.2]{MR4696610}, 
and set 
$\alpha_p:=\mA_p\alpha+\mathcal{H}(c_1(L_p)-\mA_p[\alpha]_\BC)$. 
Then $[\alpha_p]_\BC=c_1(L_p)$, and, since $\mathcal{H}$ is
 linear with finite-dimensional range, \eqref{eq:2.6coh}
  implies \eqref{eq:2.6forms}.
\end{proof}

Using the $\partial\ov{\partial}$-Lemma, the following lemma is clear.
\begin{lemma}\label{lm:2.11lemma}
    Let $X$ be a compact complex manifold satisfying the 
    $\partial\ov{\partial}$-Lemma. Suppose that 
    $\alpha\in \Omega^{1,1}(X,\C)\cap\Omega^{2}(X,\R)$ 
    is a closed form with $[\alpha]_\BC\in \mathrm{NS}_\R(X)$. 
    Then there exists a sequence of holomorphic line bundles 
    $L_p\to X$ such that for any closed 
    $\alpha'\in \Omega^{1,1}(X,\C)\cap\Omega^{2}(X,\R)$ 
    that is $d$-cohomologous to $\alpha$, there is a 
    smooth Hermitian metric $h^{L_p\prime}$ on $L_p$ for 
    each $p$ such that $\alpha'_p:=c_1(L_p, h^{L_p\prime})$ 
    approximates $\alpha'$ as in \eqref{eq:2.6forms}.
\end{lemma}

\subsection{Principal bundles}\label{ss:2.1NNTheorem}

Let $\mathbb{T}^m:=\R^m/\Z^m$ (or simply $\bbT$) denote a 
real torus of dimension $m\geq 1$ with Lie algebra $\kt=\R^m$. 
Let $\pi: P_\bbT \to X$ be a $\bbT$-principal bundle over the 
complex manifold $X$. The space of connection forms on 
$P_\bbT$ is given as follows:
\begin{equation}
\mathrm{Conn}(P_\bbT\to X):=\{\gamma\in\Omega^{1}(P_\bbT, \kt)\,:\, 
\text{ for } g\in \bbT,\, v\in\kt,\, 
\text{ we have } R^\ast_g \gamma=\gamma,\, \gamma(v_P)=v\,\},
\end{equation}
where 
$R_g$ denotes the right action of $\bbT$ 
on $P_\bbT$ defined by $R_g(x)=x\cdot g$  and $v_P$ denotes 
the vector field on $P_{\bbT}$ defined by 
$v_P(x):=\frac{\partial}{\partial t}|_{t=0} xe^{tv}$.
The adjoint bundle $\mathrm{Ad}(\kt):=P_\bbT\times_\bbT \kt\to X$ 
can be identified canonically 
with the trivial bundle $\kt$ over $X$, so that for any 
$\gamma\in  \mathrm{Conn}(P_\bbT\to X)$, we have the curvature form
\begin{equation}
    \Omega_\gamma=d\gamma\in\Omega^2(X,\kt).
\end{equation}

Let $\widehat{\bbT}$ be the unitary dual of $\bbT$ 
consisting of all the irreducible unitary representations of $\bbT$. 
Then we can identify 
$$\widehat{\bbT}\simeq \Z^m$$
via the following correspondence: for each 
$W:=(w_1, \ldots, w_m)\in\Z^m$, we define 
the unique irreducible representation of $\bbT$ on 
$\C$ for $g=(g_1,\cdots, g_m)\in \R^m/\Z^m=\bbT$ via
$$g\mapsto e^{2\pi\sqrt{-1} \langle W, g\rangle} \in \mathbb{S}^1,$$
where $\langle\cdot,\cdot\rangle$ denotes the inner product on $\R^m$. 
Let $L_W$ be the line bundle on $X$ defined by the above unitary 
representation $W$ and the principal bundle $\pi: P_{\bbT}\to X$, 
equipped with the Hermitian metric $h^{L_W}$ induced 
by the standard Hermitian metric on $\C$. 
Then $\gamma$ induces a Hermitian connection on $L_W$, and we have
\begin{equation}\label{eq:2.12chernform}
c_1(L_W,h^{L_W})=-\langle W, \Omega_\gamma\rangle\in\Omega^2(X,\R).
\end{equation}

We provide a different point of view on 
Proposition \ref{prop:2.6forms} in terms of $\bbT$-principal bundles. 
For a given Hermitian line bundle $(L,h^L)$ on $X$, define 
\begin{equation}\label{eq:2.13circle}
    P_L:=\{(x,v) \,:\, x\in X, v\in L_x, h^L_x(v,v)=1\}
\end{equation}
as a real submanifold of the total space of $L$. Note that 
we identify $\mathbb{S}^1:=\R/\Z$. Then the canonical projection 
$\pi: P_L\to X$ defines an $\mathbb{S}^1$-principal bundle on $X$. 
Let $\tau\in\mathscr{C}^\infty(P_L, \pi^\ast L)$ be 
a smooth section such that $\tau(x,v)=v$. Let $\nabla^L$ 
be the Chern connection of $(L,h^L)$. 
Define $\eta\in\Omega^1(P_L, \mathbb{R})$ as follows,
\begin{equation}
    \pi^\ast(\nabla^L)\tau=2\pi \sqrt{-1}\eta\tau.
\end{equation}
In fact, $\eta$ is a connection form of the $\mathbb{S}^1$-principal 
bundle $\pi: P_L\to X$. Moreover, we have the 
identification of complex line bundles 
$L\simeq P_L\times_{\mathbb{S}^1}\mathbb{C}$,
and the connection form $\eta$ gives exactly 
the Chern connection $\nabla^L$ on $L$.

More precisely, if $v$ is a local holomorphic frame of 
$L$ on an open chart $U$ of $X$ with local weight function 
$\varphi$, that is, $h^L(v,v)=e^{-
\varphi}$, then $u=e^{\varphi/2}v$ defines a unit
local frame of $L$ on $U$. In the coordinates 
$(x,t)\mapsto e^{2\pi\sqrt{-1}t}u(x)$ of $\pi^{-1}(U)$,
$t\in\R/\Z$, we have
\begin{equation}
    \eta=dt+\frac{\sqrt{-1}}{4\pi}\pi^\ast(\partial \varphi 
    -\overline{\partial}\varphi).
\end{equation}

Suppose now that $X$ is compact and 
$m:=\rho(X)=\dim_\R \NS_\R(X)\geq 1$, and let $L_j$, 
$j=1,\cdots, m$, be a set of holomorphic line bundles on 
$X$ such that $c_1(L_j)$, $j=1,\cdots, m$, form a real basis 
of $\NS_\R(X)$. If a closed form 
$\alpha\in\Omega^{1,1}(X,\mathbb{C})\cap \Omega^2(X,\mathbb{R})$ 
defines a nonzero Bott--Chern class $[\alpha]_\BC\in\NS_\R(X)$, 
then, as in the proof of Proposition \ref{prop:2.6forms}, 
we can equip each $L_j$ with a smooth Hermitian metric 
$h^{L_j}$ such that there exists a real vector 
$W_\alpha=(w_1,\ldots, w_m)\in\R^m$ such that
\begin{equation}\label{eq:2.15alpha}
    \alpha=\sum_{j=1}^m w_j c_1(L_j,h^{L_j}).
\end{equation}
As in \eqref{eq:2.13circle}, we define 
a $\bbT^m$-principal bundle on $X$
\begin{equation}
    P_{\bbT^m}=\{(x,v_1,\ldots, v_m)\,:\, x\in X, 
    v_j\in L_{j,x}, h^{L_j}_x(v_j,v_j)=1, j=1, \dots, m\},
\end{equation}
and the connection form $\gamma=(\eta_1,\ldots, \eta_m)\in 
\Omega^1(P_{\bbT^m},\R^m)$ associated with the Chern connections 
$\nabla^{L_j}, j=1,\ldots, m$. As a consequence, the curvature 
$\Omega_\gamma$ is of complex type $(1,1)$, 
and we can rewrite \eqref{eq:2.15alpha} as follows,
\begin{equation}
    \alpha=-\langle W_\alpha,\Omega_\gamma\rangle
    \in \Omega^{1,1}(X,\mathbb{C})\cap \Omega^2(X,\mathbb{R}).
\end{equation}
Therefore, by \eqref{eq:2.12chernform}, in the spirit of 
Proposition \ref{prop:2.6forms}, to approximate $\alpha$ by 
a sequence of holomorphic Hermitian line bundles on a compact 
complex manifold $X$, it is enough to approximate the real 
vector $W_\alpha\in\R^m$ by a sequence of vectors $\frac{W_p}{A_p}$ 
where $A_p\in \R_{>0}$ with $A_p\nearrow +\infty$ and 
$W_p\in \Z^m$. We summarize this result as follows, 
which also holds in the noncompact setting.

\begin{prop}\label{prop:2.4torus}
Let $(X,\Theta)$ be a complex Hermitian manifold with a 
$\bbT$-principal bundle $\pi: P_{\bbT}\to X$, and let 
$\gamma\in \mathrm{Conn}(P_\bbT\to X)$ be such that 
$\Omega_\gamma$ is of complex type $(1,1)$. 
We also assume $\Omega_\gamma$ and all its derivatives are 
uniformly bounded on $X$, with respect to the Levi-Civita connection 
and the $\cC^\infty$-norm induced by $\Theta$.

For any $W\in\R^m$, there exist integral vectors $W_p\in \Z^m$ 
and positive numbers $\mA_p\nearrow+\infty$, $p\in\N$, 
such that the holomorphic Hermitian line bundles $(L_p,h^{L_p})$ 
induced by $\gamma$ and $W_p\in \widehat{\bbT}$ satisfy
\begin{equation}\label{eq-principal}
\mA_p^{-1}c_1(L_{p},h^{L_{p}})=\om+O(\mA_p^{-\frac{m+1}{m}})\,,\;\;
 \text{ in } \mathscr{C}^\infty \text{-topology },
\end{equation}
where $\omega:=-\langle W,\Omega_\gamma\rangle 
\in\Omega^{1,1}(X,\C)\cap \Omega^2(X,\R)$.
\end{prop}

\subsection{\texorpdfstring{$L^2$}-cohomology 
and Hodge theory}\label{ss:cohomology}

Let $(X,J,\Theta)$ be a complex Hermitian manifold of 
dimension $n \geq 1$ which may have boundary and 
$g^{TX}=\Theta(\cdot,J\cdot)$. Let $(F, h^F)$ be a 
holomorphic Hermitian vector bundle over $X$. 
The sheaf cohomology $H^q(X,F)$ for holomorphic sections of 
$F$ is isomorphic to the Dolbeault cohomology $H^{0,q}(X,F)$. 
We now introduce the $L^2$-cohomology.

Let $r,q\in \N$ with $0\leq r,q\leq n$. Let $\Omega_0^{r,q}(X, F)$ 
be the space of smooth compactly supported $(r,q)$-forms 
with values in $F$.     
The $L^2$-scalar product on $\Omega_0^{r,q}(X, F)$ is given by 
\be
\langle s_1,s_2 \rangle_{L^2}:=\int_X \langle s_1(x), 
s_2(x) \rangle_{h^F\!,\,\Theta}\, dv_X(x),
\ee
where $dv_X=\Theta^n/n!$ is the volume form of $X$.
We denote the corresponding $L^2$-norm by $\|\cdot\|_{L^2}$ 
and the $L^2$ completion of $\Omega_0^{r,q}(X,F)$ by $L^2_{r,q}(X,F)$. 
Let $$\ddbar^F: \Dom(\ddbar^F)\cap L^2_{r,q}(X,F)\rightarrow 
L^2_{r,q+1}({X}, F)$$ 
be the maximal extension of the Cauchy--Riemann operator. 
Sometimes we will use $\ddbar$ instead of $\ddbar^F$ 
to simplify the notation. Let $\ddbar^{F*}$ be 
the Hilbert space adjoint of $\ddbar^F$.

Further, we define the Gaffney extension of the Kodaira Laplacian by
\begin{equation}
\begin{split}
\Dom(\square^F)&=\{ s\in \Dom(\ddbar^F)\cap 
\Dom(\ddbar^{F*}) : \ddbar^F s \in \Dom(\ddbar^{F*}),  
\ddbar^{F*}s \in \Dom(\ddbar^F)  \},\\
\square^F&:=\ddbar^F \ddbar^{F*}+\ddbar^{F*}\ddbar^F.
\end{split}
\end{equation} 
It is a positive self-adjoint extension of the Kodaira Laplacian 
\cite[Proposition 3.1.2]{MR2339952}. We denote the space of harmonic 
$(r,q)$-forms with values in $F$ by
\begin{equation}
\cH^{r,q}({X}, F):=\Ker (\square^F)\cap L^2_{r,q}(X,F)=
\{ s\in \Dom(\square^F)\cap L^2_{r,q}(X,F): \square^F s=0 \}.
\end{equation}
The reduced $L^2$-Dolbeault cohomology is defined by 
\begin{equation}%
\overline{H}^{r,q}_{(2)}(X,F):=
\dfrac{\Ker(\ddbar^{F})\cap  L^2_{r,q}(X,F)}{[\Im(\ddbar^{F}) 
\cap L^2_{r,q}(X,F)]},
\end{equation}
where $[V]$ denotes the closure of the space $V$. 
By the weak Hodge decomposition (see \cite[(3.1.21) 
and (3.1.22)]{MR2339952}),  
\begin{equation}%
\overline{H}^{r,q}_{(2)}(X,F)\cong \cH^{r,q}(X,F).
\end{equation}
The (non-reduced) $L^2$-Dolbeault cohomology is defined by 
\begin{equation}
H^{r,q}_{(2)}(X,F):=\dfrac{\Ker(\ddbar^{F})
\cap  L^2_{r,q}(X,F) }{ \Im( \ddbar^{F}) \cap L^2_{r,q}(X,F)}.
	\end{equation}
We say that the fundamental estimate holds in bidegree 
$(r,q)$ forms with values in $F$ 
if there exists a compact subset $K\subset X$ 
with $K\cap \partial X=\emptyset$ and $C>0$ such that 
\begin{equation}
\|s\|^2_{L^2(X)}\leq C\left(\|\ddbar^F s\|^2_{L^2(X)}+
\|\ddbar^{F*}s\|^2_{L^2(X)}+\int_K|s|^2dv_X\right),
\label{eq:2.12FE}
\end{equation}
for $s\in \Dom(\ddbar^F)\cap\Dom(\ddbar^{F*})\cap L^2_{r,q}(X,F)$. 
If the fundamental estimate holds, then the reduced and non-reduced 
$L^2$ Dolbeault cohomology groups coincide;
 see \cite[Theorem 3.1.8]{MR2339952}.

\section{Asymptotics of heat kernels for a sequence 
of line bundles}\label{sec_abstract_hmi}

In this section we prove Theorem \ref{thm:3.9heatkernel} by
following the methods of \cite{MR886814},
\cite[\S1.6]{MR2339952} and \cite{CLMM23}.
Throughout Section \ref{sec_abstract_hmi}, $X$ is compact and the
holomorphic Hermitian line bundles $(L_p,h^{L_p})$, $p\in\mS$, 
satisfy Assumption (H) on $X$ with scaling sequence $\mA$ 
and limit $\omega$.
We use the metric and volume conventions of Section \ref{sec_pre}.

This section is organized as follows. 
In Section \ref{ss:3.1Localization} we explain analytic localization 
and uniform local trivializations. In Section \ref{ss:3.2new} 
we explain heat kernel asymptotics of local models. 
In Section \ref{ss:3.3proof} we prove Theorem \ref{thm:3.9heatkernel}. 

\subsection{Analytic localization and uniform local 
trivializations}\label{ss:3.1Localization}

Let $(E,h^E)$ be fixed. We write $\nabla^E$, $\nabla^{L_p}$ and
$\nabla^{L_p\otimes E}$ for Chern connections and $R$ for their
curvatures; thus $c_1(L_p,h^{L_p})=\frac{\sqrt{-1}}{2\pi}R^{L_p}$.
Set
\begin{equation}\label{eq:3.1notation}
\begin{split}
&\bE_p^j=\Lambda^j(T^{*(0,1)}X)\otimes L_p\otimes E,\quad 
\bE_p=\oplus_j \bE^j_p,\\
&\ddbar^E_p:=\ddbar^{L_p\otimes E},\quad \ddbar^{E,*}_p:=
\ddbar^{L_p\otimes E,*},\quad \square_p:=\square^{L_p\otimes E}=
\ddbar^E_p \ddbar^{E,*}_p+\ddbar^{E,*}_p\ddbar^E_p.
\end{split}
\end{equation}

Let us consider the Gaffney extension $\square_p$ of 
the Kodaira Laplacian acting on $L_p\otimes E$. We will 
consider the normalized Laplacian $\frac{1}{\mA_p}\square_p$.

Set $D_p=\sqrt2(\ddbar^{L_p\otimes E}+\ddbar^{L_p\otimes E,*})$,
so $D_p^2=2\square_p$. We use the Bismut connections and the Clifford
action of \cite[\S1.4]{MR2339952}. If
$S=\widetilde\nabla^{TX}-\nabla^{TX}$, where
$\widetilde\nabla^{TX}$ is the Chern connection on $TX\otimes\C$,
the induced connection on $\Lambda^{0,\bullet}$ is
\begin{equation}
\nabla^{B,\Lambda^{0,\bullet}}:=\nabla^{B}+\sum_j\langle S(\cdot)w_j,
\ov w_j \rangle,
\label{eq:Bismutconnection}
\end{equation}
where $(w_j)$ is a unitary frame of $T^{(1,0)}X$. Let
$\Delta^{B,\bE_p}$ be the Bochner Laplacian of
$\nabla^{B,\bE_p}=\nabla^{B,\Lambda^{0,\bullet}}\otimes1+
1\otimes\nabla^{L_p\otimes E}$.
Write $\,{}^c$ for the resulting Clifford action on differential forms.
With $r^X$ the scalar curvature, Bismut's Lichnerowicz formula
\cite[Theorem 1.4.7]{MR2339952} reads
  \begin{equation}
     D_p^2=\Delta^{B,\bE_p}+\frac{r^X}{4}+
     {}^c(R^{L_p\otimes E}+\frac{1}{2}\mathrm{Tr}[R^{T^{(1,0)}X}])+
    \frac{\sqrt{-1}}{2}{}^c(\ov{\partial}\partial \Theta)-
     \frac{1}{8}|(\partial-\ov{\partial})\Theta|^2.
    \label{eq:3.14Lich}
  \end{equation}

\begin{defn}\label{def:3.8R}
For a real $(1,1)$-form $\omega$, put $R_\omega=-2\pi\sqrt{-1}\omega$
and define $\dot R_\omega$ by
$R_\omega(U,\overline V)=\langle\dot R_\omega U,\overline V\rangle$
for $U,V\in T^{(1,0)}X$. In a unitary frame $(w_j)$ with dual $(w^j)$,
set
\begin{equation}\label{eq:3.16Paris}
\omega_d=-\sum_{j,\ell}R_\omega(w_j,\overline w_\ell)
 \overline w^\ell\wedge\iota_{\overline w_j}
\end{equation}
with $\iota_\bullet$ the contraction.
\end{defn}

Choose $0<r_0<\tfrac14\operatorname{inj}^X$ with 
$\operatorname{inj}^X$ the injective radius of $X$ and a finite
cover $\{B^X(x_i,4r_0)\}_{i=1}^{N_0}$ of $X$. 
We use the normal coordinates on $B^X(x_i,4r_0)$
\cite[\S1.2.1]{MR2339952}. We identify
$TX$, $E$, $L_p$, and $\Lambda^{0,\bullet}$ with their fibers 
at $x_i$ by parallel transport with respect to 
$\nabla^{TX}$, $\nabla^E$, $\nabla^{L_p}$, and
$\nabla^{B,\Lambda^{0,\bullet}}$ along the curve 
$[0,1]\ni u\rightarrow uZ$. Write $\Gamma^E$, $\Gamma^{L_p}$, and
$\Gamma^{B,\Lambda^{0,\bullet}}$ for the corresponding connection forms.
In these trivializations, $\nabla_V$ denotes ordinary differentiation 
in the direction $V$.
With a subordinate partition of unity 
$\{\varphi_i\}_i$ to $\{B^X(x_i,4r_0)\}_i$, the Sobolev norm
of \cite[(1.6.5), (A.3.1)]{MR2339952} is
	\begin{equation}
\|s\|^2_{\bH^\ell(p)}:=\sum_{i=1}^{N_0}\sum_{k=0}^\ell
\sum_{i_1,\cdots,i_k=1}^{2n}\|\nabla_{e_{i_1}}\cdots 
\nabla_{e_{i_k}}(\varphi_i s )\|_{L^2}^2.
\label{eq:3.16paris}
	\end{equation}
Here $\{e_i\}_i$ is an orthonormal basis of $T_{x_i}X$;
$\bH^\ell(X,\bE_p)$ is the completion of $\cC^\infty(X,\bE_p)$ 
in this norm. For the radial vector field $\mR=\sum_jZ_je_j$,
Cartan's formula gives \cite[(1.2.32)]{MR2339952},
\begin{equation}
  \frac{\sqrt{-1}}{2\pi}L_\mR \Gamma^{L_p}=\iota_\mR c_1(L_p,h^{L_p}).
  \label{eq:3.18Paris}
\end{equation}
Thus, by \cite[(1.36)]{CLMM23}, 
\begin{equation}\label{eq-clmm-1.36}
  \Gamma^{L_p}_Z=\int_0^1 (L_\mR \Gamma^{L_p})_{tZ}dt
  =\int_0^1 (\iota_\mR R^{L_p})_{tZ}dt.
\end{equation}
Now set
\begin{equation}
    \eta_p:=\mA_p^{-1}c_1(L_p,h^{L_p})-\omega,
\qquad
\frac{\sqrt{-1}}{2\pi}R^{L_p}=\mA_p(\omega+\eta_p).
\label{eq3.8a}
\end{equation}
By Assumption (H), $\eta_p\to0$ in the
$\mathscr C^\infty$-topology. Choose a sequence
$(\varepsilon_p)_{p\in\mS}$, with $\varepsilon_p>0$ and 
$\varepsilon_p\to0$, such
that, for every $k\in\N$, there exists $C_k>0$ satisfying
\begin{equation}
    \|\eta_p\|_{\mathscr{C}^k(X)}\leq C_k\varepsilon_p,
    \qquad p\in\mS.
    \label{eq:3.23Decay}
\end{equation}
Without loss of generality, we can assume that 
$0<\varepsilon_p\leq1$ holds for all $p$.
Set 
\begin{equation}
    \frac{\sqrt{-1}}{2\pi}\Gamma_Z:=\int_0^1 (\iota_\mR \om)_{tZ}dt.
    \label{eq:3.21Paris}
\end{equation}
We have 
\begin{equation}\label{eq:radial-connection-error}
\Gamma^{L_p}_Z=\mA_p\left(\Gamma_Z-2\pi\sqrt{-1}
 \int_0^1 (\iota_\mR \eta_p)_{tZ}dt\right). 
\end{equation}
Equations \eqref{eq:radial-connection-error} and
\eqref{eq:3.23Decay} bound all connection coefficients by $O(\mA_p)$
in each fixed smooth norm. Hence, the elliptic argument of
\cite[Lemma 1.6.2]{MR2339952} and \cite[(1.41)]{CLMM23} 
gives the following estimates with constants independent of $p$.
\begin{lemma}\label{lm:3.11paris}
For every $m\in\N$ there are constants $C_m,C'_m$ such that,
for all $p\in\mS$ with $\mA_p\geq1$,
\begin{equation}\label{eq_s_m+1}
\|s\|_{\bH^{m+1}(p)}\leq C_m \mA_p^{m+1}
\sum_{j=0}^{m+1}\mA_p^{-j}\|D_p^{j}s\|_{L^2},\qquad 
s\in\bH^{m+1}(X,\bE_p).
\end{equation}
\begin{equation}\label{eq_s_2m+2}
\|s\|_{\bH^{2m+2}(p)}\leq C'_m\mA_p^{2m+2}
\sum_{j=0}^{m+1}\mA_p^{-2j}\|D_p^{2j}s\|_{L^2},\qquad
 s\in\bH^{2m+2}(X,\bE_p).
	\end{equation}
\end{lemma}

\begin{defn}
Let $\varrho\in\cC^\infty_0(\R,[0,1])$ be an even function 
such that $\varrho=1$ on $[-r_0/2,r_0/2]$ and $\varrho=0$ outside 
$(-r_0,r_0)$, and for $u>0$ and $z\in\C$, set
\begin{equation}\label{eq-def-FGH}
\bF_u(z)=\frac{1}{\sqrt{2\pi}}\int_{-\infty}^{+\infty}
e^{itz}e^{-\frac{t^2}{2}}\varrho(\sqrt{u}t)dt.
\end{equation}
\end{defn}

Let $d(x,y)$ be the Riemannian distance on $(X,g^{TX})$.
Combining the proof of  \cite[Proposition 1.6.4]{MR2339952} and 
Lemma \ref{lm:3.11paris}, and using the finite propagation speed of 
the wave equation, we obtain:
\begin{prop}\label{prop:3.13paris}
For any $m\in\N$, $u_0>0$, and $r_0>0$, there exists $C>0$ such that 
for any $x,x'\in X$, $\mA_p\geq 1$, and $u>u_0$,
	\begin{equation}
	\left| \exp(-\frac{u}{\mA_p}D^2_p)(x,x')-\bF_{\frac{2u}{\mA_p}}
  \left(\sqrt{\frac{2u}{\mA_p}}D_p\right)(x,x') \right|_{\cC^m}
  \leq \frac{C\mA_p^{3m+8n+8}}{\exp({\frac{r_0^2 \mA_p}{32u}})}.
    \label{eq:3.28ECNU}
	\end{equation}
Here, the $\cC^m$ norm is induced by $\nabla^{L_p}$, $\nabla^E$, 
$\nabla^{B,\Lambda^{0,\bullet}}$, $h^{L_p}$, $h^E$, and $g^{TX}$.
Moreover, for $x,x'\in X$, the integral kernel 
$\bF_{\frac{2u}{\mA_p}}\left(\sqrt{\frac{2u}{\mA_p}}D_p\right)(x,x')$ 
only depends on the restriction of $D_p$ to $B^X(x,r_0)$ 
and is zero if $d(x,x')\geq r_0$.
\end{prop}
 
Now we use the construction of local weights from 
\cite[\S2.1]{CLMM23}. Fix a holomorphic chart
\(\psi:\mU\subset X\rightarrow \mV\subset \C^n\)
whose image $\mV$ is convex and contains the origin.
Choose $\epsilon_0>0$ such that
$\overline{B(0,8\epsilon_0)}\subset\mV$. 
All norms on the chart are induced
by the fixed metric and volume form, and we identify functions with
their pullbacks by $\psi$.
In these holomorphic coordinates, the parallel transport
along the radial directions, as explained after \eqref{eq:3.16Paris}, 
again gives unitary frames. 
Let $S_{p}$ be a unitary section of $(L_{p}, h_{p})$ which is parallel
with respect to $\nabla^{L_{p}}$ along
the curve $[0, 1]\ni u\mapsto uZ$ for $|Z|\leqslant 8\epsilon_0$.

We next modify the unit frames $S_p$ to obtain holomorphic frames 
with weights bounded by the curvature. 
These provide the uniform local descriptions needed 
for the construction of model case of heat kernel and 
for the Schwarz estimates in Siegel’s lemma later.
\begin{lemma}[{\cite[Lemma 2.1]{CLMM23}}]\label{lm:3.14}
For the frame $S_p$ constructed above, there are smooth
functions $f_p$ on $\psi^{-1}(B(0,8\epsilon_0))$ such that, 
for every $k\in\N$,
\begin{equation}
\|f_p\|_{\cC^k(\psi^{-1} (B(0,6\epsilon_0)))}\leq 
C_k\|R^{L_p}\|_{\bH^{k+n+1}\left(\psi^{-1}(B(0,8\epsilon_0))\right)},
\end{equation}
with $C_k$ independent of $p$. Here $R^{L_p}$ may be replaced by
$\Gamma^{L_p}$ or $(\Gamma^{L_p})^{0,1}$. Moreover,
  \begin{equation}
    \sigma_p:=e^{-f_p}S_p\in H^0(\psi^{-1} (B(0,8\epsilon_0)),L_p)
    \label{eq:sigmapframe}
  \end{equation}
is a holomorphic frame whose metric weight is
$\varphi_p=\operatorname{Re}f_p$:
		\begin{equation}
|\sigma_p(\psi^{-1}(Z))|_{h^{L_p}}^2=e^{-2\varphi_p(\psi^{-1}(Z))}.
\label{eq:3.35Paris}
		\end{equation}
\end{lemma}
We fix $f_p$ as the $L^2$-minimal solution of
$\ov\partial f_p=(\Gamma^{L_p})^{0,1}$ on $B(0,8\epsilon_0)$,
cf.\ \cite[Lemma 2.1]{CLMM23}.

\subsection{Heat kernel asymptotics of local models}\label{ss:3.2new}
\subsubsection{A family of holomorphic line bundles 
on \texorpdfstring{$\C^n$}{Cn}}\label{ss: 3.2.4}
On the local chart $\psi^{-1}(B(0,8\epsilon_0))\subset X$, 
let $\Gamma$ be the one-form obtained by \eqref{eq:3.21Paris}, 
which is analogous to the connection forms $\Gamma^{L_p}$ defined 
in the previous step. Let $\Gamma^{0,1}$ denote the $(0,1)$-component 
of $\Gamma$ on $B(0,8\epsilon_0)$.
Recall $\eta_p:=\frac{1}{\mA_p}c_1(L_p,h^{L_p})-\omega$. 
We now transfer the convergence of the normalized curvatures 
to the local metric weights chosen above. 
The resulting quantitative estimate provides the uniformly controlled
interpolation between the original bundles and 
a fixed local model needed for the heat kernel comparison.
\begin{lemma}[{\cite[Lemma 2.4]{CLMM23}}]\label{lm:flimit}
   Let $f$ be the $L^2$-minimal solution of
$\ov\partial f=\Gamma^{0,1}$ on $B(0,8\epsilon_0)$.
   Then $f\in\cC^\infty(B(0,8\epsilon_0))$ and, for any $k\in\N$,
   there exists $C_k>0$ such that
\begin{equation}
\|f\|_{\mathscr{C}^k(B(0,6\epsilon_0))}
\leq C_k\|\omega\|_{\bH^{k+n+1}(B(0,8\epsilon_0))}.
\end{equation}
    For the $L^2$-minimal solutions $f_p$
    fixed after Lemma \ref{lm:3.14}, we also have, for $p\in\mS$,
\begin{equation}\label{eq:3.41Decay}
\left\|\frac{1}{\mA_p}f_p- f\right\|_{\mathscr{C}^k(B(0,6\epsilon_0))}
\leq C_k\|\eta_p\|_{\bH^{k+n+1}(B(0,8\epsilon_0))}.
\end{equation}
\end{lemma}

Now we set $\varphi:=\Re (f)$ and $\sigma=e^{-f}$.
Then $\sigma$ is a holomorphic frame of $L_0=\C|_{B(0,8\epsilon_0)}$, 
which is the trivial line bundle with metric $h_0$ 
such that for $Z\in B(0,8\epsilon_0)$,
we have \(|\sigma|^2_{h_0}(Z):=e^{-2\varphi(Z)}\).
  The corresponding Chern curvature is
\(R^{L_0}=-2\pi\sqrt{-1}\omega\) on \(B(0, 8\epsilon_0)\). 
The holomorphic structure of $L_0$ is given by $d+\Gamma$ 
according to the Koszul--Malgrange theorem 
(see Theorem \ref{thm:2.1NN}).
We now place the normalized bundles and their limiting model 
in a uniformly controlled one-parameter family. 
The normalization by \(\varepsilon_p\) keeps the variation 
of the local weights bounded, while taking the local 
\(A_p\)-th power at \(\tau=\varepsilon_p\) 
recovers the original bundle.

  \begin{defn}\label{def:3.16}
Using the auxiliary sequence
  $\{\varepsilon_p\}_{p\in\mS}$ fixed in \eqref{eq:3.23Decay}, for
  $\tau\in[0,1]$ and $p\in\mS$, we define the following functions on
  $B(0,8\epsilon_0)$ by adapting \cite[(2.35)]{CLMM23} 
  to this sequence:
  \begin{equation}
  f_{\tau, p}:=f+\tau\left(\frac{1}{\mA_p}f_p - f\right)
  \varepsilon_p^{-1}\,,
  \quad \varphi_{\tau, p}:=\Re (f_{\tau,p}).
  \end{equation}
   Then we define the trivial holomorphic line bundle 
   $(L_{\tau,p},h_{\tau,p})$ on $B(0, 8\epsilon_0)$ 
   with the holomorphic frame
      $\sigma_{\tau,p}:=e^{-f_{\tau, p}}$ and the corresponding 
      local weight $\varphi_{\tau, p}$.
  \end{defn}

An important observation from the above construction is that we have 
the holomorphic isometries on $B(0, 8\epsilon_0)$,
    \begin{equation}
        L_{\varepsilon_p,p}^{\mA_p}=L_p\,,\quad L_{0,p}=L_0,
        \label{eq:3.43paris}
    \end{equation}  
where the first isometry is given by identifying 
$\sigma_{\varepsilon_p,p}^{\mA_p}$ with $\sigma_p$ 
in \eqref{eq:sigmapframe}.

Let $G(y)$ be the Hermitian matrix of $g^{TX}$ in the holomorphic
chart $\psi$. After a complex-linear normalization and a decrease of
$\epsilon_0$, assume $G(0)=\Id$ and
$\|G(y)^{-1/2}\|\leq5/4$ on $B(0,8\epsilon_0)$.
For $x_0\in\psi^{-1}(B(0,\epsilon_0))$, $y_0=\psi(x_0)$, set
\begin{equation}
\psi_{x_0}^{-1}(Z)
=\psi^{-1}\bigl(y_0+G(y_0)^{-1/2}Z\bigr),
\qquad |Z|<4\epsilon_0.
    \label{eq:3.21a}
\end{equation}
Its image lies in $\psi^{-1}(B(0,6\epsilon_0))$, and its differential
at zero is a complex-linear isometry from
$X_0=\C^n\simeq\R^{2n}$ to $T_{x_0}X$.
For a function $\vartheta$ on $B(0,8\epsilon_0)$, the notation
$\vartheta\circ\psi_{x_0}^{-1}$ below means
$Z\mapsto\vartheta(y_0+G(y_0)^{-1/2}Z)$.
All normalized coefficients depend smoothly on $(x_0,Z)$, with
uniform derivative bounds on compact base-point sets $K$.

Let $0\leq \rho\leq 1$ be a smooth even function such that 
$\rho(t)=1$ for $|t|<2$ and $\rho(t)=0$ for $|t|>4$. We define
\begin{equation}
		g^{TX_0}(Z):=g^{TX}\left(\psi_{x_0}^{-1}
    \left(\rho\left(\frac{|Z|}{\epsilon_0}\right)Z\right)\right)=
		\begin{cases}
		g^{TX}_{\psi^{-1}_{x_0}(Z)},\, |Z|<2\epsilon_0,\\
		g_{x_0}^{TX},\, |Z|>4\epsilon_0,
		\end{cases}
\end{equation}
used in \cite{CLMM23}.
Then $g^{TX_0}$ is a complete Riemannian metric on $X_0$, 
which is compatible with the complex structure $J^{X_0}$.
Set $f_{\tau,p,x_0}:=f_{\tau, p}\circ \psi_{x_0}^{-1}$, and 
$\varphi_{\tau, p,x_0}:=\Re (f_{\tau, p, x_0})$. We define
\begin{equation}		
   \phi_{\tau,p}(Z):=\rho(|Z|/\epsilon_0)\varphi_{\tau, p,x_0}(Z),
\end{equation}
which becomes a smooth real function on the whole $X_0$. 
Let $h^{L_\tau}_p$ be the metric on the trivial holomorphic 
line bundle $L_{\tau}=X_0\times \C\to X_0$ defined by
		\begin{equation}
		|1|^2_{h_p^{L_{\tau}}}(Z)=e^{-2\phi_{\tau, p}(Z)}.
        \label{eq:3.46paris}
		\end{equation}
 Let $\nabla^{L_{\tau}}_p$ be the Chern connection of 
$(L_{\tau},h^{L_{\tau}}_p)$, and let $R^{L_\tau}_p$ be the 
corresponding curvature form. In particular, $(L_\tau, h^{L_\tau}_p)$ 
is a trivial Hermitian line bundle outside $B(0, 4\epsilon_0)$.
        
For $N>0$, the real power 
$L^N_{\tau,p}:=(L_\tau,h^{L_\tau}_p)^{\otimes N}$ 
is $L_\tau$ with $|1|^2=e^{-2N\phi_{\tau,p}}$; let 
$\nabla^{L_\tau^N}_{\tau,p}$ be its Chern connection.
In the normalized chart \eqref{eq:3.21a}, we identify $\sigma_p$ in
\eqref{eq:sigmapframe} with the constant frame
$1$. By Definition \ref{def:3.16} and \eqref{eq:3.46paris}, we have
the isometries on $B(0,2\epsilon_0)$
\begin{equation}\label{eq:3.46iso}
(L_\tau, h^{L_\tau}_p)^{\otimes \mA_p}|_{\tau=\varepsilon_p}\simeq
 (L_p, h^{L_p})\,,\quad
  (L_\tau, h^{L_\tau}_p)|_{\tau=0}\simeq (L_0, h_0).
\end{equation}

The radial parallel unit frame of $(L_\tau,h_p^{L_\tau})$ is
\cite[(2-31)--(2-32)]{DMN2017}, \cite[(2.44)]{CLMM23}
\begin{equation}\label{eq:3.46new}
S_{\tau,p,x_0}(Z)
=e^{\phi_{\tau,p}(0)+2\int_0^1
       (\iota_Z\partial\phi_{\tau,p})_{tZ}\,dt}\,1.
\end{equation}
It identifies the underlying smooth Hermitian line bundle with the
constant unit line.

 \subsubsection{Rescaling of the Laplacian  
 \texorpdfstring{$D_p^2$}{Dp2}}\label{ss:3.2.5}

Extend $E$ to $E_0=X_0\times E_{x_0}$ with metric $h^{E_0}=h^E_{x_0}$
and connection
$\nabla^{E_0}=\nabla+\rho(|Z|/\epsilon_0)\Gamma^E_{\psi_{x_0},Z}$,
where $\Gamma^E_{\psi_{x_0}}$ is the connection form 
of $\nabla^E$ in radial parallel
transport for the normalized chart. It is skew-adjoint.
For $\tau\in[0,1]$, $p\in\mS$, and $N>0$, put
\begin{equation}\label{eq:2.29a}
E_{\tau,p,N}
=\Lambda^{0,\bullet}(T^*X_0)\otimes L_{\tau,p}^N\otimes E_0,
\qquad
E^j_{\tau,p,N}
=\Lambda^{0,j}(T^*X_0)\otimes L_{\tau,p}^N\otimes E_0.
\end{equation}
Let $\nabla^{E_{\tau,p,N}}$ be the tensor-product
connection induced by the degree-preserving Bismut connection
\eqref{eq:Bismutconnection},
$\nabla^{L_\tau^N}_{\tau,p}$, and $\nabla^{E_0}$, and denote 
its Bochner Laplacian by $\Delta^{E_{\tau,p,N}}$. 
The curvature of $\nabla^{L_\tau^N}_{\tau,p}$ is
$N R^{L_\tau}_p$. Write $dv_{X_0}$ for the volume form of $g^{TX_0}$.

\begin{defn}
Let $\Theta_0$ correspond to $g^{TX_0}$, and let $\mathcal B_0$
be the sum of the zeroth-order terms independent 
of the twisting bundle in
\eqref{eq:3.14Lich}, with $X$ replaced by $X_0$. Define
\begin{equation}\label{eq:3.49Laplacian}
\mathscr L^{X_0}_{\tau,p,N}
=\Delta^{E_{\tau,p,N}}+{}^c(NR^{L_\tau}_p+R^{E_0})+\mathcal B_0.
\end{equation}
\end{defn}
This operator has a unique
self-adjoint extension on the complete manifold $X_0$. 
Note that, by the construction of $(E_0,h^{E_0})$ 
and by \eqref{eq:3.14Lich}, 
\eqref{eq:3.46iso} and \eqref{eq:3.49Laplacian}, on the local chart 
$B(0, 2\epsilon_0)$ centered at $x_0$, we have
\begin{equation}
    \mathscr{L}^{X_0}_{\varepsilon_p,p,\mA_p}=D_p^2\,,
    \label{eq:3.51paris}
\end{equation}
and $\mathscr{L}^{X_0}_{0,p,N}$ does not depend on the parameter $p$.

Let $\exp\left(-u\mathscr{L}^{X_0}_{\tau,p,N}\right)(x,x')$, $u>0$, 
denote the heat kernel of $\mathscr{L}^{X_0}_{\tau,p,N}$ on $X_0$ 
with respect to $dv_{X_0}$. Note that $dv_{X_0}$ coincides with 
$dv_X$ near $Z=0$ (that is, the point $x_0$).
Using arguments analogous to those in the proofs of 
\cite[Lemma 1.6.5]{MR2339952} and \cite[Proposition 2.3]{CLMM23}, 
and as a consequence of Proposition \ref{prop:3.13paris} 
and \eqref{eq:3.51paris}, we have:
  \begin{prop}\label{prop:3.18}
Let $x_0$ range over a compact set $K$ in one of the patches above. 
Choose $r_0>0$ uniformly on $K$ so that 
$B^X(z,r_0)\subset\psi_{x_0}^{-1}(B(0,2\epsilon_0))$ 
holds for every $z\in\psi_{x_0}^{-1}(B(0,\epsilon_0))$ and 
$B^X(x_0,r_0)\subset\psi_{x_0}^{-1}(B(0,\epsilon_0))$. 
For any $m\in\N$ and $u_0>0$, there exists $C_m>0$ independent 
of $x_0\in K$ such that for $x,x'\in B^X(x_0,r_0)$,
 $\mA_p\geq1$, and $u>u_0$,
\begin{equation}
	\left|\exp\left(-\frac{u}{\mA_p}
  \mathscr{L}^{X_0}_{\varepsilon_p,p,\mA_p}\right)(x,x')
  -\exp\left(-\frac{u}
  {\mA_p}D^2_p\right)(x,x')\right|_{\cC^m}\leq 
  \frac{C_m\mA_p^{3m+8n+8}}{\exp({\frac{r_0^2 \mA_p}{32u}})},
\end{equation}
where the $\cC^m$ norm is induced by $\nabla^{L_{p}}$, $\nabla^E$, 
$\nabla^{B,\Lambda^{0,\bullet}}$, $h^{L_{p}}$, $h^E$, and $g^{TX}$. 
\end{prop}     
Use the unit frame $S_{\tau,p,x_0}^N$ to regard the model operator as
acting on functions valued in
$\Lambda^{0,\bullet}(T^*_{x_0}X)\otimes E_{x_0}$. 
The form metric still
depends on $Z$. Write $dv_{X_0}(Z)=\kappa(Z)\,dv_{\R^{2n}}(Z)$, where
$\kappa(0)=1$ and $\kappa=1$ outside a compact set.

Now we will consider the asymptotics as $N\to+\infty$. 
Set $t=\frac{1}{\sqrt{N}}$, 
and for $Z\in X_0 \simeq\R^{2n}$, 
$s\in \mathscr{C}^\infty(X_0, 
\Lambda^{0,\bullet}(T^\ast_{x_0}X)\otimes E_{x_0})$, 
we define
\begin{equation}
(\delta_t s)(Z):=s(Z/t).
    \label{eq:3.30a}
\end{equation}
Set
	\begin{equation}
\nabla_{\tau,t,\bullet}:=\delta_t^{-1}t\kappa^{\frac{1}{2}}
(\nabla^{L_\tau^N}_{\tau,p,\bullet})\kappa^{-\frac{1}{2}}\delta_t,
\quad  
\cL_{\tau,p}^t:=\delta_t^{-1}\kappa^{\frac{1}{2}}t^2
\mathscr{L}^{X_0}_{\tau,p,N}\kappa^{-\frac{1}{2}}\delta_t.
    \label{eq:3.54scaled}
	\end{equation} 
If $\Gamma_{\tau,p,x_0}$ is the connection form of $\nabla^{L_\tau}_p$
in the unit frame $S_{\tau,p,x_0}$, then for a constant vector $V$,
\begin{equation}
\nabla_{\tau,t,V}
=\partial_V+t^{-1}\Gamma_{\tau,p,x_0}(tZ)(V)
-\frac t2(\partial_V\log\kappa)(tZ),\qquad N=t^{-2}.
  \label{eq:3.31a}
\end{equation}

For $u>0$, let $e^{-u\cL_{\tau,p}^t}(Z,Z') \in 
\mathrm{End}(\Lambda^{0,\bullet}(T^\ast_{x_0}X)\otimes E_{x_0})$ 
denote the heat kernel of $\cL^t_{\tau,p}$ with respect to 
$dv_{\R^{2n}}(Z')$ on $X_0$. Then for $Z,Z'\in X_0$, we have
\begin{equation}
  \begin{split}
     e^{-\frac{u}{N}\cL^{X_0}_{\tau,p,N}}(Z,Z')
    =N^n e^{-u\cL_{\tau,p}^{1/\sqrt{N}}}(\sqrt{N}Z,\sqrt{N}Z')
    \kappa^{-1/2}(Z')\kappa^{-1/2}(Z).
   \end{split}
 \label{eq:3.55heat}
\end{equation}

Let $\{w_j\}_{j=1}^n$ be an orthonormal basis of $T_{x_0}^{(1,0)}X$. 
Then we obtain an orthonormal basis of 
$(T_{x_0}X, g^{TX}_{x_0})$ as follows
\begin{equation}
e_{2j-1}:=\frac{1}{\sqrt{2}}(w_j+\ov{w}_j)\,,\quad 
e_{2j}:=\frac{\sqrt{-1}}{\sqrt{2}}(w_j- \ov{w}_j).
    \label{eq:3.32a}
\end{equation}
Recall that $R_\omega$, $\omega_d$ are given in 
Definition \ref{def:3.8R}. Then we set on $X_0=T_{x_0}X\simeq \R^{2n}$,
\begin{equation}
		\begin{split}
	&\nabla_{0,\bullet}:=\nabla_\bullet
  +\frac{1}{2}R_{\omega,x_0}(Z,\bullet),\\
	&\cL^0_{0}:=-\sum_{j=1}^{2n}(\nabla_{0,e_j})^2-2\omega_{d,x_0}
  -\sum_{j=1}^n R_{\omega,x_0}(w_j,\ov{w}_j) .
		\end{split}
\end{equation}
Note that $\cL^0_{0}$ is a self-adjoint Laplacian operator on 
$\mathscr{C}^\infty(\R^{2n}, 
\Lambda^{0,\bullet}(T^\ast_{x_0}X)\otimes E_{x_0})$.

Consider the case $\tau=0$ for $\cL_{\tau,p}^t$, where 
the parameter $p$ will be irrelevant. 
By \cite[Lemma 1.6.6 and Theorem 4.1.7]{MR2339952}, we have
\begin{prop}
The operator $\cL_{0,p}^t$ has the following expansion as $t\to 0$,
\begin{equation}
    \cL_{0,p}^t=\cL^0_0 + \sum_{k=1}^m t^k \mathcal{O}_k +O(t^{m+1}),
    \label{eq:3.55Paris}
\end{equation}
where $\mathcal{O}_k$, $k\geq 1$, are second-order 
differential operators on $\mathscr{C}^\infty(X_0, 
\Lambda^{0,\bullet}(T^\ast_{x_0}X)\otimes E_{x_0})$.
\end{prop}

Let $e^{-u\cL_{0}^0}(Z,Z') \in 
\mathrm{End}(\Lambda^{0,\bullet}(T^\ast_{x_0}X)\otimes E_{x_0})$ 
denote the heat kernel of $\cL^0_0$ with respect to $dv_{\R^{2n}}(Z')$ 
on $X_0$. By Mehler's formula 
(see \cite[(1.6.68), (E.2.4)]{MR2339952}), 
we have
\begin{equation}
	\exp(-u\cL^0_0)(0,0)=\frac{1}{(2\pi)^n}
  \frac{\det(\dot{R}_{\omega,x_0})
  \exp (2u\omega_{d,x_0})}{\det(1-\exp(-2u\dot{R}_{\omega,x_0}))}
  \otimes \Id_{E_{x_0}},
    \label{eq:Mehlerformula}
\end{equation}
where $\omega_d\in \End(\Lambda^\bullet( T^{*(0,1)}X))$ is 
defined in \eqref{eq:3.16Paris}.

The operator structure \eqref{eq:3.55Paris} for $\cL^t_{0,p}$ 
allows us to apply the results developed in 
\cite[\S 1.6.4]{MR2339952}; then we obtain the following estimate.
To display the base-point dependence, write the operator 
$\cL^t_{\tau,p}$ in \eqref{eq:3.54scaled} as  $\cL^t_{\tau,p,x_0}$, and set
\[
H_{\tau,p,t}(u;x_0;Z,Z')
:=e^{-u\cL^t_{\tau,p,x_0}}(Z,Z').
\]
For \(\tau=0\) the operator is independent of \(p\) for fixed \(t\), 
and we write \(H_{0,t}:=H_{0,p,t}\). We denote the heat kernel 
of the limiting operator as $t\to0$ by \(H_{0,0}\). 

\begin{thm}[{\cite[Theorem 1.6.13]{MR2339952}}]
\label{thm:model-heat-convergence}
For every compact interval $I\Subset(0,+\infty)$ and
every compact subset $K\subset\psi^{-1}(B(0,\epsilon_0))$,
there exists $C>0$ such that, for $u\in I$,
$x_0\in K$, $t\in(0,1]$, and $|Z|,|Z'|\leq\epsilon_0$,
\begin{equation}
|(e^{-u\cL_{0,p}^t}-e^{-u\cL_0^0})(Z,Z')|
\leq Ct^{\frac{1}{2n+1}}.
\label{eq:heatkernellimit}
\end{equation}
Moreover, for every $m\in\N$,
\begin{equation}\label{eq:heatkernellimit-cm}
\sup_{\substack{u\in I\\ |Z|,|Z'|\leq\epsilon_0}}
\|H_{0,t}(u;\cdot;Z,Z')-H_{0,0}(u;\cdot;Z,Z')\|_{\cC^m(K)}
\longrightarrow0\qquad \mbox{as~}t\rightarrow 0.
\end{equation}
\end{thm}

 \subsubsection{Uniform estimate on the 
 heat kernel}\label{ss:3.2.3uniform}
Let $h_t(Z)$ be the metric on
$\Lambda^{0,\bullet}(T^\ast_{x_0}X)\otimes E_{x_0}$ induced by
$g^{TX_0}(tZ)$ and $h^E_{x_0}$. All scalar products below use $h_t$
and Euclidean volume; we suppress $t$ in the notation $\|\cdot\|_0$.
For $s\in \mathscr{C}^\infty_0(\R^{2n}, 
\Lambda^{0,\bullet}(T^\ast_{x_0}X)\otimes E_{x_0})$, 
$t=1/\sqrt{N}\in (0,1]$ and $\tau\in [0,1]$, set
 \begin{equation}
 \begin{split}
 &\|s\|^2_{t,0}:=\|s\|^2_0
 =\int_{\R^{2n}}|s(Z)|^2_{h_t(Z)}dv_{\R^{2n}}(Z),\\
&\|s\|^2_{\tau,t,m}=\sum_{\ell=0}^m\sum_{j_1,\cdots,j_\ell=1}^{2n}
\|\nabla_{\tau,t,e_{j_1}}\cdots \nabla_{\tau,t,e_{j_\ell}}s\|^2_{t,0}.
 \end{split}
 	\end{equation}
    Let $\langle\cdot,\cdot\rangle_{t,0}$ denote 
    the corresponding inner product.

The rescaling of the covariant derivative is
\(\widehat\nabla_{\tau,p,t}
=\delta_t^{-1}t\kappa^{1/2}\nabla^{E_{\tau,p,N}}\kappa^{-1/2}\delta_t.
\)
Its difference from $\nabla_{\tau,t}$ in \eqref{eq:3.54scaled} is
$t(\Gamma^{X_0,B,\Lambda^{0,\bullet}}+\Gamma^{E_0})(tZ)$, whose
coefficients and fixed-order derivatives are bounded. 
The corresponding Sobolev norms are therefore uniformly equivalent.
After rescaling, the metric is uniformly comparable with 
the Euclidean metric, and \eqref{eq:3.23Decay} and 
\eqref{eq:3.41Decay} bound the zeroth-order
terms in \eqref{eq:3.49Laplacian}. Integration by parts and
Cauchy--Schwarz therefore give the following form estimates, as in
\cite[proof of Theorem 1.6.7]{MR2339952}.

\begin{thm}
For every compact subset $K\subset\psi^{-1}(B(0,\epsilon_0))$,
there are constants $C_1,C_2,C_3>0$, uniform for $x_0\in K$,
$t\in(0,1]$, $\tau\in[0,1]$ and sufficiently large $p$, such that
all compactly supported smooth sections $s,s'$ of the fixed model
bundle satisfy
 \begin{equation}
\langle \cL_{\tau,p}^t s,s \rangle_{t,0}\geq 
C_1\|s\|^2_{\tau, t,1}-C_2\|s\|^2_{t,0},
 \quad |\langle \cL_{\tau, p}^t s,s' \rangle_{t,0}|\leq 
 C_3\|s\|_{\tau, t,1}\cdot\|s'\|_{\tau,t,1}.
 \end{equation}
\end{thm}

Therefore, we can proceed as in \cite[Section 1.6.4]{MR2339952} 
to study the operator norms of the resolvent 
$(\lambda-\cL_{\tau,p}^t)^{-1}$, so that the analogous results 
of \cite[Theorems 1.6.8, 1.6.10 and Proposition 1.6.9]{MR2339952} 
hold with the extra parameters $\tau\in[0,1]$ and $p\gg 1$. 
Moreover, all the terms in the differential operator
$$\frac{\partial \cL^t_{\tau, p}}{\partial \tau}$$
can be well controlled for $\tau\in[0,1]$ and $p\gg 1$. 
Eventually, we obtain an analogue of \cite[Theorem 1.6.11]{MR2339952}.

\begin{thm}
Let $u>0$ be fixed. Then for any $m,m'\in\N$ and any compact 
subset $K\subset\psi^{-1}(B(0,\epsilon_0))$, there exists $C>0$ 
such that for $t\in (0,1]\,$, $Z,Z'\in X_0=T_{x_0}X\,$ with 
$|Z|,|Z'|\leq \epsilon_0$, $\tau\in[0,1]\,$, $p\gg 1\,$,
\begin{equation}
\sup_{|\alpha|,|\alpha'|\leq m'}
\left| \frac{\partial^{|\alpha|+|\alpha'|}}{\partial Z^{\alpha}
\partial Z'^{\alpha'}} \frac{\partial }{\partial \tau}
e^{-u\cL_{\tau, p}^t}(Z,Z') \right|_{\cC^{m}(K)}\leq C\,,
   \label{eq:3.62bound}
\end{equation}
where $\cC^{m}(K)$ is taken with respect to the base point $x_0\in K$.
\end{thm}
   
A direct consequence is as follows.
\begin{cor}\label{cor:3.26tau}
  For a fixed $u>0$. Then there exists $C>0$ such that 
  for all $t\in\,(0,1]$ and $p\gg 1\,$, $\tau\in (0,1/2]\,$,
  \begin{equation}
  \left|e^{-u\cL_{\tau, p}^t}(0,0)-e^{-u\cL_{0, p}^t}(0,0)\right|
  \leq C\tau. \label{eq:3.63Paris}
  \end{equation}
\end{cor}
    
%%%%%%%%%%%%%%%%%%%%%%%%%%%%%%%%%%%%%        
\subsection{Proof of  
Theorem \ref{thm:3.9heatkernel}} \label{ss:3.3proof} 
For $p\gg 1$, we take $\tau=\varepsilon_p$, with $\varepsilon_p$ 
as in \eqref{eq:3.23Decay}, $N=\mA_p$ in \eqref{eq:3.55heat}, 
then by Proposition \ref{prop:3.18} and by \eqref{eq:Mehlerformula}, 
\eqref{eq:heatkernellimit}, \eqref{eq:3.63Paris}, we obtain
\begin{equation}
    \begin{split}
  \exp(-\frac{u}{\mA_p}D_p^2)(x_0,x_0)
   &=\frac{1}{(2\pi)^n}\frac{\det(\dot{R}_{\omega,x_0})
  \exp (2u\omega_{d,x_0})}{\det(1-\exp(-2u\dot{R}_{\omega,x_0}))}
  \otimes \Id_E \mA_p^n+\mA_p^n\left(o(1)+O(\varepsilon_p)\right).
    \end{split}
   \label{eq:3.64Paris}
  \end{equation} 
Since $\varepsilon_p\to 0$, we can write 
$\mA_p^n(o(1)+O(\varepsilon_p))=o(\mA_p^n)$ in \eqref{eq:3.64Paris}.  
In the above results, all the estimates are uniform with respect 
to the point $x_0 $ varying in the compact manifold $X$. 
Moreover, when $u>0$ varies in a bounded set of $\R^\star_+$, 
all the constants involved in \eqref{eq:heatkernellimit} and 
\eqref{eq:3.63Paris} are uniformly bounded, so that the 
convergence in \eqref{eq:3.64Paris} as $p\to \infty$ is uniform. 
This way, we complete the proof. 
  \qed

%%%%%%%%%%%%%
\section{Bergman kernel and asymptotic holomorphic 
torsions}\label{section:torsions}

In this section, we will study the Bergman kernels and 
asymptotic holomorphic analytic torsions, following the work 
of Coman–Ma–Marinescu \cite{MR3626594}, Coman–Lu–Ma–Marinescu 
\cite{CLMM23}, and Bismut–Vasserot \cite{MR1016875}.

This section is organised as follows. In Section \ref{ss:6.3Bergman}, 
we recall the asymptotic of Bergman kernels. In Section \ref{ss:6.4torsion}, 
we explain the asymptotics of analytic torsions.
%=============================%
\subsection{Bergman kernel and spectral gap}\label{ss:6.3Bergman}

Let $(X,\Theta)$ be a compact Hermitian complex manifold of 
dimension $n$, and let $(\mL,h^{\mL})=\{(L_p,h^{L_p})\}_{p\in\mS}$ 
be a sequence of holomorphic Hermitian line bundles on $X$.  
Let $(E,h^E)$ be a holomorphic Hermitian vector bundle on $X$, 
and let $L^2(X,L_p\otimes E)$ denote the Hilbert space of 
$L^2$-sections of $L_p\otimes E$ on $X$.

Let $P_p: L^2(X,L_p\otimes E)\to H^{0,0}(X,L_p\otimes E)
\simeq H^0(X,L_p\otimes E)$
 be the orthogonal projection, and let 
 $P_{p}(x,x')\in (L_p\otimes E)_x\otimes (L_p\otimes E)^\ast_{x'}$ 
be the smooth Schwartz kernel of $P_p$ with respect to 
the volume form $dv_X(x')$, called the Bergman kernel. 
The restriction of the Bergman kernel to the diagonal of $X$
is the Bergman kernel function of $H^0(X,L_p\otimes E)$, 
denoted by
\begin{equation}\label{eq:3.1a}
 P_p(x):=P_p(x,x)\in\mathrm{End}(E)_x\,.
 \end{equation}
For each $p\in \mS$, set
     \begin{equation}
     a_p:=\inf\left\{\frac{R^{L_p}(u,\ov{u})}{|u|^2_{g^{TX}}}\;:\; 
     x\in X,\, u\in T^{(1,0)}_xX\setminus \{0\}\right\}.
     \end{equation}
     Let $\square_p:=\square^{L_p\otimes E}$ be the Kodaira Laplacian 
     for $L_p\otimes E$. 

\begin{thm}\label{thm:Bergmankernel}
Let $(X,\Theta)$ be a compact Hermitian complex manifold 
of dimension $n$, and let $(E,h^E)$ be a holomorphic
 Hermitian  vector bundle on $X$. Let $(\mL,h^{\mL})$ 
be a sequence of holomorphic Hermitian line bundles satisfying 
Assumption~(H) on $X$ with $\mA=\{\mA_p\to+\infty\}$ and the 
limit $\omega\in \Omega^{1,1}(X,\C)\cap\Omega^{2}(X,\R)$. Then
     
     \noindent
     (i) There exists $C>0$ such that for all $p$, we have
     \begin{equation}
         \|P_p(x)\|_{\cC^0(X)}\leq C\mA_p^{n}.
         \label{eq:6.15Bergman}
     \end{equation}

\noindent
(ii) If $\omega>0$ (then $X$ is K\"{a}hler), then 
     $$\liminf_{p\to+\infty}\frac{a_p}{\mA_p} >0\,,$$ 
     and we have the spectral gap: there exists 
     $C_0=C(X,\Theta, E)>0$ such that
  \begin{equation}
         \mathrm{Spec}(\square_p)\subset \{0\}\cup [a_p-C_0,+\infty)\,,
          \label{eq:6.16spectralgap}
     \end{equation}
and the eigenvalue $0$ appears exclusively in degree $0$ 
whenever $a_p > C_0$.
     
 \noindent
 (iii) If $\omega>0\,$, then the following limit holds 
 in $\cC^0(X)$-norm:
  \begin{equation}
   \frac{1}{\mA_p^n}P_p(x)\to 
   \frac{\omega^n}{\Theta^n}(x)\mathrm{Id}_E(x)\,,\, p\to\infty.
  \label{eq:6.16Bergman}
 \end{equation}
\end{thm}

When $\Theta$ is K\"{a}hler, $E=\C$, and $\omega>0$, the estimate
 \eqref{eq:6.15Bergman} and the convergence \eqref{eq:6.16Bergman} 
 are just special cases of \cite[Theorem 1.3]{MR3626594}. 
 The off-diagonal sub-exponential estimates are also provided for 
 this case in \cite[Theorem 1.4]{MR4105509}. Another approach to 
 \eqref{eq:6.15Bergman} follows from the combination of 
 Theorem \ref{thm:3.9heatkernel} and the fact that
\begin{equation}\label{eq:3.6a}
  0\leq P_p(x,x)\leq \exp\left(-\frac{u}{\mA_p}
D_p^2|_{L^2(X,L_p\otimes E)}\right)(x,x) 
\text{ in } \mathrm{End}(E_x).
\end{equation}

The spectral gap \eqref{eq:6.16spectralgap} follows from 
\cite[Theorem 1.1]{CLMM23}. The leading term of the 
Bergman-kernel functions in \eqref{eq:6.16Bergman} can be deduced 
directly from the arguments in \cite[\S 2]{CLMM23}.

The Bergman-kernel expansions require the spectral gap 
\eqref{eq:6.16spectralgap}, so \cite[\S 2]{CLMM23} constructed 
the local model
 $(L_\tau,h^{L_\tau}_p, \mathscr{L}^{X_0}_{\tau,p,N})$ 
 with spectral gaps of the same type. These models are more 
 delicate than those presented in Section \ref{ss:3.2new}. 
 If we assume a convergence rate (such as $\mA_p^{-a}$) 
 for $(\mL,h^{\mL})$ under Assumption~(H) with limit $\omega>0$, 
 then the asymptotic expansions of $P_p(x)$ up to order 
 $\mA_p^{n-a}$ are given in \cite[Theorem 0.1]{CLMM23}.

When $(L_p,h^{L_p})$ is the $p$-th power of a given positive 
line bundle, the results mentioned above are well known, 
including in certain noncompact K\"{a}hler cases; 
see \cite[Chapters 4 \& 6]{MR2339952} and \cite{MR3368102} for details.

\subsection{Asymptotic holomorphic torsions for 
sequences of line bundles}\label{ss:6.4torsion}
The holomorphic analytic torsion of Ray--Singer \cite{Ray_1973} 
is obtained as the regularized determinant of the Kodaira Laplacian 
for a holomorphic Hermitian vector bundle. Following the work of 
Bismut--Vasserot \cite{MR1016875} (see also \cite[\S 5.5]{MR2339952}), 
we study the asymptotic holomorphic torsions for a converging sequence 
of Hermitian line bundles under Assumption~(H) with a limit $\om>0\,$.

Recall that $D_p^2=2\square_p$.
Let $N$ act as multiplication by $q$ on
$L^2_{0,q}(X,L_p\otimes E)$, and let
\(\Pi_p:L^2_{0,\bullet}(X,L_p\otimes E)
\longrightarrow\ker\square_p\)
be the orthogonal projection onto the full harmonic space.
Set $\Pi_p^\perp=\mathrm{Id}-\Pi_p$.
For $\operatorname{Re}z>n$, define
\[
\theta_p(z):=-\Tr_s
  \bigl[N\square_p^{-z}\Pi_p^\perp\bigr].
\]
By the Mellin transform
(see \cite[\S 5.5.1 and 5.5.2]{MR2339952}),
$\theta_p$ extends meromorphically to $\C$, is regular
at $z=0$, and satisfies $\theta_p'(0)\in\R$.
\begin{defn}[Holomorphic analytic torsion]
The Ray–Singer holomorphic analytic torsion 
for the holomorphic bundle $L_p\otimes E$ is defined as
$$\exp\left(-\frac{1}{2}\theta'_p(0)\right) >0\,.$$
\end{defn}

For $\omega\in\Omega^{1,1}(X,\C)\cap \Omega^{2}(X,\R)$, recall that 
$R_\om=-2\pi\sqrt{-1}\omega$, $\dot{R}_\om \in \End(T^{(1,0)}X)$, 
and $\om_d$ are defined in Definition \ref{def:3.8R}. Let
\[
    M_j\in\cC^\infty(X,\End(\Lambda(T^{\ast(0,1)}X))),
    \qquad j\in\Z,\quad j\geq -n,
\]
be the coefficients characterized by the following asymptotic 
expansion in $\cC^\infty(X)$: for every integer $k\geq -n$, 
as $u\to 0^+\,$,
\begin{equation}
(2\pi)^{-n}\frac{\det(\dot{R}_\om)\exp(2u\om_d)}{
\det(1-\exp(-2u\dot{R}_\om))}=\sum_{j=-n}^k M_j(x)u^j + O(u^{k+1}).
\end{equation}

The following theorem extends \cite[Theorem 5.5.9]{MR2339952} 
(see also \cite[Theorem 2]{MR1016875}).

\begin{thm}\label{thm:6.15M}
Let $(X,\Theta)$ be a compact Hermitian complex manifold of 
dimension $n$, and let $(E,h^E)$ be a holomorphic
Hermitian vector bundle 
on $X$. Let $(\mL,h^{\mL})$ be a sequence of 
holomorphic Hermitian line bundles satisfying Assumption~(H) 
on $X$ with $\{\mA_p\nearrow+\infty\}$, $\{\varepsilon_p\searrow 0\}$,
 and the limit $\omega\in \Omega^{1,1}(X,\C)\cap \Omega^{2}(X,\R)$. 
Then there exist coefficients
\[
 M_{p,j}\in\cC^\infty\bigl(X,
 \End(\Lambda(T^{\ast(0,1)}X)\otimes E)\bigr),
\qquad p\in\mS,\quad j\in\Z,\quad j\geq -n,
\]
such that for every integer $k\geq -n$, there exists $C_k>0$, 
independent of $p$ and $u$, such that for any 
$u\in (0,1]$ and $p\in\mS$, we have
 \begin{equation}
 \left\|\frac{1}{\mA_p^n} \exp\left(-\frac{u}{\mA_p}D_p^2\right)(x,x)
  -\sum_{j=-n}^k M_{p,j}(x)u^j\right\|_{\cC^0(X)}\leq C_k u^{k+1}.
   \label{eq:6.21Heatkernel}
\end{equation}
Moreover, for $j\geq -n$, as $p\to+\infty$, we have
\begin{equation}
M_{p,j}(x)=M_j(x)\otimes\mathrm{Id}_E +O(\varepsilon_p+\mA_p^{-1/2}).
\label{eq:6.22coefficients}
\end{equation}
\end{thm}
\begin{proof}
We need first to localize the problem as in Section \ref{ss:3.2.5}, 
then by the construction of the operator $\cL_{\tau, p}^t$ there, 
the same arguments in \cite[\S 5.5.6, Proof of Theorem 5.5.9]{MR2339952} 
still apply to conclude \eqref{eq:6.21Heatkernel}. 
We conclude \eqref{eq:6.22coefficients} by taking $t=\mA_p^{-1/2}$, 
$\tau=\varepsilon_p$ and using \eqref{eq:Mehlerformula}.
\end{proof}
%===
\noindent\textbf{Proof of Theorem \ref{thm:6.15B}:}
 When $\omega>0$, the spectral gap \eqref{eq:6.16spectralgap} holds. 
 By Theorem \ref{thm:3.9heatkernel}, there exists $C>0$ 
 independent of $p\in\mS$ such that for any degree $q$,
 \begin{equation}\label{eq:3.10a}
   \mA_p^{-n}\mathrm{Tr}_q
 \left[\exp\left(-\frac{1}{\mA_p}D_p^2\right)\right] \leq C.
  \end{equation}  
 Then the spectral \eqref{eq:6.16spectralgap} implies that 
 there exist $c,c'>0$ such that for any $q\in\{1,\ldots, n\}$, 
 $u\geq 1$, and $p\in\mS$, 
\begin{equation}
\mA_p^{-n}\mathrm{Tr}_q\left[\exp\left(-\frac{u}{\mA_p}D_p^2\right)
\right] \leq C\exp\left(-(c-c'/\mA_p)u\right).
        \label{eq:6.24heatdecay}
\end{equation}
 %}
 Then we can proceed as in the proof of 
 \cite[Theorem 5.5.8]{MR2339952}, using instead 
 Theorems \ref{thm:3.9heatkernel}, \ref{thm:6.15M}, 
 and \eqref{eq:6.24heatdecay}, where we take for 
 $\varepsilon_p$ as in \eqref{eq:3.23Decay} the sequence 
 given in the statement of Theorem \ref{thm:6.15B}. 
 The factor $\log p$ in the proof of \cite[Theorem 5.5.8]{MR2339952} 
 is now $\log\mA_p$. 
 It multiplies the error term $O(\varepsilon_p+\mA_p^{-1/2})$ of 
 \eqref{eq:6.22coefficients} for $j=0$, and since
  $\varepsilon_p\log\mA_p\to0$, we obtain \eqref{eq:6.23torsion}.
  \qed

%=====
\section{Fundamental estimates and abstract
 Morse inequalities}\label{section:HMInew}
In this section we derive bounds for the dimensions of $L^2$-cohomology
groups from the heat-kernel asymptotics. Under a fundamental estimate,
we compare the small eigenvalues of the Kodaira Laplacian with those
of Dirichlet problems on relatively compact domains. This gives the
weak and strong Morse inequalities, extending the argument of
\cite[\S3.2]{MR2339952} to sequences satisfying Assumption (H).

This section is organized as follows. In Section \ref{s4.1a}, we explain 
the setting and state the abstract Morse inequalities. 
In Section \ref{s4.2a}, we prove the heat kernel 
 asymptotics for Laplacians with Dirichlet boundary conditions.
In Section \ref{ss:3.4proofs}, we establish the abstract Morse inequalities
under the fundamental estimate, in particular, we prove 
Theorem \ref{thm-l2hmi}.

\subsection{Abstract Morse inequalities for
\texorpdfstring{$L^2$}{L2}-cohomology}\label{s4.1a}
\begin{defn}\label{FdtEs}
	For the sequence $(\mL, h^\mL)$ of Hermitian line bundles and 
  $\{\mA_p>0\}_{p\in \mS}$, we say that the fundamental estimate 
  holds in bidegree $(0,q)$ for forms with values in 
  $L_p\otimes E$ if there {exist} a compact subset $K\subset X$ 
  and $C_0>0$ such that for sufficiently large $p\in\mS$, 
  we have, for all 
  $s\in \Dom(\ddbar^E_p)\cap \Dom(\ddbar^{E,*}_p)\cap 
  L^2_{0,q}(X,L_p\otimes E)$,
	\begin{equation}\label{eq-tfe}
	\begin{split}
	\|s\|_{L^2}^2\leq \frac{C_0}{\mA_p}\left( \|\ddbar^E_p s\|_{L^2}^2
  +\|\ddbar^{E,*}_p s\|_{L^2}^2\right)+C_0\int_K|s|^2dv_X.
	\end{split}
	\end{equation}
	The compact set $K$ is called the exceptional set. 
    {If $X$ has boundary, we require $K\subset\mathring X$ the interior of $X$.}
\end{defn}

{For a subset $U\subset X$ and a real $(1,1)$-form $\omega$ 
defined on a neighborhood of $U$}, we set
\begin{equation}
\label{eq:indexset}
    U(j,\omega):=\{x\in U\;:\; \omega_x 
    \text{ is nondegenerate and has exactly  $j$  
    negative eigenvalues}\},
\end{equation}
and $U(\leq j,\omega):=\cup_{\ell\leq j} U(\ell, \omega)$ 
and $U(\geq j,\omega):=\cup_{\ell\geq j} U(\ell, \omega)$, 
for $j\in\{0,1,\ldots, n\}$.

{
The main result is Theorem \ref{thm-l2hmi}; the following
variants correspond to \cite[Theorems 3.2.13, 3.2.16]{MR2339952}
and \cite[Corollary 2.14]{Liu:2025aa}.}
\begin{cor}\label{cor:2.13new}
Fix $j\in\{0,\ldots,n\}$. Under the hypotheses of
Theorem \ref{thm-l2hmi}, with $(\beta)$ fulfilled only in degree $j$,
the weak inequalities \eqref{eq:2.20weak} and \eqref{eq:2.20weaklim}
hold in degree $j$, for every open subset $U_0$ with 
smooth boundary such that $K\subset U_0\Subset U$.
\end{cor}

For the space of $L^2$-holomorphic sections 
$H^0_{(2)}(X,L_p\otimes E):= H^{0,0}_{(2)}(X,L_p\otimes E)$, 
there is also a lower bound. 
\begin{thm}\label{thm-l2hmi-2}
Under the hypotheses of Theorem \ref{thm-l2hmi}, with
$(\beta)$ fulfilled only in degree $1$, for every open subset 
$U_0$ with smooth boundary such that
$K\subset U_0\Subset U$, we have
	\begin{equation}
{  \dim H_{(2)}^{0}(X,L_p\otimes E)\geq 
\rank(E)\frac{\mA_p^n}{n!}\int_{U_0(\leq 1\,,\,\omega)}\omega^n
+o(\mA_p^n).}
	\end{equation}

\end{thm}

The proofs of the above results will be given in 
Section \ref{ss:3.4proofs}.

\begin{rem}\label{rm:3.4convex}
If $(\beta)$ holds in every degree $\geq m$, then for every 
$j\geq m$ and every open subset $U_0$ with smooth boundary 
such that $K\subset U_0\Subset U$, we have the analogue 
of \cite[Remark 3.2.15]{MR2339952},
\begin{equation}
{ \sum_{\ell=j}^n(-1)^{j-\ell}\dim H_{(2)}^{0,\ell}(X,L_p\otimes E)
\leq \rank(E)\frac{\mA_p^n}{n!}\int_{U_0(\geq\,j\,,\,\omega)}(-1)^j
\omega^n+o(\mA_p^n).}
 \label{eq:3.4Strong-2}
\end{equation}
\end{rem}

\subsection{Spectral asymptotics for 
Laplacians with Dirichlet boundary conditions}\label{s4.2a}
We use the notation in Section \ref{sec_abstract_hmi} and 
the Gaffney extension $\square_p$ of the Kodaira Laplacian 
acting on $(0,\bullet)$-forms with values in $L_p\otimes E$.

\begin{defn}\label{def:3.2}
For open $U\subset\mathring X$, the Kodaira
Laplacian with Dirichlet boundary conditions 
$\square^{\mathrm D}_{p,U}$ is the Friedrichs extension
of $T=\square_p$ on $\cC^\infty_0(U,\bE_p)$. 
Its positive quadratic form
$\overline Q_T$ is the closure of $Q_T(u,v)=\langle Tu,v\rangle$;
see \cite[Propositions C.1.5--C.1.6 and Definition C.1.7]{MR2339952}.
\end{defn}
For fixed $p$ and $U\Subset\mathring X$, the form norm
$\|s\|_Q^2=\|s\|_{L^2}^2+\overline Q_T(s,s)$ is equivalent to the
first-order Sobolev norm, so $\Dom(\overline Q_T)=\bH^1_0(U,\bE_p)$.
\begin{lemma}[{\cite[Lemma 3.2.3]{MR2339952}}]\label{lm:3.7Paris}
If $U\Subset\mathring X$, then
$\square^{\mathrm D}_{p,U}$ has a compact resolvent
and hence a discrete spectrum.
\end{lemma}

{For either $B=\mA_p^{-1}\square_p$ or
$\mA_p^{-1}\square^{\mathrm D}_{p,U}$, let $E_\lambda(B)$ denote the
spectral projection onto $(-\infty,\lambda]$ and set
$\cE(\lambda,B)=\operatorname{Im}E_\lambda(B)$
\cite[Appendix C.2]{MR2339952}. Both operators preserve 
the form degree.
Writing $V=X$ or $U$, respectively, we use}
\begin{equation}
\cE^q(\lambda,B)=\cE(\lambda,B)\cap L^2_{0,q}(V,L_p\otimes E),
\qquad N^q(\lambda,B)=\dim\cE^q(\lambda,B).
\label{eq:3.8Spectral}
\end{equation}

In the rest of this subsection, $X\Subset X'$ is an open domain 
with smooth boundary in a Hermitian manifold $X'$. 
The bundles and metrics are defined on $X'$,
where Assumption (H) holds with limit $\omega$. 
We work with their restrictions to $X$, and write $D_{p,X}$ 
for the Dirac operator $D_p$ on $X$.

The Friedrichs extension $\square^{\mathrm D}_{p,X}$ of
$\tfrac12D_{p,X}^2$ on $\cC^\infty_0(X,\bE_p)$ has discrete spectrum
by Definition \ref{def:3.2} and Lemma \ref{lm:3.7Paris}, with ambient
manifold $X'$.

{Let $(\lambda_j^{p,q})_{j\geq0}$ be the eigenvalues of
$\mA_p^{-1}\square^{\mathrm D}_{p,X}$ in degree $q$, counted with
multiplicity, and define the locally finite positive measure}
\begin{equation}
\mu_p^q=\mA_p^{-n}\sum_{j=0}^{+\infty}\delta_{\lambda_j^{p,q}}
\quad\text{on }[0,\infty).
\end{equation}
Its distribution function is 
$\mA_p^{-n}N^q(\cdot,\mA_p^{-1}\square^{\mathrm D}_{p,X})$ from
\eqref{eq:3.8Spectral}, and its Laplace transform is
\begin{equation}
\int_0^{+\infty} e^{-u\lambda}d\mu_p^q(\lambda)
=\mA_p^{-n}\sum_{j=0}^{+\infty} e^{-u\lambda_j^{p,q}}
=\mA_p^{-n}\tr_{q}\left[\exp\left(-\frac{u}{\mA_p}
\square^{\mathrm D}_{p,X}\right)\right],
\end{equation}
where the trace is taken on $L^2(X,\bE^q_p)$.
The following result extends \cite[Proposition 3.2.7]{MR2339952}.
\begin{prop}\label{prop:3.26Paris}
	Under the assumptions above on the convergent sequence 
  $(\mL,h^{\mL})$ over $X'$, for every $u>0$, we have
	\begin{equation}\label{eq:dirichlet-heat-trace-limit}
\begin{split}
	\lim_{p\rightarrow+\infty} \mA_p^{-n}\tr_q\left[
    \exp\left(-\frac{u}{\mA_p}\square^{\mathrm D}_{p,X}\right)\right]
	&=\frac{\rank(E)}{(2\pi)^n}\int_X\frac{\det(\dot{R}_{\omega})
  \tr_{\Lambda^{0,q}}[\exp (u\omega_{d})]}{
    \det(1-\exp(-u\dot{R}_{\omega}))} dv_X.
\end{split}
\end{equation}
The convergence is locally uniform in $u\in(0,+\infty)$.
In the quotient above, a zero eigenvalue of $\dot R_\omega$ 
is interpreted by continuity and contributes $u^{-1}$.
\end{prop}

\begin{proof}
The hypotheses $X\Subset X'$ and Assumption (H) being satisfied 
on $X'$ permit the uniform trivialization of all holomorphic 
line bundles $L_p$ near a boundary point $x_0\in \partial X$, 
as delineated in Sections \ref{ss:3.1Localization}
- \ref{ss:3.2.5}. This enables the uniform estimates for the 
rescaled Laplacian $\cL^t_{\tau,p}$ near $x_0\in \partial X$, 
provided $\tau=\varepsilon_p$ and $t=1/\sqrt{\mA_p}$.

More precisely, let the Sobolev norm $\|\cdot\|_{\bH^\ell(p)}$ 
be defined as in \eqref{eq:3.16paris}, and we denote by 
$\bH^\ell_0(X,\bE_p)$ the Hilbert space obtained as the 
$\|\cdot\|_{\bH^\ell(p)}$-completion of $\cC^\infty_0(U,\bE_p)$. 
Then Lemma \ref{lm:3.11paris} remains valid for sections 
$s\in \bH^\bullet_0(X,\bE_p)$.

Note that the wave operator associated with 
$\square^{\mathrm D}_{p,X}$ still satisfies finite propagation 
speed (cf. \cite[Theorem D.2.1 and (D.2.17)]{MR2339952}). 
Consequently, the localization argument in 
Proposition \ref{prop:3.13paris} continues to apply to 
the kernel $\exp\!\big(-\frac{u}{2\mA_p}D_{p}^{2}\big)(x,x')$ 
for points $x,x'$ ranging in a fixed compact subset of $U$. 
In particular, one may argue as in Section \ref{ss:3.2new} 
in a neighbourhood of any interior point $x_0\in U$, and 
the corresponding local model is unchanged. Finally, 
in the setting $X$ with smooth boundary $\partial X$, 
for fixed $u>0$ and any compact set $K\subset\mathring X$, 
the expansion \eqref{eq:3.64Paris} still holds uniformly 
for $x_0\in K$ as $p\to+\infty$.

Then, the proof of this proposition proceeds precisely as 
demonstrated in the proof of \cite[Proposition 3.2.7]{MR2339952}, 
utilizing the heat kernel estimates near the boundary of $X$ 
via the finite propagation speed for the heat operators under 
Dirichlet boundary conditions, along with the techniques
 outlined in Sections \ref{ss:3.1Localization} and
  \ref{ss:3.2.3uniform}.
\end{proof}
%===
Let $a_j(x)$ be the eigenvalues of 
$\dot{R}_\omega(x)\in\End(T_x^{(1,0)}X)$, counted with 
multiplicity, and let $\ell=\ell(x)=\rank(\dot{R}_\omega(x))$. 
Relabel the eigenvalues, if necessary, so that
\[
|a_1(x)|\geq\cdots\geq |a_\ell(x)|>0=a_{\ell+1}(x)=\cdots=a_n(x). 
\] 
For $I \subset \{1,\ldots,n \}$, set $
a_I(x)=\sum_{i\in I}a_i(x)$, $I^c=\{1,\ldots,n\}\setminus I$.
Let $H_+(t)$ be the Heaviside function such that $H_+(t)=0$ 
for $t<0$; $H_+(t)=1$ for $t\geq 0$.
With the convention $t^0=1$, define
\begin{equation}
\nu_{\omega, x}(\lambda)=\frac{|a_1(x)\cdots a_\ell(x)|}{
  (2\pi)^n(n-\ell)!}\sum_{(\alpha_1,\ldots,\alpha_\ell)
  \in \N^\ell}\left(t^{n-\ell}H_+(t)
  \right)|_{t=\lambda-\sum_{j=1}^\ell(\alpha_j+\frac{1}{2})|a_j(x)|}.
\end{equation} 
Then we define
\begin{equation}
\begin{split}
&\nu_{\omega}^q(\lambda,x):=\sum_{|I|=q}\nu_{\omega, x}
\left(\lambda+\frac{1}{2}(a_{I^c}(x)-a_I(x))\right);\\
   & I^q(X,\lambda):=\rank(E)\int_X \nu_{\omega}^q(\lambda,x) dv_X(x).
\end{split}
\end{equation}
Combining Proposition \ref{prop:3.26Paris} with the proof of 
\cite[Theorem 3.2.9]{MR2339952} gives the following theorem.
\begin{thm}\label{thm:3.27Paris}
There exists a set $\cA^q\subset \R$ that is at most countable 
such that, for $\lambda\in \R_+\setminus \cA^q$, we have
	\begin{equation}
	\lim_{p\rightarrow\infty}\mA_p^{-n}N^q\left(\lambda,
  \frac{1}{\mA_p}\square^{\mathrm{D}}_{p,X}\right)=I^q(X,\lambda),
	\end{equation}
    and
	\begin{equation}
	\lim_{\lambda\rightarrow +0}I^q(X,\lambda)=I^q(X,0)
  =\frac{\rank(E)}{n!}\int_{X(q,\omega)}(-1)^q\omega^n.
	\end{equation}
\end{thm}
\subsection{Fundamental estimate and Proof of 
Theorem \ref{thm-l2hmi}}\label{ss:3.4proofs}

Now we prove Theorem \ref{thm-l2hmi}, Corollary \ref{cor:2.13new}, 
Theorem \ref{thm-l2hmi-2}, and Remark \ref{rm:3.4convex}. 
As in the statements, $K\subset U_0\Subset U$ and 
$\partial U_0$ is smooth.

The fundamental estimate \eqref{eq-tfe} allows us to 
localize the counting of small eigenvalues of 
$\mA_p^{-1}\square_p$ near the exceptional set $K$.
Choose an open set $U$ with a smooth boundary such that 
$K\subset U\Subset\mathring X$, and a function 
$\chi_K\in\cC^\infty_0(U,\R)$ with $0\leq\chi_K\leq1$ 
and $\chi_K=1$ on a neighborhood of $K$.
Set $C_1=\sup_X|d\chi_K|^2$, extending $\chi_K$ 
by zero outside $U$. 
Parallel to \cite[Theorem 3.2.5]{MR2339952}, 
we have the following result for sequences.
\begin{thm}\label{thm:3.8Paris}
Let the fundamental estimate \eqref{eq-tfe} with the constant 
$C_0>0$ hold in bidegree $(0,q)$ with the exceptional compact set 
{$K\subset\mathring X$}. 
Then for sufficiently large $p\in \mS$, we have:
	
\manualitem{(1)} The Gaffney extension $\frac{1}{\mA_p}\square_p$ 
on $L^2_{0,q}(X,L_p\otimes E)$ has only a discrete spectrum 
in $[0,\frac{1}{C_0})$.

\manualitem{(2)} There exists a constant $C_2$ depending only on $C_0$ 
        and $C_1$ such that, for $\lambda<\frac{1}{2C_0}$, the 
        following map is injective,
		\begin{equation}
		\begin{split}
		\cE^q(\lambda,\frac{1}{\mA_p}\square_p)\hookrightarrow 
        \cE^q(3C_0\lambda+\frac{C_2}{\mA_p},\frac{1}
        {\mA_p}\square^{\mathrm{D}}_{p,U})\,,\quad
		s\mapsto E_{3C_0\lambda+\frac{C_2}{\mA_p}}\left(\frac{1}
        {\mA_p}\square^{\mathrm{D}}_{p,U}\right)({\chi_K}s).
		\end{split}
		\end{equation}		
In particular,
	\begin{equation}
	N^q(\lambda,\frac{1}{\mA_p}\square_p)
  \leq N^q(3C_0\lambda+\frac{C_2}{\mA_p},
  \frac{1}{\mA_p}\square^{\mathrm{D}}_{p,U}). 
	\end{equation}
	\end{thm}
The following result does not require the fundamental estimate; 
see \cite[Lemma 3.2.6]{MR2339952}.

\begin{lemma}\label{lm:3.9Paris}
Let $U\Subset\mathring X$ be open.
The following lower bound holds for {all $q\in\{0,1,\ldots,n\}$, 
$\lambda\in\R$, and $p\in\mS$}:
	\begin{equation}
	N^q(\lambda, \frac{1}{\mA_p}\square_p)\geq
   N^q(\lambda,\frac{1}{\mA_p}\square^{\mathrm{D}}_{p,U}).
	\end{equation}
\end{lemma}  

{Assuming that \eqref{eq-tfe} holds in bidegree $(0,q)$,
we apply Theorem \ref{thm:3.8Paris} and Lemma \ref{lm:3.9Paris}
to $U_0\Subset U$, with $C_0$ fixed by
\eqref{eq-tfe} and a cutoff-dependent $C_2$ for $U_0$.
Consequently, for $0<\lambda<1/(2C_0)$ and $p\gg1$, we have}
\begin{equation}
N^q\left(\lambda,\frac{1}{\mA_p}\square^{\mathrm{D}}_{p,U_0}\right)
\leq 	N^q\left(\lambda,\frac{1}{\mA_p}\square_p\right)
\leq N^q\left(3C_0\lambda+\frac{C_2}{\mA_p},
\frac{1}{\mA_p}\square^{\mathrm{D}}_{p,U_0}\right). 
\end{equation}
By ($\alpha$) in Theorem \ref{thm-l2hmi}, $(\mL,h^{\mL})$ satisfies 
Assumption (H) on $U\supset\ov{U_0}$. Therefore, 
Proposition \ref{prop:3.26Paris} and 
Theorem \ref{thm:3.27Paris} apply to $\square^{\mathrm{D}}_{p,U_0}$ 
and $N^q(\lambda,\frac{1}{\mA_p}\square^{\mathrm{D}}_{p,U_0})$, 
with $(X,X')$ replaced by $(U_0,U)$. Then, an easy modification 
of the proofs of \cite[Theorems 3.2.13 {and} 3.2.16]{MR2339952} 
gives exactly the desired results. Finally, \eqref{eq:2.20weaklim} 
follows from \eqref{eq:2.20weak} in combination with the regularity 
of Lebesgue measures, that is,
\begin{equation}
{\int_{K(j\,,\,\omega)}(-1)^j\omega^n
=\inf_{\substack{K\subset U_0\Subset U\\
                  \partial U_0\text{ smooth}}}
 \int_{U_0(j\,,\,\omega)}(-1)^j\omega^n.}
\end{equation}
%\qed

\section{Siegel's lemma, holomorphic Morse inequalities 
and volume function}\label{sec_compact}

In this section we relate the dimensions of spaces of holomorphic
sections to Kodaira maps and the volume of a line bundle. 
Siegel's lemma first bounds
these dimensions in terms of the ranks of the Kodaira maps. On
compact manifolds, we then show that their leading asymptotic is
determined by the volume of the limiting real N\'eron--Severi class
and derive consequences for nef and big classes.

This section is organized as follows. In Section \ref{ss:5.1Siegel}, 
we prove Siegel's lemma for sequences of line bundles. 
In Section \ref{ss:6.1volume}, we study the volume function 
of a sequence of line bundles by using the holomorphic Morse 
inequalities. In Section \ref{ss:6.2algebraic}, 
we discuss the algebraic consequences of the Morse inequalities.

\subsection{Siegel's lemma for a sequence of 
line bundles}\label{ss:5.1Siegel}

Let $(X,\Theta)$ be a connected Hermitian complex manifold 
of dimension $n$, and $(\mL,h^{\mL}):=\{(L_p,h^{L_p})\}_{p\in\mS}$ 
be a sequence of holomorphic Hermitian line bundles on $X$. 

For each $p\in\mS$, let $\mathrm{Bl}(L_p)\subset X$ 
denote the base locus of $H^0(X,L_p)$. If $\dim H^0(X,L_p)<+\infty$, 
let
\begin{equation}\label{eq:5.1a}
  \Phi_p: X\setminus \mathrm{Bl}(L_p) 
\rightarrow \mathbb{P}(H^0(X,L_p)^\ast)
\end{equation}
denote the Kodaira map.

\begin{defn}\label{defn:5.1kappa}

{(i)} When $ 1 \leq \dim H^0(X,L_p)<+\infty$, set
\begin{equation}\label{eq:5.2a}
  \kappa_p:=\max_{x\in X\setminus \mathrm{Bl}(L_p)} 
\rank_{x}\Phi_p \leq n.
\end{equation}
If $\dim H^0(X,L_p)=0$, then we set $\kappa_p:=-\infty$.\\

{(ii)} Assume the countable sequence 
$\mL=\{L_p:p\in \mS\}$ to be such that 
$\dim H^0(X,L_p)<+\infty$ for $p\gg 1$ in $\mS$. The
  asymptotic Kodaira--Iitaka dimension of the sequence 
  $\mL$ is defined by
\begin{equation}\label{eq:5.3a}
  \widehat{\kappa}(\mL):=\limsup_{p\in\mS\,,\,p\to+\infty}\, 
\kappa_p.
\end{equation}
Such a sequence of line bundles $\mL$ is called asymptotically 
big if $\widehat{\kappa}(\mL)=\dim X$.
\end{defn}

\begin{defn}\label{defn:5.2Andreotti}
A connected complex manifold $X$ is called Andreotti pseudoconcave 
if there exists a non-empty open set $Y\Subset X$ with 
a smooth boundary 
$\partial Y$ such that the Levi form of $Y$ has at least 
one negative eigenvalue 
at each point of $\partial Y$.
\end{defn}
Note that compact manifolds (take $Y=X$) and all $q$-concave manifolds 
of dimension $n\geq 2$ with $1\leq q \leq n-1$ 
are Andreotti pseudoconcave. 

The following result provides an extension of the classical 
Siegel lemma (see \cite[Proposition 5.7]{M:96} and 
\cite[Lemma 2.2.6 and Theorem 3.4.5]{MR2339952}) to the case 
of sequences. 
\begin{prop}\label{prop:Siegel}
  Let $X$ be an Andreotti pseudoconcave manifold, and let 
  $(\mL,h^{\mL})$ be a (countable) sequence of 
  holomorphic Hermitian line bundles on $X$ satisfying 
  Assumption (H) on $X$ with $\mA=\{\mA_p\to+\infty\}$ and 
  limit $\omega \in \Omega^{1,1}(X,\C)\cap  \Omega^{2}(X,\R)$. 
  Then there exists $C=C(\mL,h^{\mL})>0$ such that for all $p\in\mS$,
  \begin{equation}
    \dim H^0(X,L_p)\leq C \mA_p^{\kappa_p}.
\end{equation}
\end{prop}
\begin{proof}
Since $X$ is Andreotti pseudoconcave, every holomorphic line bundle 
$L\to X$ satisfies
$\dim H^0(X,L)<\infty$ (see \cite[Theorem 3.4.5]{MR2339952}), 
so $\kappa_p$ is well-defined for every $L_p\in\mL$. 
We proceed as in \cite[Proposition 5.7]{M:96} and 
\cite[Lemmas 2.2.6, 3.4.4, and Theorem 3.4.5]{MR2339952}, 
together with the uniform local trivializations constructed 
in Lemmas \ref{lm:3.14} and \ref{lm:flimit} 
(see also \cite[Lemmas 2.1 and 2.4]{CLMM23}).

For $a\in\mathbb{C}^n$ and $r>0$, let 
$P(a;r):=\{z\in\mathbb{C}^n:|z_j-a_j|<r,\ j=1,\ldots,n\}$ 
be the \emph{polydisc} centered at $a$ with radius $r$, 
and $S(P(a;r)):=\{z\in\mathbb{C}^n:|z_j-a_j|=r,\ j=1,\ldots,n\}$ 
its Shilov boundary.

As in the proof of \cite[Proposition 5.7]{M:96} and 
\cite[Lemma 3.4.4]{MR2339952}, if $X$ is an 
Andreotti pseudoconcave manifold, we can find an open subset
 $Y\Subset X$ with a smooth boundary such that, for each 
 $x\in \ov{Y}$, there exists a local holomorphic chart 
 $U_x$ centered at $x$ with a coordinate polydisc 
 $P_x(0;r_x)\subset \C^n$ of radius $r_x>0$ satisfying 
 the following properties:

\manualitem{(a)} Each $L_p$ on $P_x(0;r_x)$ is trivialized for all $p$, 
where $P_x(0;r_x)$ can be taken inside the local chart 
as in Lemma \ref{lm:3.14};

\manualitem{(b)} The Shilov boundary $S(P_x(0;r_x))$ of $P_x(0;r_x)$ 
satisfies $S(P_x(0;r_x))\subset Y.$

Fix the subset $Y$ above (for compact $X$, the following 
proof works with $Y=X$). We may restrict to the case in which 
$\dim H^0(X,L_p)>0$ holds for every $p\in \mS$. 
Note that since the set $\mS$ is countable,
\begin{equation}\label{eq:5.5a}
  \{x\in\ov{Y}\;:\; \rank_x \Phi_p =\kappa_p\,,\, 
\text{ for all }\, p\in\mS\}
\end{equation}
is a dense subset of $\ov{Y}$.

Let $\{x_1,\ldots, x_N\}$ be a finite set of points of $\ov{Y}$ 
with the following properties:

\manualitem{(i)} The coordinate polydiscs $P_{x_j}(0;r_{x_j}/e)$ 
($j=1,\ldots, N$) form an open covering of $\ov{Y}$, that is,
\begin{equation}\label{eq:5.6a}
  \ov{Y}\subset \cup_{j=1}^N P_{x_j}(0;r_{x_j}/e).
\end{equation}
\manualitem{(ii)} Each $S(P_{x_j}(0;r_{x_j}))\subset Y$.

\manualitem{(iii)} For any $j\in\{1,\ldots, N\}$ and $p\in\mS$, 
the Kodaira map $\Phi_p$ has rank $\kappa_p$ at $x_j$.

\manualitem{(iv)} For each $x_j$, choose uniform holomorphic 
trivializations of $L_p$ on an open neighborhood of 
$\ov{P_{x_j}(0;r_{x_j})}$ as in Lemmas \ref{lm:3.14} and 
\ref{lm:flimit}; 
taking $P_{x_j}(0;r_{x_j})$ sufficiently small is always possible 
by the proof of \cite[Lemma 3.4.4]{MR2339952}. 
These trivializations provide local holomorphic frames 
$\sigma_{p,x_j}$ of $L_p$ over neighborhoods of $P_{x_j}
(0;r_{x_j})$, as in \eqref{eq:3.35Paris}, and the estimate 
\eqref{eq:3.41Decay} holds on $P_{x_j}(0;r_{x_j})$.

We set
\begin{equation}
\varphi(\mL):=\sup\left\{\left(\frac{|\sigma_{p,x_j}(x)|_{h^{L_p}}}
{|\sigma_{p,x_k}(x)|_{h^{L_p}}}\right)^{1/\mA_p}\;:\; 
x\in\ov{P_{x_j}(0;r_{x_j})}\cap \ov{P_{x_k}(0;r_{x_k})},\;
 1\leq j,k\leq N,\; p\in\mS\right\}\geq 1.
\end{equation}
A key observation from \eqref{eq:3.35Paris}, 
\eqref{eq:3.41Decay}, and Assumption (H) is that 
\begin{equation}
\varphi(\mL)<\infty.
\end{equation}
For each $s\in H^0(X,L_p)$, we can write on $\ov{P_{x_j}(0;r_{x_j})}$
\begin{equation}\label{eq:5.9a}
  s=s_j\sigma_{p,x_j},
\end{equation}
where $s_j$ is a holomorphic function on a neighborhood 
of $\ov{P_{x_j}(0;r_{x_j})}$.
Define 
\begin{equation}
    \|s\|_{p,\infty}:=\sup \{|s_j(x)|\;:\; x\in 
    \ov{P_{x_j}(0;r_{x_j})},\; j=1,\ldots, N\}.
\end{equation}
Given $s\in H^0(X,L_p)$, there exist $j\in\{1,\ldots, N\}$ 
and $y\in S(P_{x_j}(0;r_{x_j}))$ such that
$$\|s\|_{p,\infty}=|s_{j}(y)|.$$
Now choose $k\neq j$ such that $y\in P_{x_k}(0;r_{x_k}/e)$. Then
\begin{equation}
    \|s\|_{p,\infty}=|s_{j}(y)|
    =\left|\frac{\sigma_{p,x_k}(y)}{\sigma_{p,x_j}(y)}s_k(y)\right|
    \leq \varphi(\mL)^{\mA_p}|s_k(y)|.
\end{equation}
By applying the Schwarz inequality for $s_k$ on the polydisc 
$P_{x_k}(0;r_{x_k})$ (see \cite[(2.2.6) and Problem 2.3]{MR2339952}), 
we obtain that if $s$ vanishes with order $\ell\geq 1$ at 
every $x_k$ (that is, all the local derivatives of order 
$\leq \ell-1$ vanish there), then
\begin{equation}
\|s\|_{p,\infty}\leq \varphi(\mL)^{\mA_p}e^{-\ell}\|s\|_{p,\infty}.
\label{eq:5.6GBU25}
\end{equation}
Since each $\Phi_p$ has constant rank near $x_j$, there exists 
a submanifold $Z_{p,j}$ in a neighborhood of $x_j$ that is 
transverse at $x_j$ to the fiber $\Phi_p^{-1}(\Phi_p(x_j))$ 
and satisfies $\dim Z_{p,j}=\kappa_p\,$. Consider a section 
$s\in H^0(X,L_p)$ that vanishes with order 
$\ell_p:=\lfloor\mA_p\log \varphi(\mL)\rfloor+1$ at $x_j$ 
along $Z_{p,j}$. Since $s/s_0$ factors through $\Phi_p$ near 
$x_j$ for any $s_0\in H^0(X,L_p)$ with $s_0(x_j)\neq0$, 
such an $s$ vanishes with order $\ell_p$ at $x_j$ on $X$, 
so \eqref{eq:5.6GBU25} applies.

Let $\mathbf{m}_{Z_{p,j},x_j}$ denote the maximal ideal of 
the ring $\mathscr{O}_{Z_{p,j},x_j}$. Consider the map
\begin{equation}
    H^0(X,L_p)\to \prod_{j=1}^N L_{p,x_j}\otimes 
    (\mathscr{O}_{Z_{p,j},x_j}/\mathbf{m}_{Z_{p,j},x_j}^{\ell_p}),
\end{equation}
which sends every section to its jets of order $\ell_p-1$ 
at the $x_j$ along $Z_{p,j}$. By our choice of $\ell_p$ 
and \eqref{eq:5.6GBU25}, this map is injective, so 
$\dim H^0(X,L_p)\leq N\binom{\ell_p+\kappa_p-1}{\kappa_p}
\leq C\mA_p^{\kappa_p}$.
\end{proof}

\begin{defn}\label{vol_H}
For a sequence of holomorphic line bundles $\mL=\{L_p\}$ together
with prescribed positive scales $\mA=\{\mA_p\to+\infty\}$, define
\begin{equation}
\vol_H(\mL;\mA):=\limsup_{\substack{p\to+\infty\\p\in\mS}}
\frac{n!}{\mA_p^n}\dim H^0(X,L_p)\in[0,+\infty].
\end{equation}
When the scaling sequence $\mA$ is clear from context, 
we simply write $\vol_H(\mL)$. 
Note that, with the bundles
and scales fixed, the value is independent of Hermitian metrics.
\end{defn}

\begin{cor}\label{Cor:5.4Big}
{Under the hypotheses of Proposition \ref{prop:Siegel},
$\vol_H(\mL)>0$ implies that $\mL$ is asymptotically big.}
\end{cor}
\begin{proof}
On a subsequence, $c\mA_p^n\leq \dim H^0(X,L_p)\leq
C\mA_p^{\kappa_p}$ by Siegel's lemma. Since $\kappa_p\leq n$ is an
integer and $\mA_p\to+\infty$, $\kappa_p=n$ for $p\gg1$ 
in this subsequence.
\end{proof}

\begin{rem}\label{rmk:5.5bigness}
    For {a} sequence $\mL$ satisfying Assumption (H), we 
    define another version of the Kodaira--Iitaka dimension 
    as follows:
    $\kappa(\mL):=\max_{p\in\mS} \kappa_p.$
    It is clear that $\kappa(\mL) \geq \widehat{\kappa}(\mL)$. 
    {The condition $\kappa(\mL)=n=\dim X$} already implies that 
    the line bundle $L_{p_0}$ is big on $X$ for some $p_0\in \mS$
     with $\kappa_{p_0}=n$. Moreover, given 
     an Andreotti pseudoconcave manifold $X$, 
     a holomorphic line bundle $L$ on $X$ is big if and only if 
     the sequence {$\{L^{\otimes p}\}_{p\in \N^\ast}$} is 
     asymptotically big on $X$.
\end{rem}

More discussion on the asymptotic big sequences for 
noncompact Andreotti pseudoconcave manifolds will be given 
in our subsequent paper \cite{LMMW2026b}, and in the sequel, 
we will focus on the compact complex manifolds.

\subsection{Morse inequalities and 
volume functions}\label{ss:6.1volume}
Assume now that $X$ is compact. The space $\NS_\R(X)$ is as in
Definition \ref{defn:Neron-Severi}. 
Here $\partial X=\varnothing$, so 
$\square^{\mathrm D}_{p,X}=\square_p$. We can apply 
Theorem \ref{thm-l2hmi}, Corollary \ref{cor:2.13new}, and 
Theorem \ref{thm-l2hmi-2} with $X=K=U_0$. Thus, we obtain 
the corresponding holomorphic Morse inequalities.

\begin{thm}\label{thm:HMI-compact-s}
Let $X$ be a compact complex manifold of dimension $n\geq1$,
and let $(E,h^E)$ be a fixed holomorphic Hermitian vector bundle 
on $X$. Let $(\mL,h^{\mL})=\{(L_p,h^{L_p})\}_{p\in\mS}$ 
be a sequence of holomorphic Hermitian line bundles satisfying 
Assumption (H) on $X$ with scaling sequence 
$\mA=\{\mA_p\}_{p\in\mS}$ and limit $\omega$. 
Then we have the following results:

\manualitem{(1)} Weak Morse inequalities: for $q\in\{0,1,\ldots,n\}$,
\begin{equation}
    \dim H^q(X, L_p\otimes E)\leq 
    \rank(E)\frac{\mA_p^n}{n!}\int_{X(q\,,\, \omega)}(-1)^q
    \omega^n+o(\mA_p^n).
        \label{eq:compact-1}
\end{equation}

\manualitem{(2)} Strong Morse inequalities: for 
$q\in\{0,1,\ldots,n\}$,
\begin{equation}
    \sum_{j=0}^q (-1)^{q-j}\dim H^j(X, L_p\otimes E)\leq
     \rank(E)\frac{\mA_p^n}{n!}\int_{X(\leq q\,,\, \omega)}(-1)^q
     \omega^n+o(\mA_p^n),
        \label{eq:compact-2}
\end{equation}
with equality for $q=n$.

\manualitem{(3)} Lower bounds on the dimensions of 
holomorphic sections:
\begin{equation}
    \dim H^0(X, L_p\otimes E)\geq \rank(E)\frac{\mA_p^n}{n!}
    \int_{X(\leq 1,\, \omega)} \omega^n+o(\mA_p^n).
    \label{eq:compact-3}
\end{equation}
\end{thm}

If $\gamma=\omega+\sqrt{-1}\partial\ov\partial\varphi$
represents $[\omega]_\BC$, changing the metrics $h^{L_p}$ to
$h^{L_p}e^{-2\pi\mA_p\varphi}$ changes the limit $\om$ to $\gamma$
without changing sections. Thus \eqref{eq:compact-1} and
\eqref{eq:compact-3} imply
    \begin{equation}
    \begin{split}
    \sup\left\{\int_{X(\leq 1,\,\gamma)}\gamma^n:\gamma
    \in [\om]_\BC \right\}\leq \vol_{H}(\mL) 
    \leq \inf\left\{\int_{X(0,\,\gamma)}\gamma^n:\gamma
    \in [\om]_\BC \right\},
    \end{split}
        \label{eq-vol_H-L-2}
    \end{equation}
where $\gamma$ ranges over smooth real representatives.

\begin{defn}\label{defn:nef}
A real $(1,1)$-Bott--Chern class is pseudo-effective if it
contains a closed positive current, and big if it contains a
K\"ahler current $T\geq c\Theta$ for some $c>0$.
For a smooth representative $\omega$, the class is nef if for each
$\varepsilon>0$ there is a real smooth function $\varphi_\varepsilon$
such that
\(
 \omega+\frac{\sqrt{-1}}{2\pi}\partial\ddbar\varphi_\varepsilon
 >-\varepsilon\Theta.
\)
The pseudo-effective cone is closed; on a K\"ahler manifold, the nef
cone is the closure of the K\"ahler cone.
\end{defn}
\begin{defn}\label{def:approximation-data}
For $[\alpha]_\BC\in\NS_\R(X)$, write $\mL\to[\alpha]_\BC$ when
the bundles %
satisfy Assumption (H) with a representative of this class 
as limit. Define
    \begin{equation}
\vol_H([\alpha]_\BC):=\inf_{\mL\to[\alpha]_\BC}\vol_H(\mL),
    \label{eq:defvolumeclass}
\end{equation}
{and, following \cite[Definition (1.5)]{MR2684780},} we define
\begin{equation}\label{eq:6.7demaillyh0}
\begin{split}
\widehat h^0(X,[\alpha]_\BC):=\sup_{\mL\to[\alpha]_\BC}\vol_H(\mL).
\end{split}
\end{equation}
\end{defn}
In both definitions the sequences $\mL$ always exist by 
Proposition \ref{prop:2.6forms}.
Note \eqref{eq:6.7demaillyh0} agrees with Demailly's two-parameter
 definition
\begin{equation}\label{eq:6.15a}
 \widehat h^0(X,[\alpha]_\BC)
 =\limsup_{\substack{k\to+\infty,\ L\in\mathrm{Pic}(X)\\
      k^{-1}c_1(L)\to[\alpha]_\BC}}
  \frac{n!}{k^n}\dim H^0(X,L).
\end{equation}
The bounds \eqref{eq-vol_H-L-2} hold for $\vol_H$ and $\widehat h^0$ 
on $\NS_\R(X)$. Corollary \ref{cor:prescribed-volume} will show 
that they agree.

{For a big class $[\alpha]_\BC$, following
\cite[(1.15)--(1.16)]{MR2684780},}  define
\begin{equation}
    \Vol([\alpha]_\BC):=\sup\left\{\int_X T^n_{\mathrm{ac}}:
     T\in[\alpha]_\BC,T\geq \epsilon\Theta,\epsilon>0\right\}>0,
    \label{eq:defVol}
\end{equation}
and otherwise, set $\Vol=0$. Here, $T_{\mathrm{ac}}$
is the absolutely continuous part of $T$. The supremum is 
unchanged if $T$ has
analytic singularities %
\cite[Theorem 2.6 and Corollary 2.7]{BOUCKSOM_2002}.

\begin{prop}
\label{lem:big-class-volume}
For a big class $\alpha\in H^{1,1}_\BC(X,\R)$ on a 
compact Hermitian manifold $(X,\Theta)$,
\begin{equation}\label{eq-sup-big-pos}
\Vol(\alpha)=\sup\left\{\int_X T^n_{\mathrm{ac}}:
 T\in\alpha\mbox{ has algebraic singularities},T
 \geq \varepsilon\Theta,\varepsilon>0\right\},
\end{equation}
and
\begin{equation}\label{eq-sup-big}
\Vol(\alpha)=\sup\left\{\int_X T^n_{\mathrm{ac}}: 
T\in\alpha,T\geq 0\right\}.
\end{equation}
\end{prop}
\begin{proof}
By \cite[Theorem 2.4]{BOUCKSOM_2002}, for any 
$T\in \alpha,T\geq c\Theta,c>0$, there exist $T_k\in\alpha$ 
possessing algebraic singularities with $T_k\geq 
\frac{1}{2}c\Theta$ such that $T_{k,\mathrm{ac}}\to 
T_{\mathrm{ac}}$ a.e. Hence $\limsup_{k}\int_X 
T_{k,\mathrm{ac}}^n\geq \int_X T_{\mathrm{ac}}^n$ 
by Egoroff's lemma and Fatou's lemma along \cite[Proof of 
Corollary 3.3]{BOUCKSOM_2002}. The converse direction is trivial. 
This proves \eqref{eq-sup-big-pos}.

For \eqref{eq-sup-big}, fix a strictly positive current $T\in\alpha$
and a positive current $S\in\alpha$. Then
$T_\delta=(1-\delta)S+\delta T$ is strictly positive 
with $0<\delta<1$ and
$\int_X(T_\delta)_{\mathrm{ac}}^n\geq(1-\delta)^n
\int_XS_{\mathrm{ac}}^n$.
Let $\delta\downarrow0$ and take the supremum over $S$; 
the converse inequality is trivial.
\end{proof}

The bounded mass property means that there exists a Hermitian form
$\Theta$ on $X$ satisfying
\begin{equation}\label{eq:defBMP}
 \ov{\Vol}(X,\Theta):=
 \sup_{\substack{\varphi\in\cC^\infty(X,\R)\\
                 \Theta+\sqrt{-1}\partial\ov\partial\varphi>0}}
 \int_X(\Theta+\sqrt{-1}\partial\ov\partial\varphi)^n<\infty.
\end{equation}
It is bimeromorphically invariant \cite[Theorem 3.7]{Guedj_2022}
and holds on every manifold in Fujiki class $\mC$, that is,
bimeromorphic to a compact K\"ahler manifold; see also
\cite[Definitions 1.16--1.17 and Proposition 1.18]{Boucksom2025}.

\begin{rem}\label{rem:volume-comparison}
Under the bounded mass property, the upper and lower volumes of
Boucksom--Guedj--Lu coincide on closed classes
\cite[Proposition~3.16]{Boucksom2025}. For a big closed class $\alpha$,
their common value is the supremum of the non-pluripolar masses
$\int_X\langle T^n\rangle$ over positive currents $T\in\alpha$ with
solvable singularities \cite[Example~3.2 and Lemma~3.10]{Boucksom2025}.
Such a current is smooth outside a proper analytic subset, and neither
$\langle T^n\rangle$ nor $T_{\mathrm{ac}}^n$ charges that subset. Hence
$\int_X\langle T^n\rangle=\int_X T_{\mathrm{ac}}^n$.
Since algebraic singularities become divisorial on a log resolution,
this supremum includes all currents in \eqref{eq-sup-big-pos} and is
bounded above by \eqref{eq-sup-big}. Thus it equals $\Vol(\alpha)$.
For a closed class outside the big cone, the common volume vanishes by
\cite[Theorem~3.20]{Boucksom2025}, and $\Vol(\alpha)=0$ by definition.
On K\"ahler $X$ this also recovers Boucksom's volume
\cite[\S4.1]{BOUCKSOM_2002}, whose value is
\eqref{eq-sup-big} on big classes and vanishes on non-big classes
\cite[Theorem 4.7]{BOUCKSOM_2002}.
\end{rem}
Demailly states the following identity in \cite[Theorem (1.17)]{MR2684780}
and refers to Boucksom's volume formula \cite[Theorem~1.2]{BOUCKSOM_2002}.
We give the proof here to explain the passage from powers of a fixed line
bundle to an arbitrary sequence of line bundles whose normalized Chern
classes converge to $[\alpha]_\BC$.

\begin{thm}\label{thm:6.6BDP}
 Let $X$ be a connected, compact complex manifold of dimension $n\geq 1$. 
 For $[\alpha]_\BC\in  \mathrm{NS}_\R(X)\,$, we have
\begin{equation}
     \widehat{h}^0(X,[\alpha]_\BC)=\Vol([\alpha]_\BC).
     \label{eq:6.10Demailly}
\end{equation}
Moreover, if there exists $[\alpha]_\BC\in  \mathrm{NS}_\R(X)\,$ 
such that $\Vol([\alpha]_\BC)>0\,$, then $X$ is Moishezon.
\end{thm}

\begin{proof}
Fix a real-linear map 
$\sigma:\NS_\R(X)\to\Omega^{1,1}(X,\C)\cap\Omega^2(X,\R)$
that associates each class with a smooth representative. 
If $[\alpha]_\BC\in\NS_\R(X)$ contains a K\"{a}hler current $T\geq\epsilon\Theta$, choose a nearby
rational class $\alpha'$ with
$T+\sigma(\alpha'-[\alpha]_\BC)\geq\epsilon\Theta/2$.
Clearing denominators in $\alpha'$ gives an integral class containing a K\"ahler
current. The Ji--Shiffman--Bonavero criterion
\cite[Theorem 2.3.30]{MR2339952} shows that $X$ is Moishezon.
Likewise, positivity of $\widehat h^0$ gives an asymptotically big
sequence, so Corollary \ref{Cor:5.4Big} and
Remark \ref{rmk:5.5bigness} imply that $X$ is Moishezon.
Both functions in \eqref{eq:6.10Demailly} vanish on $\NS_\R(X)$ when $X$ is not
Moishezon.

On a connected smooth projective manifold $Y$, let $\vol_Y$ denote
the classical volume on $\NS_\R(Y)=N^1(Y)_\R$, the space of real divisors 
modulo numerical equivalence. We claim that
\begin{equation}\label{eq:projective-volume-limit}
 A_p^{-1}c_1(L_p)\rightarrow\beta
 \quad\Longrightarrow\quad
 \frac{n!}{A_p^n} \dim H^0(Y,L_p)\rightarrow\vol_Y(\beta)
\end{equation}
for arbitrary line bundles $L_p$ and positive real numbers 
$A_p\to +\infty$. The volume of line bundles, numerical invariance, 
homogeneity and continuity
of volume on projective varieties are classical; see
\cite[Theorem 2.3]{LazarsfeldMustata2009} and
\cite[Proposition 2.2.41, Theorem 2.2.44 and Corollary 2.2.45]{Lazarsfeld_2004}.

If $A_p^{-1}c_1(F_p)\to d$ with $d$ ample, then $F_p\otimes K_Y^{-1}$
is ample for all sufficiently large $p$, by openness of the ample cone.
Kodaira vanishing and the Riemann--Roch-Hirzebruch formula give
\begin{equation}\label{eq:5.22a}
\dim H^0(Y,F_p)=\chi(Y,F_p)
=\frac{A_p^n}{n!}\biggl(\int_Y d^n+o(1)\biggr)>0.
 \end{equation}
Choose rational classes $\beta^\pm=c_1(B^\pm)/m_\pm$ close to $\beta$
such that $\beta-\beta^-$ and $\beta^+-\beta$ are ample, and put
$\ell_p^\pm=\lfloor A_p/m_\pm\rfloor$. So $\ell_p^\pm/A_p\rightarrow 1/m_\pm$. 
Applying the observation to
$F_p^-=L_p\otimes(B^-)^{-\ell_p^-}$ and
$F_p^+=(B^+)^{\ell_p^+}\otimes L_p^{-1}$ gives the following 
injections as morphisms of sheaves
\begin{equation}\label{eq:5.23a}
 (B^-)^{\ell_p^-}\hookrightarrow L_p
 \hookrightarrow(B^+)^{\ell_p^+}.
\end{equation}
Taking global sections and using the volume limit for powers of the fixed
bundles $B^\pm$, together with homogeneity of $\vol_Y$, gives
\begin{equation}\label{eq:5.24a}
 \vol_Y(\beta^-)\leq
 \liminf_p\frac{n!\dim H^0(Y,L_p)}{A_p^n}
 \leq\limsup_p\frac{n!\dim H^0(Y,L_p)}{A_p^n}
 \leq\vol_Y(\beta^+).
\end{equation}
Letting $\beta^\pm\to\beta$ proves \eqref{eq:projective-volume-limit}
by continuity of $\vol_Y$.

Suppose now that $X$ is Moishezon. Choose a modification $\mu:Y\to X$
with $Y$ smooth projective and put $\beta=\mu^*[\alpha]_\BC$.
For every approximation $\mL\to[\alpha]_\BC$, we have
$A_p^{-1}c_1(\mu^*L_p)\to\beta$. Since $\mu_*\mathcal O_Y=\mathcal O_X$,
pullback identifies the sections of $L_p$ on $X$ with those of $\mu^*L_p$
on $Y$. Hence \eqref{eq:projective-volume-limit} gives
\begin{equation}
    \frac{n!}{A_p^n}\dim H^0(X,L_p)
    =\frac{n!}{A_p^n}\dim H^0(Y,\mu^*L_p)\longrightarrow\vol_Y(\beta).
    \label{eq-all-vol}
\end{equation}

We show that $\vol_Y(\beta)=\Vol([\alpha]_\BC)$. On $Y$, Boucksom's
formula \cite[Theorem~1.2]{BOUCKSOM_2002} and homogeneity give
\begin{equation}\label{eq:5.26a}
 \vol_Y(\beta)=\sup_{\substack{S\in\beta\\S\geq0}}\int_Y S_{\mathrm{ac}}^n
\end{equation}
for rational classes, where $S$ ranges over closed positive currents and
the right-hand side is set to zero if there are none. Both sides are
continuous in $\beta$, by continuity of the classical volume and
\cite[Corollary~4.11]{BOUCKSOM_2002}, so the formula holds on $\NS_\R(Y)$.
This volume is positive precisely when $\beta$ is big
\cite[Theorem~4.7]{BOUCKSOM_2002}. It therefore agrees with $\Vol(\beta)$
by \eqref{eq:defVol} and Proposition~\ref{lem:big-class-volume}.

Let $T$ be a K\"ahler current in $[\alpha]_\BC$. Its pullback $\mu^*T$
is a closed positive current in $\beta$. Since $\mu$ is biholomorphic
outside proper analytic subsets of $Y$ and $X$, which have measure zero,
\begin{equation}\label{eq:5.27a}
 \int_Y(\mu^*T)_{\mathrm{ac}}^n=\int_X T_{\mathrm{ac}}^n.
\end{equation}
Taking the supremum in \eqref{eq:defVol} gives
$\Vol([\alpha]_\BC)\leq\vol_Y(\beta)$. This also holds when
$[\alpha]_\BC$ is not big, since then $\Vol([\alpha]_\BC)=0$.

For the reverse inequality, it suffices to consider $\vol_Y(\beta)>0$.
Since $\beta$ is then big, we may compute $\Vol(\beta)$ using K\"ahler
currents. Fix a K\"ahler form $\omega_Y$ on $Y$ and choose $c>0$ such
that $\omega_Y\geq c\,\mu^*\Theta$. For every current $S\in\beta$ with
$S\geq\delta\omega_Y$, $\delta>0$, the pushforward $\mu_*S$ represents
$[\alpha]_\BC$, since $\mu_*\mu^*\alpha=\alpha$ and pushforward commutes
with $\partial\ov\partial$. Moreover,
\begin{equation}\label{eq:5.28a}
 \mu_*S\geq c\delta\,\mu_*\mu^*\Theta=c\delta\,\Theta,\qquad
 \int_X(\mu_*S)_{\mathrm{ac}}^n=\int_Y S_{\mathrm{ac}}^n,
\end{equation}
where the equality of integrals follows by the same change of variables.
Thus $\mu_*S$ is admissible in \eqref{eq:defVol}. Taking the supremum
over $S$ gives $\vol_Y(\beta)\leq\Vol([\alpha]_\BC)$.
It follows from \eqref{eq-all-vol} that every approximation has limit
$\Vol([\alpha]_\BC)$.
Taking the supremum in \eqref{eq:6.7demaillyh0} yields
\eqref{eq:6.10Demailly}.
\end{proof}
Actually, in combination with $\partial\ov\partial$-Lemma 
(see Theorem \ref{thm:ddbarlemma}) for the Moishezon manifolds,
the proof of Theorem \ref{thm:6.6BDP} gives the following result.
\begin{cor}\label{cor:prescribed-volume}
Let $X$ be a connected compact complex manifold of dimension $n\geq1$,
and let $[\alpha]_\BC\in\NS_\R(X)$. Let $\{L_p\}_{p\in\mS}$ be a
sequence of holomorphic line bundles, indexed as in Assumption (H), 
and let $\mA_p>0$ tend to infinity. Suppose that
\[
{\mA_p^{-1}c_1(L_p)}\rightarrow[\alpha]_\BC
\quad\text{in }H^{1,1}_\BC(X,\R).
\]
Then
\begin{equation}\label{eq:prescribed-volume-limit}
\lim_{\substack{p\to +\infty\\p\in\mS}}
\frac{n!}{\mA_p^n}\dim H^0(X,L_p)=\Vol([\alpha]_\BC).
\end{equation}
In particular, every approximation $\mL\to[\alpha]_\BC$ satisfies
\begin{equation}\label{eq:sequence-class-volume}
\vol_H(\mL)=\vol_H([\alpha]_\BC)=\widehat h^0(X,[\alpha]_\BC)
=\Vol([\alpha]_\BC).
\end{equation}
\end{cor}

For a compact K\"{a}hler manifold, if $L$ is a nef line bundle 
(that is, $c_1(L)$ is a nef class), then
$\Vol(L)=\int_X c_1(L)^n \geq 0$; see 
\cite[Corollary (6.8)]{Demailly_1996} and 
\cite[Corollary 2.3.38]{MR2339952}. With the help of 
\eqref{eq:defBMP}, we can extend this result further, 
obtaining an analogue of \cite[Lemma 4.4]{Guedj_2022}.

\begin{thm}\label{thm:6.3nefclass}\label{C:volclass}
Let $(X,\Theta)$ be a {connected} compact Hermitian manifold 
of dimension $n$ with {the} \textit{bounded mass property}
\eqref{eq:defBMP}, and let $\om$ be a smooth real closed 
$(1,1)$-form on $X$ such that $[\omega]_\BC\in \mathrm{NS}_\R(X)$. 
Assume the class $[\om]_\BC$ is nef\,. 
If $(\mL,h^{\mL})=\{(L_p,h^{L_p})\}_{p\in\mS}$ is a sequence of 
holomorphic line bundles such that Assumption (H) holds on $X$ 
with limit $\omega$, then
    \begin{equation}
     \dim H^q(X,L_p)=o(\mA_p^n),\qquad 1\leq q\leq n.
        \label{eq:6.13nef}
    \end{equation}
    Moreover,
  \begin{equation}
\Vol([\om]_\BC)=\vol_{H}(\mL)=\lim_{p\to+\infty}
\frac{n!}{\mA_p^n}\dim H^0(X,L_p)
   =\int_X \om^n \geq 0.
   \label{eq:6.12nefvol}
\end{equation}
\end{thm}
\begin{proof}
For $0<\varepsilon<1$, by nefness, let 
$\varphi_\varepsilon\in\cC^\infty(X,\R)$ be such that
$$\omega_\varepsilon:=\om+\sqrt{-1}\partial\ov{\partial}
\varphi_\varepsilon \geq -\varepsilon\Theta\, .$$
Now let 
$h^{L_p}_\varepsilon:=h^{L_p}e^{-2\pi \mA_p\varphi_\varepsilon}$ 
on $L_p$, so that $(L_p,h^{L_p}_{\varepsilon})$ now converges 
to $\om_\varepsilon$ as in Assumption (H) with respect to  
$\mA=\{\mA_p\}_{p\in\mS}$. By \eqref{eq:compact-1}, we have 
for any $\varepsilon>0$,
\begin{equation}
 \dim H^q(X,L_p) \leq \frac{\mA_p^n}{n!}
\int_{X(q,\om_\varepsilon)} (-1)^q \om_{\varepsilon}^n 
  +o(\mA_p^n).
    \label{eq:6.14nef}
\end{equation}
Let $1_{X(q,\om_\varepsilon)}$ denote the characteristic function 
of $X(q,\om_\varepsilon)$. Then, by \cite[(2.3.57)]{MR2339952}, 
we have
\begin{equation}
0\leq \frac{(-1)^q}{n!}\om_\varepsilon^n 1_{X(q,\om_\varepsilon)}
 \leq \frac{1}{q!}(\varepsilon\Theta)^q\wedge
 \frac{1}{(n-q)!}(\omega_\varepsilon+\varepsilon\Theta)^{n-q}.
\end{equation}
Then, using the \textit{bounded mass property} and 
\cite[Lemma 2.4 and Proof of (2.8)]{Boucksom2025}, 
there exists a constant $C>0$ such that for all 
$\varepsilon\in(0,1)$,
\begin{equation}
  0\leq  \int_X \Theta^q\wedge(\omega_\varepsilon
  +\varepsilon\Theta)^{n-q}\leq C.
  \label{eq:BMP-1}
\end{equation}
Therefore, \eqref{eq:6.14nef} implies that
\begin{equation}
  \limsup_{p\to+\infty} \frac{n!}{\mA_p^n}\dim H^q(X,L_p) 
  \leq \binom{n}{q}C\varepsilon^q.
\end{equation}
Then, by letting $\varepsilon \to 0$, we obtain \eqref{eq:6.13nef}.

Applying \eqref{eq:compact-2} with $q=n$, where equality holds, 
and using \eqref{eq:6.13nef}, we obtain 
    \begin{equation}
    \dim H^0(X, L_p)=\frac{\mA_p^n}{n!}\int_{X}\omega^n+o(\mA_p^n),
        \label{eq:compact-nef}
\end{equation}
which implies \eqref{eq:6.12nefvol} by the definition of 
$\vol_H(\mL)$ and \eqref{eq:sequence-class-volume}.
\end{proof}

\subsection{Algebraic consequences of 
the Morse inequalities}\label{ss:6.2algebraic}

By the same arguments as in \cite[\S 2.4]{MR2339952}, we obtain 
a generalization of Demailly's algebraic Morse inequalities 
\cite[(12.3) Theorem]{Demailly_1996}.
\begin{thm}\label{thm:6.12algebraic}
Let $X$ be a compact complex manifold of dimension $n\geq 1$ 
with the \textit{bounded mass property} \eqref{eq:defBMP}. 
Let $\alpha$ and $\beta$ be smooth real closed $(1,1)$-forms
 on $X$. Assume that the classes $[\alpha]_\BC$ and $[\beta]_\BC$ 
 are nef\,. Suppose that there exist two sequences of
  holomorphic line bundles $(\mF,h^{\mF})=\{(F_p,h^{F_p})\}_p$ 
  and $(\mE,h^{\mE})=\{(E_p,h^{E_p})\}_p$ on $X$ satisfying 
  Assumption (H) on $X$ with respective limits $\alpha$ and 
  $\beta$ and the same scaling sequence $\mA=\{\mA_p\}_{p\in\mS}$. 
  Then, for $q=0,1, \cdots, n$, as $p\rightarrow+\infty$, we have
\begin{equation}
\sum_{j=0}^q (-1)^{q-j}\dim H^j(X,F_p\otimes E^*_p)
  \leq\frac{\mA_p^n}{n!}\sum_{j=0}^q (-1)^{q-j}\binom{n}{j}
  \int_X \alpha^{n-j}\wedge \beta^j+o(\mA_p^n),
\end{equation}
 with equality for $q=n$. In particular, we have 
 \begin{equation}
\vol_{H}(\mF\otimes\mE^*)\geq\int_X \alpha^n
-n\int_X \alpha^{n-1}\wedge \beta.
\label{eq:6.14algebraic}
\end{equation}
\end{thm}

\begin{thm}\label{thm:6.11nef}\label{cor:twovolumes}
Let $X$ be a compact complex manifold of dimension $n\geq 1$.

\manualitem{(i).} For any $[\alpha]_\BC\in \mathrm{NS}_\R(X)$, we have
\begin{equation}\label{eq_tr_ns}
\Vol([\alpha]_\BC) \geq \sup\left\{\int_{X(\leq 1,\gamma)}\gamma^n:
\text{ all smooth real } (1,1)\text{-forms }\gamma
\in [\alpha]_\BC \right\}.
\end{equation}

\manualitem{(ii).} Assume that $X$ satisfies the 
\textit{bounded mass property}.
Let $\alpha,\beta\in\Omega^{1,1}(X,\C)\cap\Omega^{2}(X,\R) $ 
be closed forms such that  
$[\alpha]_\BC,\,[\beta]_\BC\in \mathrm{NS}_\R(X)$. 
If both $[\alpha]_\BC$ and $[\beta]_\BC$ are nef, then
    \begin{equation}
\Vol([\alpha-\beta]_\BC)\geq \int_X \alpha^n
-n\int_X\alpha^{n-1}\wedge \beta.%
   \label{eq:BMP-vol}
\end{equation}
Moreover, if
$$\int_X \alpha^n>n\int_X \alpha^{n-1}\wedge \beta\,,$$
then $[\alpha-\beta]_\BC$ contains a K\"{a}hler current and $X$
 is Moishezon.
\end{thm}
\begin{proof}
Part (i) is \eqref{eq-vol_H-L-2} combined with
Corollary \ref{cor:prescribed-volume}. Part (ii) follows from 
part (i) when $X$ has the \textit{bounded mass property}; 
see \cite[\S10.1, Remarks about the conjecture]{Boucksom_2012}.
\end{proof}

Very recently, Tosatti \cite[Theorem 1.1]{Tosatti_2026} 
proved the inequality \eqref{eq:BMP-vol} for arbitrary nef classes in 
$H^{1,1}_\BC(X,\R)$ on every compact K\"{a}hler manifold.

\section{Singular aspects of Morse inequalities for sequences
 of line bundles}
\label{s6:singular}

We now consider singular metrics on a compact Hermitian
manifold $(X,\Theta)$. We first prove Morse inequalities for cohomology
with multiplier ideals. These give lower bounds for the dimensions
of spaces of holomorphic sections in terms of positive currents,
leading to a volume formula under the bounded mass property and
criteria for big real N\'eron--Severi classes.

This section is organized as follows. In Section \ref{ssec:singular-morse} we recall
the definitions of singular metrics and multiplier ideals, and prove
Morse inequalities for cohomology with multiplier ideals. 
In Section \ref{s6.2a}, we introduce the pseudo-effective sequence 
under the bounded mass property, and give a volume formula for real
N\'eron--Severi classes.
In Section \ref{s6.3a} we give criteria for big classes. 

\subsection{Singular metrics and multiplier
 ideals}\label{ssec:singular-morse}

We use the conventions of \cite[\S2.3.1--2.3.2]{MR2339952}
and \cite[Definition 2.1]{CMW23}.

\begin{defn}\label{def:singular-metric}
A function is quasiplurisubharmonic if it is locally the sum
of a plurisubharmonic function and a smooth function.
For a smooth metric $h_0^L$ and a real locally integrable $\varphi$,
the singular metric $h^L=h_0^Le^{-2\varphi}$ has curvature
\(R^{(L,h^L)}=R^{(L,h_0^L)}+2\partial\ddbar\varphi\), and
\(c_1(L,h^L)=c_1(L,h_0^L)
+\frac{\sqrt{-1}}{\pi}\partial\ddbar\varphi\).
Its regular locus $R(h^L)$ is the largest open set where the metric
is smooth, and $S(h^L)$ is its complement.

The potential $\varphi$ has analytic singularities if, for a coherent
ideal sheaf $\cI\subset\cO_X$ and a constant $c>0$, it is locally
\begin{equation}\label{e:algsing}
 \varphi=\frac c2\log\sum_{j=1}^t|f_j|^2+\psi,
\end{equation}
with $f_j$ generating $\cI$ and $\psi$ smooth.
It has algebraic singularities if $c$ is rational.
Such potentials are quasiplurisubharmonic and have singular locus
$\supp V(\cI)=\{\varphi=-\infty\}$. 
We say that $h^L$ has analytic (resp.\ algebraic) singularities if
$\varphi$ has analytic (resp.\ algebraic) singularities.
\end{defn}

We also allow locally at most countable generators $\{f_j\}$ 
of \eqref{e:algsing}, which occur in Demailly regularization. 
Let $\pi:\til X\to X$ be a log resolution of the associated coherent
integral-closure ideal \cite[(2.3.24)]{MR2339952}, biholomorphic
outside its zero set. If $g$ locally generates the pullback ideal, then
$\pi^*\varphi-c\log|g|$ 
is smooth \cite[Lemma 2.3.19]{MR2339952}. 
Thus the resolution argument below applies to these potentials as well. 
For compact singular locus, resolution \cite[Theorem 2.3]{CMW23} 
expresses the curvature as a smooth form plus an effective
 real normal-crossings divisor. Such metrics have solvable 
 singularities in the sense of \cite[Definition 1.6]{Boucksom2025}.
That broader notion does not require the divisorial 
coefficients to be rational.

\begin{defn}\label{def:multiplier-ideal}
The Nadel multiplier ideal sheaf $\cJ(\varphi)$ consists of 
holomorphic germs $f$
for which $|f|^2e^{-2\varphi}$ is locally integrable, and
$\cJ(h^L):=\cJ(\varphi)$ when $h^L=h_0^Le^{-2\varphi}$. 
\end{defn}
The sheaf $\cJ(\varphi)$ is a coherent analytic sheaf if $\varphi$
is quasiplurisubharmonic. 
For $\varphi$ with analytic singularities and a smooth closed real
$(1,1)$-form $\omega_0$, put $S:=\{\varphi=-\infty\}$ and
$\omega:=\omega_0+\frac{\sqrt{-1}}{\pi}\partial\ddbar\varphi$.
For $0\leq q\leq n$, we define the index sets
\begin{equation}\label{eq:6.2a}
X(q)=X(q,\omega):=\{x\in X\setminus S:
\omega_x\text{ has signature }(q,n-q)\},
\end{equation}
and set $X(\leq q)=X(\leq q,\omega):=\bigcup_{j=0}^q X(j,\omega)$.
Signature $(q,n-q)$ means that the form is nondegenerate, 
with $q$ negative
and $n-q$ positive eigenvalues with respect to any Hermitian metric 
on $X$. 
The integrals $\int_{X(q)}\omega^n$ are finite by change of variables,
since the pullback of $\omega|_{X\setminus S}$ extends smoothly to the
compact resolution $\til X$.

\begin{thm}\label{thm-sing-cmp}
Let $X$ be a compact complex manifold of dimension $n \geq 1$, 
and let $\om_0$ be a smooth real closed $(1,1)$-form on $X$. 
Let $(\mL,h^{\mL}_0)=\{(L_p,h^{L_p}_0)\}_{p\in\mS}$ 
be a sequence of holomorphic Hermitian line bundles such that 
Assumption (H) holds on $X$ with positive real scales 
$\mA=\{\mA_p\}_{p\in\mS}$ and limit $\omega_0$. 
Let $E$ be a fixed holomorphic vector bundle on $X$. 
Let $\varphi\in L_{\loc}^1(X,\R)$ have analytic singularities, 
with an arbitrary real coefficient $c>0$ in \eqref{e:algsing}. 
Let $h^{L_p}:=h^{L_p}_0 e^{-2\mA_p\varphi}$ 
be the corresponding singular Hermitian metric on $L_p$, and set
\(
\omega:=\omega_0+\frac{\sqrt{-1}}{\pi}\partial\ddbar\varphi.
\)
Then $\cJ(h^{L_p})=\cJ(\mA_p\varphi)$, and we have the following 
results:

\manualitem{(1)} Weak singular Morse inequalities: for 
$q\in\{0,1,\ldots,n\}$,
\begin{equation}\label{eq-wsmi}
    \dim H^q(X, L_p\otimes E\otimes\cJ(h^{L_p}))
    \leq \rank(E)\frac{\mA_p^n}{n!}\int_{X(q)}(-1)^q\omega^n
    +o(\mA_p^n).
\end{equation}

\manualitem{(2)} Strong singular Morse inequalities: for 
$q\in\{0,1,\ldots,n\}$,
\begin{equation}\label{eq-ssmi}
\sum_{j=0}^q (-1)^{q-j}\dim H^j(X, L_p\otimes E\otimes\cJ(h^{L_p}))
\leq \rank(E)\frac{\mA_p^n}{n!}\int_{X(\leq q)}(-1)^q\omega^n
+o(\mA_p^n),
\end{equation}
with asymptotic equality for $q=n$.

\manualitem{(3)} Lower bounds on the dimensions of holomorphic 
sections:
\begin{equation}\label{eq-lbdhs}
    \dim H^0(X, L_p\otimes E)\geq \rank(E)\frac{\mA_p^n}{n!}
    \int_{X(\leq 1)} \omega^n+o(\mA_p^n).
\end{equation}
\end{thm}
\begin{proof}
Resolve the ideal $\cI$ of the fixed potential by a projective
modification $\pi:\til X\to X$, biholomorphic off $S$, such that
$\pi^{-1}\cI\cdot\cO_{\til X}=\cO_{\til X}(-F)$ with
$F=\sum_jc_j\til D_j$ a simple-normal-crossings divisor;
see \cite[Theorem 2.3]{CMW23} and
\cite[Lemma 2.3.19]{MR2339952}.
We choose smooth metrics $h_j$ and canonical sections $\sigma_j$ on
$\cO_{\til X}(\til D_j)$. Set $d_j=cc_j$ and we have
\begin{equation}\label{eq:6.6a}
 \pi^*\varphi=\sum_jd_j\log|\sigma_j|_{h_j}+\til\psi,
 \qquad \til\psi\in\cC^\infty(\til X,\R).
\end{equation}
Set $\alpha_j=c_1(\cO_{\til X}(\til D_j),h_j)$ and
\begin{equation}\label{eq:6.7a}
 D_p=\sum_j\lfloor\mA_pd_j\rfloor\til D_j,\qquad
 \oh L_p=\pi^*L_p\otimes\cO_{\til X}(-D_p),\qquad
 h^{\oh L_p}=\pi^*h_0^{L_p}\otimes
  \left(\otimes_jh_j^{-\lfloor\mA_pd_j\rfloor}\right)
  e^{-2\mA_p\til\psi}.
\end{equation}
Hence it follows that
$\cJ(\mA_p\pi^*\varphi)=\cO_{\til X}(-D_p)$.

The smooth form
$\til\omega=\pi^*\omega_0+\frac{\sqrt{-1}}{\pi}
\partial\ddbar\til\psi-\sum_jd_j\alpha_j$
equals $\pi^*\omega$ off $\pi^{-1}(S)$, and
\begin{equation}\label{eq:6.8a}
 \mA_p^{-1}c_1(\oh L_p,h^{\oh L_p})-\til\omega
 =\pi^*\bigl(\mA_p^{-1}c_1(L_p,h_0^{L_p})-\omega_0\bigr)
  +\mA_p^{-1}\sum_j
   \bigl(\mA_pd_j-\lfloor\mA_pd_j\rfloor\bigr)\alpha_j
 \longrightarrow0.
\end{equation}
The last term is $O(\mA_p^{-1})$ in every fixed $\cC^k$-norm, so
Assumption (H) holds on $\til X$.%

We set $t=\mA_pc$ and $\Delta=tF-\lfloor tF\rfloor$. 
So $D_p=\lfloor tF \rfloor$.
Since $\cO(-F)$ is relatively generated, $-tF$ is $\pi$-nef,
and it is $\pi$-big because $\pi$ is bimeromorphic.
The SNC pair $(\til X,\Delta)$ has all coefficients in $[0,1)$
and no log canonical centers. Therefore
\begin{equation}\label{eq:6.9a}
  \lfloor tF\rfloor)-(K_{\til X}+\Delta)=-tF
\end{equation}
satisfies the relative vanishing theorem for 
$K_{\til X}\otimes\cO(-D_p)$
\cite[Lemma 2.13 and Remark 2.14]{Fujino2025}.
Together with
\cite[Lemma 2.3.23]{MR2339952}, this gives
\begin{equation}\label{eq:6.10a}
 \pi_*(K_{\til X/X}\otimes\cO(-D_p))=\cJ(\mA_p\varphi),
 \qquad
 R^\ell\pi_*(K_{\til X/X}\otimes\cO(-D_p))=0\quad(\ell>0).
\end{equation}
Here $K_{\til X/X}=K_{\til X}\otimes\pi^*K_X^{-1}$.
Thus the Leray theorem \cite[Theorem 2.3.24]{MR2339952} implies
\begin{equation}\label{eq:6.611a}
 H^q(X,L_p\otimes E\otimes\cJ(\mA_p\varphi))
 \simeq H^q(\til X,\oh L_p\otimes\til E_1),
 \qquad \til E_1=\pi^*E\otimes K_{\til X/X}.
\end{equation}
The bundle $\til E_1$ has rank $\rank(E)$.
Apply Theorem \ref{thm:HMI-compact-s} to obtain the weak and strong
inequalities. Their integrals agree under $\pi$, since
$\til\omega=\pi^*\omega$ off a measure-zero subset; they are finite
because $\til\omega$ is smooth on compact $\til X$.
Finally, \eqref{eq-ssmi} for $q=1$ and
$\cJ(\mA_p\varphi)\subset\cO_X$ give \eqref{eq-lbdhs}.
\end{proof}

\begin{cor}\label{cor-bona-crit}
Under the assumptions of Theorem \ref{thm-sing-cmp}, suppose that $X$
is connected and that $\int_{X(\leq 1)}\omega^n>0$.
Then
    \begin{equation}
    \begin{split}
    \Vol([\omega_0]_\BC)
    &=\vol_H(\mL)
      =\lim_{p\to+\infty}\frac{n!}{\mA_p^n}\dim H^0(X,L_p)>0.
    \end{split}
    \end{equation}
  In particular, $[\omega_0]_\BC$ is big, $\mL$ is asymptotically big
  and $X$ is Moishezon.
\end{cor}
\begin{proof}

The equalities follow from Corollary \ref{cor:prescribed-volume}.
Applying \eqref{eq-lbdhs} with $E=\C$, we obtain the positive volume,
 which implies bigness by definition. Finally, we use 
Corollary \ref{Cor:5.4Big} and Theorem \ref{thm:6.6BDP}.
\end{proof}

Let $\mathcal E(X)$ and $\mathcal B(X)$ be the
pseudo-effective and big cones in $H^{1,1}_\BC(X,\R)$. Let
 $\mathcal{E}_{\NS}(X)$ and $\mathcal{B}_{\NS}(X)$ 
 be their intersections with $\NS_\R(X)$ with the relative topology.

\begin{cor}\label{thm:big-cone-sequences}
    Let $X$ be a connected compact complex manifold and 
    let $[\alpha]_\BC\in\NS_\R(X)$. Then 
    $[\alpha]_\BC\in \ov{\mathcal{B}_{\NS}(X)}$
     if and only if there exists an asymptotically big sequence 
     $\mL\to [\alpha]_\BC$. Moreover, 
     $[\alpha]_\BC\in \mathcal{B}_{\NS}(X)$
      if and only if there exists an asymptotically big sequence 
      $\mL\to [\alpha]_\BC$ with $\vol_H(\mL)>0$.
\end{cor}
\begin{proof}
For an asymptotically big sequence, there are infinitely many 
big line bundles
$L_p$. Thus their normalized Chern classes lie in
$\mathcal B_{\NS}(X)$ and converge to $[\alpha]_\BC$.
Conversely, let rational big classes
$\beta_j=c_1(F_j)/q_j\to[\alpha]_\BC$, with $q_j\in\N^\ast$.
The Ji--Shiffman--Bonavero criterion
\cite[Theorem 4.6]{JiShiffman1993}, \cite{Bonavero1998}
makes $F_j$ big. We can choose $L_j=F_j^{t_j}$ of Kodaira rank $n$
with $\mA_j=q_jt_j\to+\infty$, which is the desired sequence. 
Indeed, for smooth forms
$\omega_j\in\beta_j$ converging to a representative of
$[\alpha]_\BC$, there exist smooth metrics $h^{F_j}$ of $F_j$ such that
$\mA_j^{-1}c_1(L_j,h^{L_j})=\omega_j$.
The last equivalence follows from
Corollaries \ref{cor:prescribed-volume} and
 \ref{Cor:5.4Big}.
\end{proof}

\subsection{Positive-current masses}\label{s6.2a}

Throughout this subsection $X$ is connected and compact.

\begin{defn}\label{def:psef-sequence}
A pseudo-effective sequence consists of data
\((\mL,h_0^{\mL},\mA,\varphi,\omega_0)\)
such that $(\mL,h_0^{\mL})$ satisfies Assumption (H) with scales
$\mA$ and limit $\omega_0$, $\varphi\in L^1_{\loc}(X,\R)$, and
$\omega_0+\frac{\sqrt{-1}}{\pi}\partial\ddbar\varphi\geq0$.
The corresponding singular metrics are
$h^{L_p}=h_0^{L_p}e^{-2\mA_p\varphi}$.
\end{defn}

\begin{thm}\label{low-bd-psef-seq}
Let $X$ be a connected compact complex manifold of dimension $n$ 
with the bounded mass property, and let 
$(\mL,h^\mL_0,\mA,\varphi,\om_0)$ be a pseudo-effective sequence
 in the sense of Definition \ref{def:psef-sequence}. 
 Then the limit below exists by 
 Corollary \ref{cor:prescribed-volume}, and
 \begin{equation}\label{eq-lb-vol-psd-seq}
\lim_{p\to+\infty}\frac{n!}{\mA_p^n}\dim H^0(X,L_p)
\geq \int_X \Bigl(\om_0+\frac{\sqrt{-1}}{\pi}
\partial\ddbar\varphi\Bigr)_{\mathrm{ac}}^n.
\end{equation}
\end{thm}
\begin{proof}
{Fix $\Theta$ satisfying \eqref{eq:defBMP} and write
$\omega=\omega_0+\frac{\sqrt{-1}}{\pi}\partial\ddbar\varphi$.
By Corollary \ref{cor:prescribed-volume}, set
\begin{equation}\label{eq:6.14a}
 \Lambda:=\lim_p n!\mA_p^{-n}\dim H^0(X,L_p)=\Vol([\omega_0]_\BC).
 \end{equation}
Demailly regularization with Boucksom's refinement
\cite[Theorem 2.4]{BOUCKSOM_2002}
(see also \cite[Theorem 2.3.10 and Remark 2.3.11]{MR2339952})
gives $\omega_k\in[\omega_0]_\BC$ with algebraic singularities and
$\omega_k\geq-\varepsilon_k\Theta$, $\varepsilon_k\downarrow0$, and
$\omega_{k,\mathrm{ac}}\to\omega_{\mathrm{ac}}$ almost everywhere.
By Fatou's lemma and \eqref{eq-lbdhs}, we have
\begin{equation}\label{eq:6.15a}
 \int_X\omega_{\mathrm{ac}}^n
 \leq\liminf_k\int_{X(0,\omega_k)}\omega_{k,\mathrm{ac}}^n,
 \qquad
 \int_{X(0,\omega_k)}\omega_{k,\mathrm{ac}}^n
 \leq\Lambda-\int_{X(1,\omega_k)}\omega_{k,\mathrm{ac}}^n.
 \end{equation}

It remains to show that $-\int_{X(1,\om_k)}
 \om_{k,\mathrm{ac}}^n\rightarrow 0$ as $k\rightarrow\infty$. 
In fact, for $k$ sufficiently large such that $\varepsilon_k<1$, 
we have 
\begin{equation}
 0 \leq -\int_{X(1,\om_k)} \om_{k,\mathrm{ac}}^n
 \leq n\varepsilon_k\int_X \Theta\wedge(\om_{k,\mathrm{ac}}
 +\varepsilon_k\Theta)^{n-1}
 \leq n\varepsilon_k\int_X \Theta\wedge(\om_{k,\mathrm{ac}}
 +\Theta)^{n-1}.
 \end{equation}
By \cite[Lemma 2.4]{Boucksom2025}, the term 
\begin{equation}\label{eq:6.17a}
  \int_X \Theta\wedge(\om_{k,\mathrm{ac}}+\Theta)^{n-1}
 =\int_X \langle\Theta\wedge(\om_{k}+\Theta)^{n-1}\rangle\leq M,
  \end{equation}
where $\langle\Theta\wedge(\om_k+\Theta)^{n-1}\rangle$ is 
the non-pluripolar $(n,n)$-current defined in 
\cite[Theorem A]{Boucksom2025}. The constant $M$ is independent of 
$k$ and depends on the psef classes
\begin{equation}\label{eq:6.18a}
\{\om_0+\Theta\}_\BC=\left\{\om_0+\frac{\sqrt{-1}}{\pi}
\partial\ddbar\varphi_k+\Theta\right\}_\BC=\{\om_k+\Theta\}_\BC
 \end{equation}
and $\{\Theta\}_\BC$ in the enlarged Bott--Chern space 
$\BC^{1,1}(X,\R)$ of possibly non-closed $dd^c$-classes; 
see \cite[Definition 1.1]{Boucksom2025}. The equality with 
the mixed non-pluripolar mass holds because $\om_k$ is smooth 
away from its proper analytic singular set, which neither 
measure charges. Thus the desired integral tends to zero as 
$\varepsilon_k\downarrow0$.}
    \end{proof}

\begin{thm}\label{cor-boucksom-type}
Let $X$ be a connected compact complex manifold with the bounded
mass property, and let $[\alpha]_\BC\in\mathcal E_{\NS}(X)$. Then
\begin{equation}\label{eq-vol-psef-seq}
\Vol([\alpha]_\BC)=\sup\left\{\int_XT_{\mathrm{ac}}^n:
T\in[\alpha]_\BC,\ T\geq0\right\}.
\end{equation}
\end{thm}
\begin{proof}
Fix a smooth representative $\omega_0\in[\alpha]_\BC$; 
every positive current $T\in [\alpha]_\BC$ has the
form $T=\omega_0+\frac{\sqrt{-1}}{\pi}\partial\ddbar\varphi$ with
$\varphi\in L^1_{\loc}(X,\R)$. 
Proposition \ref{prop:2.6forms} implies 
$(\mL,h^\mL_0,\mA,\varphi,\om_0)$ is a pseudo-effective sequence. 
Corollary \ref{cor:prescribed-volume} and
Theorem \ref{low-bd-psef-seq} give
\begin{equation}\label{eq:6.20a}
\int_XT_{\mathrm{ac}}^n\leq
\lim_{p\to+\infty}\frac{n!}{\mA_p^n}\dim H^0(X,L_p)=\Vol([\alpha]_\BC).
\end{equation}
The reverse inequality follows from \eqref{eq:defVol} when
$[\alpha]_\BC$ is big; otherwise $\Vol([\alpha]_\BC)=0$. 
\end{proof}

\subsection{Bigness criteria}\label{s6.3a}

The following
gives
the real N\'eron--Severi versions of the criteria of Ji--Shiffman
\cite[Theorem 4.6]{JiShiffman1993}, Bonavero \cite{Bonavero1998},
and Takayama \cite[Main Theorem, p. 282]{Takayama1994}.

\begin{thm}\label{thm:SJBT}
Let $X$ be a connected compact complex manifold of dimension $n$. 
Let $[\alpha]_\BC\in \NS_\R(X)\subset H^{1,1}_{\BC}(X,\R)$. 
The following statements are equivalent:
\begin{itemize}
  \item [(0)] $[\alpha]_\BC$ is a big class.
  \item [(1)] For any $\mL\rightarrow [\alpha]_\BC$, we have 
  $\vol_H(\mL)>0$. 
  \item [(2)]There exists $\mL'\rightarrow [\alpha]_\BC$ such that 
  $\vol_H(\mL')>0$.
  \item [(3)] There exist $\varphi\in L^1_{\loc}(X,\R)$, a smooth 
  form $\om_0\in[\alpha]_\BC$ and a proper analytic subset 
  $\Sigma\subset X$ such that 
  $\varphi\in\cC^\infty(X\setminus \Sigma)$ and 
  $\om_0+\frac{\sqrt{-1}}{\pi}\partial\ddbar\varphi$ 
  is strictly positive.
  \item [(4)] (Ji--Shiffman type) There exist 
  $\varphi\in L^1_{\loc}(X,\R)$ and a smooth $\om_0\in[\alpha]_\BC$
   such that  $\om_0+\frac{\sqrt{-1}}{\pi}\partial\ddbar\varphi$
    is strictly positive.
 \item [(5)] There exist $\varphi\in L^1_{\loc}(X,\R)$ possessing 
 analytic singularities and a smooth $\om_0\in[\alpha]_\BC$ 
 such that  $\om_0+\frac{\sqrt{-1}}{\pi}\partial\ddbar\varphi$ 
 is strictly positive.
 \item [(6)] (Bonavero type) There exist 
 $\varphi\in L^1_{\loc}(X,\R)$ possessing analytic singularities 
 and a smooth $\om_0\in[\alpha]_\BC$ such that 
 $\int_{X(\leq 1)} \left(\omega_0+\frac{\sqrt{-1}}{\pi}
 \partial\ddbar\varphi\right)^n>0$.
 \item [(7)] (Takayama type) There exist $\varphi\in L^1_{\loc}(X,\R)$, 
 a smooth $\om_0\in[\alpha]_\BC$ and a proper analytic subset 
 $\Sigma\subset X$ such that $\varphi\in\cC^\infty(X\setminus \Sigma)$, 
 $\om_0+\frac{\sqrt{-1}}{\pi}\partial\ddbar\varphi$ is a strictly positive 
 current on an open neighborhood $U$ of $\Sigma$, and
   $\int_{X(\leq 1)} \left(\omega_0+\frac{\sqrt{-1}}{\pi}
   \partial\ddbar\varphi\right)^n>0$.
\end{itemize}
Here a closed current is called strictly positive on an open set if, 
near each point of that set, it dominates a positive multiple 
of a Hermitian form; on all of $X$, this means that it is 
a K\"ahler current. In \textup{(6)}, $X(\leq1)=X(\leq1,\om)$, 
with $\om:=\om_0+\frac{\sqrt{-1}}{\pi}\partial\ddbar\varphi$, 
is the union of the index sets $X(0,\om)$ and $X(1,\om)$.
In \textup{(7)}, it is defined in the same way inside 
$X\setminus\Sigma$, where $\om$ is smooth.
\end{thm}
\begin{proof}

Approximation data $\mL\to[\alpha]_\BC$ exist by
Proposition \ref{prop:2.6forms}. 
The implications $(1)\Rightarrow(2)$, $(3)\Rightarrow(4)$, 
$(4)\Rightarrow(0)$,
$(5)\Rightarrow(6)$ and $(3)\Rightarrow(7)$ follow from 
the definitions.
A function with analytic singularities is smooth off 
a proper analytic subset, so
$(5)\Rightarrow(3)$ also follows directly.

$(2)\Rightarrow (0)$: By Corollary \ref{cor:prescribed-volume}, 
$\Vol(\alpha_{\BC})=\vol_H(\mL')>0$, so $[\alpha]_\BC$ is big. 

$(0)\Rightarrow(4)$: By definition, there exists a strictly 
positive $(1,1)$-current $T\in\alpha_{\BC}$. Let $\om_0$ be 
any smooth representative of $\alpha_{\BC}$. 
Then $T-\om_0=\frac{\sqrt{-1}}{\pi}\partial\ddbar\varphi$, 
where $\varphi$ is a distribution on $X$, 
since Bott--Chern cohomology can be computed by currents
 \cite[Chapter VI, \S 12.1, (12.3), p. 326]{Dem12}. 
 On every coordinate ball $B\subset X$, 
 the $\partial\ddbar$-Lemma (see \cite[Lemma B.2.20]{MR2339952}) 
 gives $T=\sqrt{-1}\partial\ddbar v$ with $v\in L^1_{\loc}(B)$ 
 and $\om_0=\sqrt{-1}\partial\ddbar w$ with $w\in\cC^\infty(B)$. 
 Hence $\varphi/\pi-v+w$ is a pluriharmonic distribution on $B$, 
 thus smooth, and $\varphi|_B\in L^1_{\loc}(B)$. 
 So $\varphi\in L^1_{\loc}(X)$.

To prove $(4)\Rightarrow(3)$ and $(4)\Rightarrow(5)$,
we use \cite[Proposition B.2.17]{MR2339952}, which shows 
that $\varphi$ agrees almost everywhere with 
a quasi-plurisubharmonic function.
By Demailly's regularization theorem \cite{Demailly1992}, 
\cite[Theorem 2.3.10]{MR2339952}, we obtain locally integrable 
functions $\varphi_m$ with algebraic singularities, such that 
$\om_0+\frac{\sqrt{-1}}{\pi}\partial\ddbar\varphi_m$ is
 strictly positive for $m$ large. For such $m$, the 
 singular locus $\Sigma$ of $\varphi_m$ is a proper analytic subset, 
 and $\varphi_m$ is smooth on $X\setminus\Sigma$.

$(6)\Rightarrow(0)$: Choose an approximation satisfying
Assumption (H) with smooth limit $\omega_0$, using
Proposition \ref{prop:2.6forms}. Corollary \ref{cor-bona-crit},
applied to the potential $\varphi$ in $(6)$, gives
\begin{equation}\label{eq:6.21a}
\Vol([\alpha]_\BC)
\geq\int_{X(\leq1,\omega)}\omega^n>0,
\qquad \omega:=\omega_0+\frac{\sqrt{-1}}{\pi}\partial\ddbar\varphi.
\end{equation}
Thus $[\alpha]_\BC$ is big.

$(6)\Rightarrow(1)$: Let $\mL\to[\alpha]_\BC$, with metrics 
$h_1^{L_p}$ and limit $\omega_1$. Then 
$\omega_0=\omega_1+\frac{\sqrt{-1}}{\pi}\partial\ddbar\varphi_1$ 
with a smooth real function $\varphi_1$, and
 $h_0^{L_p}:=h_1^{L_p}e^{-2\mA_p \varphi_1}$ satisfies 
 $\frac{1}{\mA_p}c_1(L_p,h_0^{L_p})\rightarrow \omega_0$. 
 Thus Corollary \ref{cor-bona-crit} applies.

$(7)\Rightarrow(6)$:
Set $\om:=\om_0+\frac{\sqrt{-1}}{\pi}\partial\ddbar\varphi$ 
and fix a Hermitian form $\Theta$ on $X$. 
We choose an open neighborhood $V$ of $\Sigma$ with $\ov V\subset U$ 
and $c>0$ such that $\om\geq 2c\Theta$ on a neighborhood of $\ov V$.
 Since $\om$ is smooth outside of $\Sigma$, by a smooth 
 cut-off function we obtain a smooth global lower bound 
 $\theta$ for $\om$ such that $\theta=c\Theta$ on $V$. 
 We have $\varphi$ is quasi-plurisubharmonic.

We first choose an open neighborhood $W$ of $\Sigma$, with 
$\ov W\subset V$, such that
\begin{equation}\label{eq:6.22a}
J_W:=\int_{X(\leq1,\om)\setminus W}\om^n>0.
\end{equation}

By applying Demailly's regularization \cite{Demailly1992} in 
the form of \cite[Theorem 2.3.10(i), (iii)]{MR2339952} to 
$2\pi\om=2\pi\om_0+2\sqrt{-1}\partial\ddbar\varphi$, with 
lower bound $2\pi\theta$ and Hermitian form $2\pi\Theta$, 
we have quasi-plurisubharmonic functions $\varphi_k$ with 
algebraic singularities such that
\begin{equation}\label{eq:6.23a}
\varphi_k\downarrow\varphi,\qquad
\om_k:=\om_0+\frac{\sqrt{-1}}{\pi}\partial\ddbar\varphi_k
\geq\theta-\varepsilon_k\Theta,\qquad \varepsilon_k\longrightarrow0.
\end{equation}
Since $\varphi_k\geq\varphi$ and $\varphi$ is finite on 
$X\setminus\Sigma$, the pole set of $\varphi_k$ is contained 
in $\Sigma$; hence $\varphi_k$ is smooth on $X\setminus\Sigma$. 
Dini's theorem therefore gives uniform convergence 
$\varphi_k\to\varphi$ on every compact subset of $X\setminus\Sigma$.

We fix an open neighborhood $W'$ of $\Sigma$ with $\ov{W'}\subset W$, 
and $\tau\in\cC^\infty(X,[0,1])$ with $\tau=0$ on $W'$ 
and $\tau=1$ on $X\setminus W$. Let $C_\tau\geq0$ satisfise
\begin{equation}\label{eq:6.24a}
\frac{\sqrt{-1}}{\pi}\partial\ddbar\tau\geq-C_\tau\Theta.
\end{equation}
Let $\delta>0$ with $2\delta C_\tau\leq c/4$, $\eta=\delta/4$. 
We have $k$ sufficiently large such that
\begin{equation}\label{eq:6.25a}
\varepsilon_k\leq c/4,\qquad
0\leq\varphi_k-\varphi<\delta/4\quad\text{on }X\setminus W.
\end{equation}
Let $M_\eta:\R^2\to\R$ be a smooth convex regularization of
$(s,t)\mapsto\max(s,t)$, non-decreasing in each variable, with
\begin{equation}\label{eq:6.26a}
\partial_sM_\eta+\partial_tM_\eta=1,\qquad
M_\eta(s,t)=\max(s,t)\quad\text{if }|s-t|\geq2\eta.
\end{equation}
On $X\setminus\Sigma$, we define
\begin{equation}\label{eq:6.27a}
\widetilde\varphi=M_\eta\big(\varphi_k,\varphi+\delta(2\tau-1)\big).
\end{equation}
On $W'\setminus\Sigma$, we see $\widetilde\varphi=\varphi_k$ 
and extend $\widetilde\varphi$ by $\varphi_k$ across $\Sigma$. 
On $X\setminus W$ we have $\widetilde\varphi=\varphi+\delta$. 
Thus $\widetilde\varphi$ has algebraic singularities of
 $\varphi_k$ near $\Sigma$ and smooth elsewhere.

On $W$, for $u=\varphi_k$ or $\varphi+\delta(2\tau-1)$  
we always have $\om_0+\frac{\sqrt{-1}}{\pi}\partial\ddbar u
\geq 3c\Theta/4$. 
By the convexity of $M_\eta$ and
$\partial_sM_\eta+\partial_tM_\eta=1$, the same lower bound 
still holds for
\begin{equation}\label{eq:6.28a}
\widetilde\om:=\om_0+\frac{\sqrt{-1}}{\pi}
\partial\ddbar\widetilde\varphi
\geq\frac{3c}{4}\Theta\quad\text{on }W.
\end{equation}
This first holds on $W\setminus\Sigma$; near 
$\Sigma$ it holds by $\widetilde\varphi=\varphi_k$. 
Moreover, $\widetilde\om=\om$ on $X\setminus W$. Consequently, 
\begin{equation}\label{eq:6.29a}
\int_{X(\leq1,\widetilde\om)}\widetilde\om_{\mathrm{ac}}^n
\geq\int_{X(\leq1,\om)\setminus W}\om^n=J_W>0.
\end{equation}
The integral on the left is finite, since resolving the 
algebraic singularities 
expresses it as an integral of a smooth form over a subset 
of a compact manifold. 
Hence $\widetilde\varphi$ and $\om_0$ satisfy (6).
\end{proof}

\end{document}